\documentclass[11pt]{article}
\usepackage{iftex}
\ifPDFTeX
  \usepackage[T1]{fontenc}
  \usepackage[utf8]{inputenc}
\fi
\usepackage{lmodern}
\usepackage{amsmath,amssymb,amsthm,mathtools}
\usepackage{etoolbox}
\usepackage{indentfirst}
\usepackage[a4paper,margin=30mm]{geometry}
\usepackage{enumitem}
\usepackage{microtype}
\usepackage{booktabs}
\usepackage{xcolor}
\usepackage{tikz-cd}
\usepackage[colorlinks=true,linkcolor=blue!45!black,citecolor=blue!45!black,urlcolor=blue!45!black,hyperfootnotes=false]{hyperref}
\hypersetup{pdftitle={Conjugate filtrations, cycles, and boundaries of coherent Raynaud complexes},pdfauthor={Yuan Yang}}

\setlist{nosep,leftmargin=2.2em}
\allowdisplaybreaks[1]
\makeatletter
\renewcommand\paragraph{\@startsection{paragraph}{4}{\z@}{\smallskipamount}{-.5em}{\normalfont\bfseries}}
\makeatother
\numberwithin{equation}{section}

\makeatletter
\newcommand{\@amsnote}[1]{{%
  \let\@makefnmark\relax \let\@thefnmark\relax
  \long\def\@makefntext##1{\parindent 12pt\indent ##1}%
  \@footnotetext{#1}}}
\newcommand{\subjclass}[2][2020]{\@amsnote{%
  {\itshape\textup{#1} Mathematics Subject Classification.}\enspace #2\@addpunct.}}
\newcommand{\keywords}[1]{\@amsnote{%
  {\itshape Key words and phrases.}\enspace #1\@addpunct.}}
\renewcommand{\footnoterule}{\kern-.4\p@\hrule\@width 5pc\kern11\p@\kern-\footnotesep}
\AtBeginDocument{\settoheight{\footnotesep}{\footnotesize M$^1$}}
\skip\footins=7pt plus 11pt
\renewcommand{\tableofcontents}{%
  \begingroup
    \par\removelastskip\vskip\z@skip
    \@startsection{}{1}{\z@}{13pt\@plus13pt}{6.5pt}%
      {\normalfont\normalsize\centering\scshape}*{\contentsname}%
    \@starttoc{toc}%
  \endgroup
  \addvspace{32\p@\@plus14\p@}}
\renewcommand*{\l@section}[2]{%
  \ifnum\c@tocdepth>\z@
    \par\addpenalty\@secpenalty
    \begingroup
      \hyphenpenalty\@M \parindent\z@
      \settowidth\@tempdima{9.\quad}%
      \leftskip\dimexpr 1pc+\@tempdima\relax
      \rightskip 1.6em\@plus 4em\relax \parfillskip -1.6em\relax
      \def\numberline##1{##1.\quad}%
      \leavevmode\hskip-\@tempdima #1\nobreak\hfil
      \hbox to 1.6em{\hss\mdseries #2}\par\nobreak
    \endgroup
  \fi}
\makeatother
\patchcmd{\thebibliography}{\section*{\refname}}%
  {\section*{\refname}\phantomsection\addcontentsline{toc}{section}{\refname}}{}{}

\newtheorem{theorem}{Theorem}[section]
\newtheorem{proposition}[theorem]{Proposition}
\newtheorem{lemma}[theorem]{Lemma}
\newtheorem{corollary}[theorem]{Corollary}
\theoremstyle{definition}
\newtheorem{definition}[theorem]{Definition}
\newtheorem{example}[theorem]{Example}
\theoremstyle{remark}

\newcommand{\Dc}{D^b_c(R)}
\newcommand{\Tot}{\operatorname{Tot}}
\newcommand{\Totp}{\operatorname{Tot}_{\Pi}}
\newcommand{\Rlim}{\mathbf R\!\varprojlim}

\newcommand{\tp}{\mathbin{\otimes_R^{\mathbf L}}}
\newcommand{\gr}{\operatorname{gr}}
\newcommand{\Fil}{\operatorname{Fil}}
\newcommand{\Tor}{\operatorname{Tor}}
\newcommand{\im}{\operatorname{im}}
\newcommand{\coeur}{\mathop{\textnormal{c\oe ur}}\nolimits}
\newcommand{\Z}{\mathbb{Z}}
\newcommand{\Rcal}{\mathcal R}
\newcommand{\Bcal}{\mathcal B}
\newcommand{\Zcal}{\mathcal Z}
\newcommand{\Qcal}{\mathcal Q}
\newcommand{\Kcal}{\mathcal K}
\newcommand{\st}{\mathrm{st}}

\begin{document}

\title{Conjugate filtrations, cycles, and boundaries of coherent Raynaud complexes}
\author{Yuan Yang\\[2pt]
  \small BICMR,
  Peking University, Beijing, China\\
  \small\href{mailto:yy_@bicmr.pku.edu.cn}{\texttt{yy\_@bicmr.pku.edu.cn}}}
\date{\today}

\maketitle
\subjclass[2020]{14F30 (primary); 14F40, 18G40 (secondary)}
\keywords{de Rham--Witt complex, Raynaud ring, conjugate spectral sequence, cycles and boundaries, dominoes, higher Cartier isomorphism}

\begin{abstract}
We construct the conjugate filtration of a bounded coherent complex over the Raynaud ring of a perfect field. The construction uses derived tensor products at finite Witt length, and in the geometric case it recovers the crystalline Leray filtration. Coherence over the conjugate Raynaud ring is characterized by the vanishing of a single pro-Tor system, and the transgression is computed on every domino. The cohomology of cycles admits a universal continuous Frobenius-equivariant quotient finite over the Witt vectors, while the cohomology of boundaries contains a largest Dieudonn\'e submodule finite over the same ring; after inverting $p$, these account for the integer slopes and for the open intervals between them. Two exact sequences through the unipotent part of the cycles relate the dominoes of the two spectral sequences and determine the unipotence exponent of the boundary quotient. For abelian threefolds we compute the finite-length correction that is needed to make the two dominoes of a cross conjugate.
\end{abstract}

\setcounter{tocdepth}{1}
\tableofcontents

\section{Introduction}\label{sec:intro}

Let $k$ be a perfect field of characteristic $p>0$, let $W=W(k)$ and $K=W[1/p]$, and write $\sigma$ for the Frobenius of $W$. The two spectral sequences of de Rham--Witt theory divide the slopes of Frobenius into intervals in slightly different ways. For a smooth proper $k$-scheme $X$, column $i$ of the slope spectral sequence accounts for the slopes in $[i,i+1)$, whereas row $i$ of the conjugate spectral sequence accounts for those in $(i-1,i]$. The two intervals meet at a single point. What remains of this coincidence before we invert $p$?

Illusie and Raynaud answered this question for $X$ by studying closed and exact forms at each finite Witt length \cite[III and IV]{IR}. We ask how much of their construction can be recovered from the single object $R\Gamma(X,W\Omega_X^\bullet)$ in the bounded coherent derived category $\Dc$ of the Raynaud ring. The ordinary spectral sequence is available for any $M\in\Dc$, with first page $\mathrm{H}^j(M)^i$. To construct the conjugate spectral sequence one must also keep track of restriction on higher Cartier classes. Even for a Dieudonn\'e lattice of rank two, changing the transition maps changes the answer (Section~\ref{sec:two-transitions}).

\subsection*{The universal modules}
Regard $R_n=R/(V^nR+dV^nR)$ as a graded right $R$-module, made into a complex by left multiplication by $d$, and write $Z_n$, $B_n$ and $Q_n=Z_n/B_n$ for its cycles, boundaries and cohomology. The $j$th conjugate row of $M$ is
\[
 Q^j(M)=\Rlim_n(Q_n\tp M)^j,
\]
with transition maps induced by restriction. The order of operations is essential: cycles and boundaries are taken in the universal complex, at finite Witt length, before $M$ is brought in.

\begin{theorem}[Conjugate filtration]\label{thm:intro}
For every $M\in\Dc$, the total complex $\Tot(M)$ admits a functorial finite increasing filtration with spectral sequence
\[
 E_2^{a,j}(M)=\mathrm{H}^a(Q^j(M))=\varprojlim_n \mathrm{H}^a\big((Q_n\tp M)^j\big)
 \quad\Longrightarrow\quad \mathrm{H}^{a+j}(\Tot M).
\]
For $M=R\Gamma(X,W\Omega_X^\bullet)$, the finite-level steps identify naturally with $R\Gamma(X,\tau_{\le j}W_n\Omega_X^\bullet)$, compatibly in $j$ and $n$. For every $M$, the rational step $P_j\mathrm{H}^m(\Tot M)_K$ is the subisocrystal of slopes $\le j$. For fixed $h$, the groups $E_2^{h-2j,j}$, graded by $j$ and equipped with $d_2$, form a coherent module over the conjugate Raynaud ring. In particular, each $E_3$-term is finite over $W$, and the image of every $d_r$ with $r\ge3$ has finite length.
\end{theorem}

The construction and the geometric comparison occupy Section~\ref{sec:filtration}; coherence is proved in Section~\ref{sec:coherence-higher}.

\subsection*{The conjugate Raynaud ring}
In the conjugate Raynaud ring $R'$, Frobenius and Verschiebung exchange roles. The differential $d'$ has degree $-1$, and $F'$ and $d'F'$ define the standard filtration. Among the elementary constituents of bounded profinite $R'$-modules, only the one-degree module $k_\sigma[[F']]$, with $V'=0$, obstructs coherence. We show in Section~\ref{sec:primed-algebra} that a bounded profinite $R'$-module $N$ is coherent if and only if
\[
 \{\Tor_1^{R'}(R'_n,N)\}_{n\ge1}=0\qquad\text{in }\operatorname{Pro}(\mathrm{GrMod}_W).
\]
The module $k_\sigma[[F']]$ itself illustrates the distinction between the vanishing of this pro-object and that of its inverse limit.

\subsection*{Dominoes and the cross}
Dominoes relate the first differentials of the two spectral sequences. For a domino $A\xrightarrow{d}B$ the Yoneda two-extension defining $d_2$ gives the composite
\[
 \ker(q)\ \longrightarrow\ \widetilde B\ \longrightarrow\ \widetilde B/i(A),\qquad
 \widetilde B=\varprojlim_F B,\quad
 q((b_n))=b_0,\quad i(a)=(dV^na)_n .
\]
This is the conjugate domino of \cite[I, 2.21--2.24]{IR} (Theorem~\ref{thm:pure-cross}). For a general $M$, we compare the following two arrows in the notation of Section~\ref{sec:ordinary}.
\[
 {}'E_1^{i-1,j}\xrightarrow{{}'d_1}{}'E_1^{i,j},
 \qquad
 {}''E_2^{j-2,i+1}\xrightarrow{{}''d_2}{}''E_2^{j,i}.
\]
Their targets have transposed indices, yet both maps factor through the same group of total degree $i+j$, namely the unipotent part of $\mathrm{H}^j(Z^i(M))$. Once their sources are enlarged by modules of finite length, the two dominoes become conjugate; the original dominoes already have the same dimension and the same unipotence exponent (Theorem~\ref{thm:general-cross} and Corollary~\ref{cor:general-domino-numbers}). The two exact diagonals of the resulting cross also determine the topology on the unipotent part of the cycles. On smooth proper surfaces no enlargement is needed, whereas on abelian threefolds its length depends on the $p$-rank and the $a$-number (Example~\ref{ex:abelian-threefold}).

\subsection*{Closed forms and exact forms}
Following \cite[IV]{IR}, we study the two objects
\[
 Z^i(M)=\Rlim_n(Z_n\tp M)^i,\qquad B^i(M)=\Rlim_n(B_n\tp M)^i.
\]
Derived completeness identifies $\Rlim_n(R_n\tp M)^i$ with the internal component $M^i$. The exact sequences $0\to Z_n\to R_n\xrightarrow{d}B_n(1)\to0$ and $0\to B_n\to Z_n\to Q_n\to0$ then give the triangles
\[
\begin{aligned}
 Z^{i-1}(M)&\longrightarrow M^{i-1}\xrightarrow{\ d\ }B^i(M)\longrightarrow Z^{i-1}(M)[1],\\
 B^i(M)&\longrightarrow Z^i(M)\longrightarrow Q^i(M)\longrightarrow B^i(M)[1].
\end{aligned}
\]
The first says that differentiation produces the exact forms; the second, that closed forms modulo exact forms are the graded pieces of the conjugate filtration. Their connecting maps relate the ordinary and conjugate differentials. In $\mathrm{H}^j(Z^i(M))$ and $\mathrm{H}^j(B^i(M))$ the index $i$ is the form degree and $j$ the cohomological degree. For $M=R\Gamma(X,W\Omega_X^\bullet)$ these groups are the inverse limits of $\mathrm{H}^j(X,ZW_n\Omega^i_X)$ and $\mathrm{H}^j(X,BW_n\Omega^i_X)$, that is, the groups denoted by $\mathrm{H}^j(ZW\Omega^i)$ and $\mathrm{H}^j(BW\Omega^i)$ in \cite{IR}.

For cycles the finite part is a quotient, universal for continuous Frobenius-equivariant maps to finite $W$-modules with bijective Frobenius (Theorem~\ref{thm:cyuniversal}). For boundaries it is a submodule, the largest Dieudonn\'e submodule finite over $W$ (Proposition~\ref{prop:bound-heart}). Over $K$ the former gives slope $i$ in total degree $i+j$, and the latter the open interval $(i-1,i)$ in degree $i+j-1$. Integrally, if $p^{\nu_{i,j}}$ is the least power of $p$ annihilating the unipotent part of $\mathrm{H}^j(Z^i(M))$, then the least power annihilating the unipotent quotient of $\mathrm{H}^j(B^i(M))$ is $p^{\max\{\nu_{i,j},\nu_{i-1,j+1}\}}$ (Proposition~\ref{prop:general-bound-unip}).

\subsection*{What the pages remember}
Derived completeness recovers $M$ from the tower of its derived reductions together with their operators. Yet two nonisomorphic objects can have identical pages, differentials, operators and filtered cohomology groups; in Proposition~\ref{prop:nonrecovery} the missing datum is a single Postnikov class.

\subsection*{Related work}
Ekedahl developed the theory of coherent complexes over $R$, together with its duality, and related it to diagonal complexes and $F$-gauges \cite{EkI,Ek,EkG}. We use the structure and topology of graded Raynaud modules from \cite[I]{IR} and the derived completeness criterion in the form of \cite[\S1.5]{MR}. The geometric comparison also uses derived reduction for the de Rham--Witt complex and the higher Cartier isomorphism. Appendix~\ref{sec:concordance} records the precise correspondence with \cite{IR}.

\subsection*{Organization}
Section~\ref{sec:primed-algebra} develops the algebra of $R'$. Section~\ref{sec:filtration} constructs the conjugate filtration and identifies its graded pieces up to isogeny. Section~\ref{sec:truncations} studies truncations of the universal complex and computes $d_2$, first on elementary dominoes and then on arbitrary dominoes. Section~\ref{sec:coherence-higher} gives two proofs of coherence, one by d\'evissage and the other by a three-column spectral sequence that recovers the finite levels. It also treats the higher differentials and the bottom row. Section~\ref{sec:cycles-boundaries} studies cycles, boundaries and the cross in the order of \cite[IV, 1.4--2.16]{IR}. Section~\ref{sec:recover} returns to the question of reconstruction and closes with the calculation of the finite-length quotient for abelian threefolds (Example~\ref{ex:abelian-threefold}).

\subsection*{Conventions}
The ring $R$ is generated by $W$, $F$ and $V$ in degree zero and by $d$ in degree one. For $w\in W$ the defining relations are
\[
 FV=VF=p,\quad Fw=\sigma(w)F,\quad wV=V\sigma(w),\quad
 d^2=0,\quad dw=wd,\quad FdV=d .
\]
In particular $dF=pFd$ and $Vd=pdV$. We use cochain complexes of graded left $R$-modules. In $\mathrm{H}^a(M)^j$ the index $a$ is cohomological and $j$ is internal. In internal degree $j$ the total differential is $d+(-1)^j\partial$, where $\partial$ is the cochain differential. For left modules the signed convention $d_{M(i)}=(-1)^id_M$ is identified with unsigned reindexing by multiplication by $(-1)^{iq}$ in internal degree $q$. The shift $M(i)[h]$ moves bidegree $(a,t)$ to $(a-h,t-i)$. We use unsigned shifts for the universal right modules. An object of $\Dc$ has bounded coherent graded cohomology. Each cohomology module has a finite filtration whose quotients are internal shifts of Dieudonn\'e modules finite over $W$ with topologically nilpotent $V$, or of elementary dominoes \cite[I, \S3]{IR}, \cite[\S1]{MR}. Throughout, \emph{finite over $W$} means finitely generated over $W$.

\section{The conjugate Raynaud ring}\label{sec:primed-algebra}

The conjugate spectral sequence reverses the roles of Frobenius and Verschiebung. To see what this reversal entails integrally, we first translate the structure theory of \cite[I]{IR} to the conjugate Raynaud ring. We then show that the first Tor pro-object detects coherence (Theorem~\ref{thm:primed-tor}).

We retain the notation $k$, $W$ and $\sigma$ of the introduction. We grade modules over the conjugate ring by the row index $j$ of the spectral sequence, so that the differential lowers degree by one.

\subsection{The ring and its standard filtration}

\begin{definition}
The ring $R'$ is generated by $W$, $F'$, $V'$ in degree zero and $d'$ in degree $-1$, subject to the relations
\[
\begin{gathered}
 F'V'=V'F'=p,\qquad F'w=\sigma(w)F',\qquad V'w=\sigma^{-1}(w)V',\\
 d'w=wd',\qquad d'^2=0,\qquad V'd'F'=d'
\end{gathered}
\]
for $w\in W$. Thus a graded left $R'$-module is a graded $W$-module equipped with operators satisfying these relations.
\end{definition}

It follows that $d'V'=pV'd'$ and $F'd'=pd'F'$. After reversal of the grading, the assignment $V'\mapsto F$, $F'\mapsto V$, $d'\mapsto d$ identifies $R'$ with the Raynaud ring defined using the automorphism $\sigma^{-1}$ of $W$ \cite[I, (1.6)]{IR}. Under this identification $V'$ plays the role of Frobenius and $F'$ that of Verschiebung. In particular, $F'$ defines the standard filtration. For a graded left $R'$-module $N$ and $n\ge1$, put
\begin{equation}\label{eq:primed-standard}
 \Fil^n N^j=F'^nN^j+d'F'^nN^{j+1},\qquad
 N_n=N/\Fil^nN,\qquad
 R'_n=R'/(F'^nR'+d'F'^nR').
\end{equation}
Here $R'_n$ is a graded \emph{right} $R'$-module. The differential $d'$ makes each quotient $N_n=R'_n\otimes_{R'}N$ a complex of $W$-modules.

\begin{definition}\label{def:primed-profinite}
A graded $R'$-module $N$ is \emph{profinite} if, for each $j$, the map $N^j\to\varprojlim_nN_n^j$ is an isomorphism and each $N_n^j$ has finite $W$-length. We give $N^j$ the inverse-limit topology. A profinite module is \emph{coherent} if it is supported in finitely many degrees and its $d'$-cohomology is finite over $W$ in each degree. We call a profinite module concentrated in a single degree \emph{$F'$-finite}. Its topology is $F'$-adic and $N/F'N$ is finite-dimensional over $k$.
\end{definition}

Length always means length over $W$, even when $k$ is infinite. Boundedness is essential for the finite filtration below. For example, a copy of $k$ in each degree, with $F'=V'=d'=0$, gives a profinite module of unbounded support. See \cite[I, (2.1), (2.2), (3.9)]{IR}.

\subsection{Constituents and the c\oe ur}
Up to a shift of degree, there are three types of constituents supported in a single degree.
\begin{enumerate}
\item[$\mathrm I_a$.] A Dieudonn\'e module of finite length on which $F'$ is nilpotent.
\item[$\mathrm I_b$.] A finite free $W$-module with Dieudonn\'e operators on which $F'$ is topologically nilpotent for the $p$-adic topology.
\item[$\mathrm I_c$.] The module $S=k_\sigma[[F']]$ of formal series $\sum_{t\ge0}a_tF'^t$ with $a_t\in k$. The operator $F'$ shifts the series one place to the right and applies $\sigma$ to the coefficients, so $F'a=\sigma(a)F'$. Both $V'$ and $d'$ vanish.
\end{enumerate}
On a Dieudonn\'e module $N$ finite over $W$ with $F'$ topologically nilpotent, the $F'$-adic and $p$-adic topologies agree, since $p^nN\subset F'^nN$ and, for each $n$, $F'^mN\subset p^nN$ once $m$ is large enough. The torsion submodule and the torsion-free quotient are of types $\mathrm I_a$ and $\mathrm I_b$, respectively.

The constituent of type $\mathrm{II}_\ell$, for $\ell\in\Z$, is the elementary domino $U'_\ell$. It has $A=k[[x]]$ in degree $1$ and $B=k[[x]]$ in degree $0$. Let $\sigma$ act on coefficients and write $g_+$ for the power-series part of a Laurent series $g$. On $A$ set $F'g=x\sigma(g)$ and $V'=0$. On $B$ set $F'=0$ and $V'g=(x^{-1}\sigma^{-1}(g))_+$. The differential is the $k$-linear map
\[
 d'_\ell:A\longrightarrow B,\qquad d'_\ell(g)=(x^{-\ell}g)_+ .
\]
For $\ell\ge0$ it drops the first $\ell$ coefficients and reindexes the rest from zero. For $\ell<0$ it multiplies by $x^{-\ell}$. Hence $V'd'_\ell F'=d'_\ell$, and the kernel and cokernel of $d'_\ell$ have dimensions $\max(\ell,0)$ and $\max(-\ell,0)$, respectively. The standard topology on both terms is the $x$-adic topology. This is the conjugate form of \cite[I, (2.14.3)--(2.14.4)]{IR}.

For a graded $R'$-module $N$, put $Z^j=\ker(d':N^j\to N^{j-1})$ and $B^j=d'N^{j+1}$. Define its \emph{stable cycles}, \emph{saturated boundaries} and \emph{c\oe ur} by
\[
\begin{gathered}
 F'^{-\infty}Z^j=\bigcap_{s\ge0}\ker\big(d'F'^s:N^j\to N^{j-1}\big),\qquad
 V'^{\infty}B^j=\bigcup_{s\ge0}V'^sd'N^{j+1},\\
 \coeur^j(N)=F'^{-\infty}Z^j/V'^{\infty}B^j .
\end{gathered}
\]
Thus a cycle is stable if every iterate of $F'$ carries it to a cycle. The relation $V'd'F'=d'$ makes the union increasing, and $F'd'=pd'F'$ together with $d'V'=pV'd'$ places it inside the intersection. A \emph{domino} is a profinite module $A\xrightarrow{d'}B$ supported in two adjacent degrees for which the stable cycles in $A$ vanish and the saturated boundaries fill $B$.

\begin{theorem}[Elementary filtration]\label{thm:primed-filtration}
Every bounded profinite graded $R'$-module $N$ admits a finite filtration by profinite graded submodules whose successive quotients are shifts of constituents of types $\mathrm I_a$, $\mathrm I_b$, $\mathrm I_c$ or $\mathrm{II}_\ell$. The module $N$ is coherent if and only if every $\coeur^j(N)$ is finite over $W$, or equivalently, if and only if some such filtration has no factor of type $\mathrm I_c$. In that case no such filtration has a factor of type $\mathrm I_c$.
\end{theorem}

\begin{proof}
We recall the argument of \cite[I, (2.19)]{IR}, with $\sigma$ replaced by $\sigma^{-1}$. For each $j$, retain $N^q$ in degrees $q>j$, the stable cycles $F'^{-\infty}Z^j$ in degree $j$, and zero below $j$. These truncations are profinite graded submodules by \cite[I, (2.9), (2.11)(ii)]{IR}. As $j$ decreases they form an increasing filtration with successive quotients
\[
 N^{j+1}/F'^{-\infty}Z^{j+1}\longrightarrow F'^{-\infty}Z^j .
\]
Keeping the source and replacing the target by $V'^{\infty}B^j$ gives a domino by \cite[I, (2.9)]{IR}. The quotient is $\coeur^j(N)$ in degree $j$. It is $F'$-finite, since it is a closed submodule of the $F'$-finite module $N^j/V'^\infty B^j$ \cite[I, (2.3), (2.9)]{IR}.

An $F'$-finite module has $F'$-power torsion of finite length. After we divide out this torsion, the $p$-power torsion is a Cartier unipotent module with a finite filtration by copies of $S$, and the quotient by the $p$-power torsion is finite free over $W$ \cite[I, (2.3)--(2.6)]{IR}. For a nonzero domino $A\to B$, the proof of \cite[I, (2.15)]{IR} furnishes an elementary subdomino $U'_\ell$ whose source is generated topologically by an element of $A\setminus F'A$. The quotient is again a domino, and $\dim_k(A/F'A)$ decreases by one. Since $A$ is $F'$-finite and $F'$-adically separated, induction on this dimension terminates. Refining the truncation filtration proves the first assertion.

In the chain $B^j\subset V'^\infty B^j\subset F'^{-\infty}Z^j\subset Z^j$, the two outer successive quotients have finite length by \cite[I, (2.9)]{IR}. Consequently $Z^j/B^j$ is finite over $W$ if and only if $\coeur^j(N)$ is. In that case the torsion submodule and the free quotient of each c\oe ur suffice for the refinement, so no factor $S$ occurs. Conversely, the other constituents have $d'$-cohomology finite over $W$, and extensions preserve this property. The assertion about arbitrary filtrations follows from the proof of Theorem~\ref{thm:primed-tor}.
\end{proof}

\subsection{A Tor test for coherence}
We compute $\Tor_q(R'_n,N)=\Tor^{R'}_q(R'_n,N)$ in the graded category, with morphisms of degree zero. Recall that a tower $(X_n)_n$ vanishes as a pro-object if for each $n$ some transition $X_m\to X_n$ with $m\ge n$ is zero. Write ${}_\theta X$ for restriction of scalars along an automorphism $\theta$ of $W$. The degree-$j$ component of $\Tor_q(R'_n,N)$ is the cohomology in degree $-q$ of the complex
\begin{equation}\label{eq:primed-tor-complex}
 N^{j+1}\xrightarrow{u_n}{}_{\sigma^{-n}}(N^{j+1}\oplus N^j)\xrightarrow{v_n}N^j,\qquad
 \begin{aligned}
 u_n(z)&=(V'^nz,\,-V'^nd'z),\\
 v_n(x,y)&=d'F'^nx+F'^ny .
 \end{aligned}
\end{equation}
Indeed, $R'_n$ admits a graded free right resolution with terms $R'(1)$, $R'(1)\oplus R'$ and $R'$ in degrees $-2,-1,0$. Here $R'(1)$ is free on a generator of internal degree $-1$. The maps are given by left multiplication as in \eqref{eq:primed-tor-complex}, with the indicated twist on the middle term. The identity $F'^nV'^n=p^n$ gives $v_nu_n=0$, and exactness follows from the normal forms in \cite[I, (3.2.1)--(3.4)]{IR} after exchanging the operators. The transition from $n+1$ to $n$ acts by
\begin{equation}\label{eq:primed-tor-transition}
 p,\qquad (F',F'),\qquad 1
\end{equation}
in degrees $-2,-1,0$, respectively. These maps are $W$-linear with the indicated twists, commute with the differentials and lift $R'_{n+1}\to R'_n$. In particular, $\Tor_0(R'_n,N)=N_n$ and $\Tor_q(R'_n,N)=0$ for $q>2$.

\begin{lemma}\label{lem:primed-tor-pieces}
For a constituent $N$ of type $\mathrm I_a$, $\mathrm I_b$ or $\mathrm{II}_\ell$, all groups $\Tor_q(R'_n,N)$ have finite length, and the towers $(\Tor_q(R'_n,N))_n$ vanish as pro-objects for $q=1,2$. For $S$ in degree $0$, both $\Tor_1(R'_n,S)$ and $\Tor_2(R'_n,S)$ are concentrated in degree $-1$, where they are ${}_{\sigma^{-n}}S$ and $S$ with transitions $F'$ and $0$, respectively.
\end{lemma}

\begin{proof}
For $A$ concentrated in degree $0$, \eqref{eq:primed-tor-complex} gives $\ker F'^n$ in degree $0$ and $A/V'^nA$ in degree $-1$ for $\Tor_1$, both with the middle scalar twist. The only possible contribution to $\Tor_2$ is $\ker V'^n$ in degree $-1$. For type $\mathrm I_a$, the transition operators $F'$ and $p$ are nilpotent. For type $\mathrm I_b$, both $F'$ and $V'$ are injective. The quotient $A/V'^nA$ has finite length since $p^nA\subset V'^nA$, and the maps to this quotient eventually vanish since $F'^tA\subset p^nA$ for large $t$. The formulas for $S$ follow from $V'=0$ and the injectivity of $F'$.

For $U'_\ell=(A\to B)$, the only possible contribution to $\Tor_1$ is in degree $0$. Up to the scalar twist it is $\ker(d'_\ell F'^n)\oplus B/V'^nd'_\ell A$, of length $\max(|\ell|-n,0)$, so it vanishes for $n\ge|\ell|$. The terms of $\Tor_2$ in degrees $0$ and $-1$ are $\ker(V'^nd'_\ell:A\to B)$ and $\ker(V'^n:B\to B)$, of dimensions $\max(n+\ell,0)$ and $n$, respectively. All transitions on $\Tor_2$ are multiplication by $p=0$. This recovers \cite[I, (3.5)--(3.7)]{IR}.
\end{proof}

\begin{theorem}[Coherence and pro-Tor]\label{thm:primed-tor}
For a bounded profinite graded $R'$-module $N$, the following conditions are equivalent.
\begin{enumerate}
\item $N$ is coherent.
\item Some elementary filtration of $N$ has no factor of type $\mathrm I_c$.
\item $\Tor_1(R'_n,N)$ has finite length for some $n\ge1$.
\item $\Tor_2(R'_n,N)$ has finite length for some $n\ge1$.
\item $\Tor_q(R'_n,N)$ has finite length for every $q\ge0$ and $n\ge1$.
\item The pro-object $(\Tor_1(R'_n,N))_n$ vanishes.
\end{enumerate}
When these conditions hold, $(\Tor_q(R'_n,N))_n$ vanishes as a pro-object for every $q>0$.
\end{theorem}

\begin{proof}
The finite-level criteria are those of \cite[I, (3.8)]{IR}. We give the argument to see how the transition maps enter. By the first part of Theorem~\ref{thm:primed-filtration}, (1) and (2) are equivalent. Lemma~\ref{lem:primed-tor-pieces} and the long exact sequences of Tor show that (2) implies (5) and the vanishing of every positive Tor pro-object. It remains to detect a factor of type $\mathrm I_c$ under each of the tests (3), (4) and (6).

Suppose that such a factor occurs. Its last occurrence in an increasing elementary filtration gives exact sequences
\[
 0\to A\to N\to G\to0,\qquad 0\to A_0\to A\to S\to0,
\]
where we suppress a shift of $S$. All constituents of $G$ are coherent and $A_0$ is bounded and profinite. For every $m\ge n$, consider the composite
\[
 \Tor_1(R'_m,A)\longrightarrow\Tor_1(R'_m,S)\xrightarrow{F'^{m-n}}\Tor_1(R'_n,S).
\]
The first arrow has cokernel of finite length, since this cokernel embeds in $\Tor_0(R'_m,A_0)$. The second arrow is injective. The composite therefore has image of infinite length. By naturality it factors through $\Tor_1(R'_n,A)$, whose map to $\Tor_1(R'_n,N)$ has kernel of finite length, being a quotient of $\Tor_2(R'_n,G)$. Hence the transition $\Tor_1(R'_m,N)\to\Tor_1(R'_n,N)$ itself has image of infinite length for every $m\ge n$. This rules out (3) and (6).

For (4), use the first occurrence instead. We obtain $0\to G_0\to N\to A'\to0$, where $G_0$ has only coherent constituents and $S\subset A'$. Since the resolution has length two, $\Tor_2(R'_n,S)$ injects into $\Tor_2(R'_n,A')$. The cokernel of $\Tor_2(R'_n,N)\to\Tor_2(R'_n,A')$ embeds in $\Tor_1(R'_n,G_0)$ and hence has finite length. It follows that $\Tor_2(R'_n,N)$ has infinite length for every $n$. This proves the remaining implications and shows that the occurrence of type $\mathrm I_c$ is independent of the filtration.
\end{proof}

\begin{example}
For the coherent module $k$ in degree zero with $F'=V'=0$, the group $\Tor_1(R'_n,k)$ is a copy of $k$, up to scalar twist, in each of degrees $0$ and $-1$ at every level. All transitions are zero. For $S$, the transitions on $\Tor_1$ are injective, yet the inverse limit vanishes since $\bigcap_nF'^nS=0$. Replacing the pro-object in (6) by its inverse limit would therefore lose the distinction between these two examples. The second Tor pro-object also vanishes for $S$.
\end{example}

In fact, for a bounded profinite $N$, the inverse limit of $\Tor_1(R'_n,N)$ always vanishes. To see this, induct on an elementary filtration. For a short exact sequence $0\to A\to N\to C\to0$ with $C$ elementary, the sequence of towers
\[
 0\longrightarrow \big(\Tor_1(R'_n,A)\big)_n
 \longrightarrow \big(\Tor_1(R'_n,N)\big)_n
 \longrightarrow \big(\Tor_1(R'_n,C)\big)_n
\]
is exact in the pro-category, since the second Tor tower of $C$ is pro-zero even for $C=S$. The result follows by left exactness of the limit and the computations above. Consequently condition (6) can also be expressed as the Mittag--Leffler condition on the first Tor tower, because in a countable Mittag--Leffler tower the image of the limit in each term is the stable image.

Reversing the grading and the scalar automorphism and replacing $(F',V',d')$ by $(V,F,d)$ gives the corresponding statements over $R$. Coherent modules form an abelian subcategory closed under extensions \cite[I, (3.10)--(3.10.1)]{IR}. Thus $\Dc$ is the full subcategory of the derived category of graded left $R$-modules consisting of objects with bounded coherent cohomology.

\section{The conjugate filtration}\label{sec:filtration}

The conjugate filtration arises by unfolding left multiplication by $d$ on $R_n$ and truncating the resulting complex. At a fixed Witt length the Cartier isomorphism identifies its cohomology with a twist of $R_n$ itself. What becomes of restriction under this identification? The answer determines the inverse system from which we construct the filtration, compare it with the crystalline Leray filtration, and read off the Frobenius slopes of its graded pieces.

\subsection{The universal Cartier isomorphism}\label{sec:cartier}
For graded right modules we use unsigned shifts, $X(q)^i=X^{i+q}$. For $n\ge1$ let
\[
 I_n=V^nR+dV^nR,\qquad R_n=R/I_n ,
\]
where $I_n$ is a graded right ideal. Left multiplication by $d$ induces a right $R$-linear map $R_n\to R_n(1)$. Write $Z_n=\ker d$, $B_n=\im\big(R_n(-1)\xrightarrow{d}R_n\big)$ and $Q_n=Z_n/B_n$. All three graded right modules carry a compatible left $W$-action. We write $\sigma_*X$ for restriction of this action along $\sigma$, leaving the right action unchanged.

The normal forms of \cite[I, \S1]{IR} give left $W$-bases
\[
 e_t=\begin{cases}F^t&t\geq0,\\V^{-t}&t<0,\end{cases}
 \qquad
 f_t=\begin{cases}F^td&t\geq0,\\dV^{-t}&t<0,\end{cases}
\]
of $R^0$ and $R^1$, respectively. Put $w_n(t)=\max(0,\min(n,n+t))$. In $R_n$ the coefficient module at index $t$ is $W/p^{w_n(t)}W$ in both degrees: in degree zero because $V^ne_{t+n}=p^{w_n(t)}e_t$, and in degree one because $V^nf_{t+n}=p^nf_t$, while $dV^ne_{t+n}$ contributes $p^{\max(0,n+t)}f_t$ for $t<0$ and a multiple of $p^nf_t$ otherwise. Since $de_t=p^{\max(t,0)}f_t$, the summands of $Q_n$ vanish for $t\le0$. For $t>0$ they are
\[
 Q_n^0(t)=p^{\max(0,n-t)}(W/p^n)e_t,\qquad
 Q_n^1(t)=(W/p^{\min(n,t)})f_t .
\]

\begin{proposition}[Cartier isomorphism]\label{prop:cartier}
Left multiplication by $F^n$ induces an isomorphism of graded $(W,R)$-bimodules
\[
 \alpha_n:\sigma_*^{-n}R_n\xrightarrow{\ \sim\ }Q_n .
\]
In these coordinates, restriction $Q_{n+1}\to Q_n$ is induced by $F:R_{n+1}\to R_n$.
\end{proposition}

\begin{proof}
Since $p^nR_n=0$, the identities $dF^n=p^nF^nd$, $F^nV^n=p^n$ and $F^ndV^n=d$ show that $F^n$ takes representatives to cycles and changes of representative to boundaries. In degree zero it sends $e_t$ to $e_{t+n}$ for $t\ge0$ and $e_{-a}$ to $p^ae_{n-a}$ for $0<a<n$. In degree one it sends $f_t$ to $f_{t+n}$. The coefficient modules computed above give bijectivity in each summand. Left multiplication by $F^n$ is right $R$-linear and $\sigma^n$-semilinear on the left. The identity $F^{n+1}x=F^n(Fx)$ gives the transition formula.
\end{proof}

Write $\Rcal,\Bcal,\Zcal,\Qcal$ for the systems $(R_n)_n$, $(B_n)_n$, $(Z_n)_n$, $(Q_n)_n$ with transitions induced by restriction on $R_n$. On $\Zcal$ the operator $F$ is invertible as a pro-morphism. Its inverse $s$ is represented by maps $Z_{m+1}\to Z_m$ acting by $\sigma^{-1}$ on coefficients and lowering the indices of $e_t$ and $f_t$ by one. In degree zero only $t>0$ occurs, and the coefficient at $e_t$ is divisible by $p^{\max(0,m+1-t)}$. This gives a cycle at level $m$, with the term at $t=1$ disappearing. In degree one we use $w_m(t-1)\le w_{m+1}(t)$. Right $R$-linearity can be checked on the generators. The relevant products are
\[
 \begin{array}{c|ccc}
       & F & V & d\\ \hline
 f_t & pf_{t+1} & f_{t-1} & 0\\
 e_t\ (t>0) & e_{t+1} & pe_{t-1} & f_t .
 \end{array}
\]
For $t=1$ every product involving the exceptional $e_0$ vanishes after reduction by the divisibility just noted. Right multiplication by $w\in W$ acts at index $t$ by $\sigma^t(w)$. The formulas give restriction on composing with $F$ in either order, and $sd=dV$ in the pro-category. Thus $s$ and $pF$ preserve $\Bcal$ and induce
\[
 V'=s,\qquad F'=pF\qquad\text{on }\Qcal,\qquad F'V'=V'F'=p .
\]

The exact sequence of graded right modules
\begin{equation}\label{eq:two-extension}
 0\longrightarrow Q_n\longrightarrow R_n/B_n
 \xrightarrow{d}Z_n(1)\longrightarrow Q_n(1)\longrightarrow0
\end{equation}
defines a morphism $\delta_n:Q_n(1)\to Q_n[2]$. It factors through $B_n(1)[1]$. The second factor lifts to $Z_n[2]$, since the extension of $B_n(1)$ by $Q_n$ is the pushout of $0\to Z_n\to R_n\to B_n(1)\to0$ along $Z_n\to Q_n$. The composite $Z_n\to Q_n\to B_n[1]$ is zero, so the square of $\delta_n$ vanishes after the appropriate internal shift. Write $\delta$ for the resulting pro-class.

We specify the sign of $\delta_n$ by the roof with middle complex $[Q_n\to R_n/B_n\to Z_n(1)]$ in degrees $-2,-1,0$ and projections to $Q_n(1)$ and $Q_n[2]$. After tensoring with a free left resolution, lift a class in row $j$ to a cochain $z$ of horizontal cycles and choose $y$ with $dy=\partial z$. Writing $D$ for the total differential, we find
\[
 D\big(z+(-1)^{j+1}y\big)=(-1)^j(\partial z-dy)+\partial y=\partial y .
\]
In the roof the corresponding cocycle is $(-\partial y,-y,z)$, with its first two entries taken in the indicated quotients. Indeed, the two cancellations in its differential are $-\partial y+\partial y=0$ and $-dy+\partial z=0$, and the projection to the left endpoint gives $-\partial y$. Thus the unscaled transgression is $-\delta_n$. We multiply the identification of row $j$ with $\mathrm{H}^a(Q^j(M))$ by $(-1)^j$ throughout. In these coordinates $d_2=\delta$ and the actions of $F'$ and $V'$ are unchanged. Proposition~\ref{prop:transgression-formula} gives the corresponding calculation on a right resolution.

\begin{proposition}\label{prop:finite-level}
Suppose that the graded modules $\mathrm{H}^a(M)$ are coherent and that $\mathrm{H}^a(M)^j$ vanishes outside $[u,v]\times[c,b]$. The groups $\mathrm{H}^a((R_n\tp M)^j)$ and $\mathrm{H}^a((Q_n\tp M)^j)$ have finite $W$-length and vanish unless $u-2\le a\le v$ and $c\le j\le b+1$. In particular, if
\[
 Q^j(M)=\Rlim_n(Q_n\tp M)^j,\qquad E^{a,j}=\mathrm{H}^a(Q^j(M)),
\]
then $E^{a,j}=\varprojlim_n\mathrm{H}^a((Q_n\tp M)^j)$.
\end{proposition}

\begin{proof}
The graded free resolution of $R_n$ in \cite[I, (3.2)]{IR} is concentrated in cohomological degrees $-2,-1,0$ and has the form
\begin{equation}\label{eq:resolution}
 R(-1)\xrightarrow{z\mapsto(F^nz,-F^ndz)}
 \sigma_*^n(R(-1)\oplus R)
 \xrightarrow{(x,y)\mapsto dV^nx+V^ny}R .
\end{equation}
The shifts give the asserted bounds. Filtering $M$ by its cohomology and applying the Tor criterion \cite[I, (3.8)--(3.9)]{IR} gives finite length. Proposition~\ref{prop:cartier} transfers both conclusions to $Q_n$. Finally, the finite-length groups form a Mittag--Leffler system, so the first derived inverse limit in Milnor's exact sequence vanishes.
\end{proof}

\subsection{The filtration and its abutment}\label{sec:global}
Fix $M\in\Dc$ and choose $u,v,c,b$ as in Proposition~\ref{prop:finite-level}. We may represent $M$ by a complex $N$ supported in the same rectangle, since taking the graded submodule in degrees $\ge c$ and then dividing by its submodule in degrees $>b$ are exact operations. Canonical truncation gives the cohomological bounds. Choose a bounded-above resolution $P\to N$ by graded free modules with generators in degrees $\ge c$. This is possible since each successive kernel still vanishes below $c$.

Unfold left multiplication by $d$ into the cochain complex $K_n$ of graded right modules with $K_n^q=R_n(q)$. Put
\begin{align}
 C_{n,\le j}(M)&=
 \Tot\Big(\big((\tau_{\le j}K_n)\otimes_R P\big)^0\Big),
 &
 C_{\le j}(M)&=\Rlim_n C_{n,\le j}(M),\label{eq:gl-real}\\
 Q^j(M)&=\Rlim_n (Q_n\tp M)^j.\notag
\end{align}
Here $\tau$ denotes canonical truncation in the unfolded degree, and the superscript $0$ selects internal degree zero. Before totalization, column $q<j$ is $(R_n\otimes_RP)^q$ and column $j$ is $(Z_n\otimes_RP)^j$. The columns below $c$ vanish, so only finitely many columns enter each totalization in \eqref{eq:gl-real}. In column $q$ the total differential is $d+(-1)^q\partial$, where $\partial$ is the differential of $P$. A homotopy $h$ between maps of resolutions induces the homotopy $(-1)^qh$ in column $q$, compatibly in $n$ and $j$. This gives functoriality in $M$.

\begin{proposition}\label{prop:gl-abutment}
The natural maps $C_{\le j-1}(M)\to C_{\le j}(M)$ have cofibers $Q^j(M)[-j]$. The step $C_{\le j}(M)$ vanishes for $j<c$ and maps by a natural equivalence to $\Tot M$ for $j\ge b+1$. The resulting spectral sequence
\[
 E_2^{a,j}=\mathrm{H}^a(Q^j(M))=\varprojlim_n \mathrm{H}^a\big((Q_n\tp M)^j\big)
 \quad\Longrightarrow\quad \mathrm{H}^{a+j}(\Tot M)
\]
converges strongly. Its differentials have bidegree $(r,1-r)$, and its second page is supported in $u-2\le a\le v$ and $c\le j\le b+1$.
\end{proposition}

To identify the abutment we need a support estimate for boundaries.

\begin{lemma}\label{lem:gl-boundary}
As a graded right $R$-module, $B_n$ admits a finite free resolution of length at most two with all generators in internal degree one. In particular, $\mathrm{H}^a((B_n\tp M)^q)$ vanishes unless $u-2\le a\le v$ and $c+1\le q\le b+1$.
\end{lemma}

\begin{proof}
The normal forms show that $B_n$ is concentrated in degree one and has finite $W$-length on either side, since the two scalar actions at index $t$ differ by $\sigma^t$. The formulas $f_tF=pf_{t+1}$ and $f_tV=f_{t-1}$ show that $F^n$ and $V^n$ both kill $B_n$. For $V^n$, note that it moves the terms with $t\le0$ below the cutoff $-n+1$. For $0<t<n$ the coefficients of boundaries are divisible by $p^t$, and the target summand at $t-n$ has length $t$. As $F$ and $V$ commute and normalize $W$, the ideal they generate in $R^0$ acts nilpotently on $B_n$. Filtering by its powers and refining the resulting finite-dimensional $k$-spaces gives a filtration with factors $k$ in degree one.

In internal degree zero, the right module $k$ has the graded free resolution
\[
 0\longrightarrow R\xrightarrow{z\mapsto(Vz,-Fz)}
 R^2\xrightarrow{(x,y)\mapsto Fx+Vy}R\longrightarrow k
 \longrightarrow0 .
\]
In degree zero, left multiplication by $F$ and by $V$ is injective, and the normal forms give $FR^0\cap VR^0=pR^0$. In degree one, exactness follows from the invertibility of left multiplication by $F$. Shift the resolution to degree one and apply the graded horseshoe lemma to the filtration of $B_n$. Tensoring the resulting resolution with $N$ gives the stated bounds.
\end{proof}

\begin{proof}[Proof of Proposition~\textup{\ref{prop:gl-abutment}}]
At level $n$ the quotient of successive truncations in \eqref{eq:gl-real} is the inclusion $(B_n\otimes_RP)^j\hookrightarrow(Z_n\otimes_RP)^j$ in columns $j-1,j$. Since $P$ is termwise flat, projection to $(Q_n\otimes_RP)^j[-j]$ is a quasi-isomorphism. The derived inverse limit preserves these triangles.

Write $\Totp$ for totalization by products along the diagonals. For double complexes bounded below in column degree, $\Totp$ preserves columnwise quasi-isomorphisms: in the cone of such a map, the quotient retaining only the first finitely many columns has acyclic total complex. These quotients form a tower with degreewise surjective transitions, so its inverse limit is acyclic by Milnor's exact sequence.

The inclusion of the truncated complex induces a map
\[
 C_{n,\le j}(M)\longrightarrow\Totp(R_n\otimes_RP).
\]
Its cokernel begins in column $j$ with $(B_n\otimes_RP)^{j+1}$, followed by $(R_n\otimes_RP)^q$ for $q>j$. For $j\ge b+1$, Lemma~\ref{lem:gl-boundary} gives acyclicity of the first column and Proposition~\ref{prop:finite-level} gives acyclicity of all the others. The map is therefore a quasi-isomorphism.

Put $\widehat P=\varprojlim_n(R_n\otimes_RP)$. The transitions are degreewise surjective, so the ordinary limit computes the derived inverse limit in each column. By Ekedahl's completeness theorem \cite[\S1.5]{MR}, the map $P\to\widehat P$ is a columnwise quasi-isomorphism. Products commute with inverse limits and preserve surjections. Thus for $j\ge b+1$ we obtain natural equivalences
\[
 C_{\le j}(M)\simeq\Totp(\widehat P)\xleftarrow{\ \sim\ }\Totp(P)\xrightarrow{\ \sim\ }\Tot(N).
\]
Only the unbounded resolution and its completion require products. The bounded representative $N$ has a finite totalization.

We have obtained a finite filtration. In the conjugate indexing, the map from one graded piece to the preceding one raises the cohomological index by two and lowers the row index by one, so the first differential is $d_2$. Proposition~\ref{prop:finite-level} gives the inverse-limit description of the second page and the asserted bounds.
\end{proof}

\subsection{Comparison with the crystalline Leray filtration}\label{sec:geom-comparison}
Let $X$ be smooth and proper over $k$. Regard $\mathcal E=W\Omega_X^\bullet$ as a sheaf of graded left $R$-modules on the Zariski site of $X$, with its differential included in the $R$-action. Put $M_X=R\Gamma(X,\mathcal E)$, taking derived sections in each internal degree. By Illusie and Raynaud \cite[II, Theorem~2.2]{IR}, $M_X$ belongs to $\Dc$.

\begin{theorem}\label{thm:filtered-geometric}
For every $n\ge1$ and every $j$ there is a canonical isomorphism
\[
 C_{n,\le j}(M_X)\ \simeq\ R\Gamma\big(X,\tau_{\le j}W_n\Omega_X^\bullet\big),
\]
where $\tau_{\le j}$ on the right is canonical truncation of the complex of sheaves. These isomorphisms respect inclusions of filtration steps and restriction in $n$. They identify the conjugate spectral sequence of $M_X$ from $E_2$ onwards, including the filtration on the abutment, with that of Illusie and Raynaud.
\end{theorem}

\begin{proof}
Both sides vanish for $j<0$. For $j\ge0$ put $K_{n,[0,j]}=\tau_{\ge0}\tau_{\le j}K_n$ and take internal degree zero after every tensor product with this complex. Then $K_{n,[0,j]}\tp M_X$ computes $C_{n,\le j}(M_X)$. Indeed, if we resolve $M_X$ by graded free modules generated in nonnegative internal degrees, then after tensoring all negative columns vanish in internal degree zero, and so does the submodule $B_n$ divided out in column zero, since $B_n$ is concentrated in internal degree one.

The complex $K_{n,[0,j]}$ is perfect as a complex of graded right $R$-modules. Its canonical filtration has successive quotients $Q_n(r)[-r]$ for $0\le r\le j$, and each is perfect by Proposition~\ref{prop:cartier} and \eqref{eq:resolution}. It follows that the projection morphism
\[
 K_{n,[0,j]}\tp R\Gamma(X,\mathcal E)\longrightarrow R\Gamma\big(X,K_{n,[0,j]}\tp\mathcal E\big)
\]
is an isomorphism in the specified internal degree. For a shifted copy of $R$ this follows from the definition of graded derived sections. The assertion is preserved under shifts, cones and direct summands, and the morphism is natural in the first factor.

We next construct a morphism of complexes of sheaves
\[
 \big(K_{n,[0,j]}\tp\mathcal E\big)^0\longrightarrow\tau_{\le j}W_n\Omega_X^\bullet .
\]
Use a common flat resolution of $\mathcal E$ and compose the map from the derived to the ordinary tensor product with evaluation $x\otimes\omega\mapsto x\omega$ modulo $V^n\mathcal E+dV^n\mathcal E$. The identity $d(x\omega)=(dx)\omega$ gives a cochain map and sends the top column to cycles. A boundary in the bottom column evaluates in degree zero to the differential of a form of degree $-1$, hence to zero. These maps commute with the transitions in both $j$ and $n$. For successive steps $r-1$ and $r$, the induced morphism on cofibers, omitting the common shift $[-r]$, is
\[
 (Q_n\tp\mathcal E)^r\longrightarrow\mathcal H^r(W_n\Omega^\bullet_X),\qquad
 [x]\otimes\omega\longmapsto[x\omega].
\]
Indeed, evaluation commutes with projection from cycles to their classes modulo boundaries.

By Proposition~\ref{prop:cartier}, the source is $\sigma_*^{-n}(R_n\tp\mathcal E)^r$. Derived reduction \cite[II, Theorem~1.2]{IR} identifies it with $\sigma_*^{-n}W_n\Omega_X^r$ in cohomological degree zero. The morphism sends a form with local lift $\omega$ to $[F^n\omega]$. This is precisely the higher Cartier isomorphism \cite[III, Proposition~1.4]{IR}. Induction on $j$ and the projection formula now give the comparison at each finite level.

For the crystalline-to-Zariski morphism $u_n$, the comparison $Ru_{n*}\mathcal O_{X/W_n}\simeq W_n\Omega_X^\bullet$ identifies the truncation filtration with the Leray filtration \cite[III, (1.5.1) and (2.1.1)]{IR}. On graded pieces, evaluation uses the natural projections. We therefore apply the same sign $(-1)^j$ on both sides when passing to the row coordinates of Section~\ref{sec:cartier}. The finite-level $E_2$-terms have finite $W$-length by \cite[III, Lemma~2.1.2]{IR}. By the finite filtration, so do the cohomology groups of the filtration steps, the abutments and all their subquotients. The resulting towers are Mittag--Leffler, so derived inverse limits of the filtered diagrams give the inverse-limit spectral sequence of \cite[III, (2.1.3)]{IR}.
\end{proof}

\begin{corollary}[Geometric cycles and boundaries at a given Witt length]\label{cor:geometric-ZB}
For each $i$, the objects $(Z_n\tp M_X)^i$, $(B_n\tp M_X)^i$ and $(Q_n\tp M_X)^i$ identify canonically with the derived global sections of $ZW_n\Omega_X^i$, $BW_n\Omega_X^i$ and $\mathcal H^i(W_n\Omega_X^\bullet)$, respectively. These identifications respect restriction and the connecting morphisms of the two short exact sequences of sheaves.
\end{corollary}

\begin{proof}
Using the same flat resolution of $\mathcal E$, evaluation for $R_n,Z_n,B_n,Q_n$ gives morphisms from the two derived triangles to the corresponding triangles of sheaves. More explicitly, the two sequences of sheaves to which we compare the triangles are
\[
 \begin{aligned}
 0&\longrightarrow ZW_n\Omega_X^i\longrightarrow W_n\Omega_X^i
 \xrightarrow{\ d\ }BW_n\Omega_X^{i+1}\longrightarrow0,\\
 0&\longrightarrow BW_n\Omega_X^i\longrightarrow ZW_n\Omega_X^i
 \longrightarrow\mathcal H^i(W_n\Omega_X^\bullet)\longrightarrow0 .
 \end{aligned}
\]
The preceding proof gives the comparison for $R_n$ and $Q_n$. Both boundary objects vanish in degrees $i\le0$, since the resolution of $B_n$ in Lemma~\ref{lem:gl-boundary} has all generators in degree one and $\mathcal E$ vanishes in negative degrees. Given the boundary comparison in degree $i$, the triangle for $B_n\to Z_n\to Q_n$ gives the cycle comparison in degree $i$. The triangle for $Z_n\to R_n\to B_n(1)$ then gives the boundary comparison in degree $i+1$. This proves the assertion for sheaves by induction. Lemma~\ref{lem:gl-boundary} gives perfectness of $B_n$ on the right, and the first triangle gives that of $Z_n$. The projection formula thus applies to both. Since evaluation commutes with $F$ and $V$, it also intertwines the induced operators on geometric boundaries.
\end{proof}

\subsection{Frobenius slopes}\label{sec:slopes}
In internal degree $q$ the rational Frobenius on $\Tot M$ is $\Phi=p^qF$. To see that it preserves the conjugate filtration even when $c<0$, fix $e\ge\max(0,1-c)$. In each column $q\ge c$ use $p^{q+e}F$ from level $n+1$ to level $n$. By $dF=pFd$ these maps commute with the total differential. They preserve cycles and commute with restriction, hence act on every $C_{\le j}(M)$. On the $j$th graded piece the operator is $p^{j+e-1}F'$, since $F'=pF$ on $\Qcal$. Under the equivalences of Proposition~\ref{prop:gl-abutment} it acts by $p^{q+e}F$ on $N$, as $F\otimes x=1\otimes Fx$ for $x$ in $P$. After dividing by $p^e$ we obtain the two normalizations
\[
 \Phi=p^qF\quad\text{on column }q,\qquad
 \Phi=p^{j-1}F'\quad\text{on the conjugate graded piece in row }j .
\]

\begin{theorem}\label{thm:gl-slopes}
For every $M\in\Dc$, the conjugate spectral sequence degenerates at $E_2$ after inverting $p$. Let $P_j$ denote the induced increasing filtration on total cohomology. There are canonical identifications of isocrystals
\[
 P_j \mathrm{H}^m(\Tot M)_K=\mathrm{H}^m(\Tot M)_{K,\,\mathrm{slopes}\le j},
 \qquad
 E_2^{m-j,j}\otimes_WK\simeq \mathrm{H}^m(\Tot M)_{K,\,(j-1,j]}
\]
for every $m$. Integrally, the $p$-power torsion in $E_2^{a,j}$ has bounded exponent, and the quotient by this torsion is finite over $W$.
\end{theorem}

\begin{proof}
First let $L$ be a Dieudonn\'e module, finite free over $W$, with $V$ topologically nilpotent. Place it in internal degree $t$ and cohomological degree zero. Since both $F$ and $V$ are injective, only two groups can be nonzero in the calculation by \eqref{eq:resolution}. In Cartier coordinates their towers are
\begin{equation}\label{eq:gl-two-towers}
\begin{array}{c|c|c}
 (a,j)&\mathrm{H}^a((Q_n\tp L)^j)&\text{transition from }n+1\text{ to }n\\ \hline
 (0,t)&\sigma_*^{-n}(L/V^nL)&F\\
 (-1,t+1)&L/F^nL&\text{quotient map}.
\end{array}
\end{equation}
Indeed, $F:R_{n+1}\to R_n$ lifts to $(F,\operatorname{diag}(1,p),F)$ in resolution degrees $-2,-1,0$, by $FdV=d$ and $dF=pFd$. In internal degree $t+1$, only the first summand of the middle term contributes. Its scalar twist cancels that of Cartier, and the transition is induced by the identity on $L$.

If all slopes of $L_K$ are zero, the linearization of $F$ has unit determinant, so $F$ is bijective on $L$. Then $V^nL=p^nL$, and only $(0,t)$ contributes in the limit. The isomorphism from $L$ to this limit sends $x$ to $(F^{-n}x\bmod p^nL)_n$.

If all slopes are positive, $F$ is topologically nilpotent. For fixed $n$ and sufficiently large $r$ we have $F^rL\subset p^nL\subset V^nL$. The first tower is therefore pro-zero. As $p^nL\subset F^nL$ as well, the $F$-adic and $p$-adic topologies coincide. The second tower has limit $L$, now in bidegree $(-1,t+1)$.

In either case a single row contributes to total degree $t$, and the identification of the abutment gives Frobenius $p^tF$ on $L_K$. Topological nilpotence of $V$ places the slopes of $F$ in $[0,1)$. Thus the integer slope $t$ occurs in row $t$, whereas the slopes strictly between $t$ and $t+1$ occur in row $t+1$.

For general $L$, its intersection with the slope-zero subisocrystal of $L_K$ is a saturated $F,V$-stable submodule. The quotient is free over $W$ and has positive slopes, so the two calculations apply to the end terms of this short exact sequence. The other constituents in the elementary filtration are finite-length modules and shifts of elementary dominoes \cite[\S1.3]{MR}. A power of $p$ kills each of these and hence also its image under the additive functors $Q^j$. Applying the long exact cohomology sequences first to the elementary filtrations and then to the Postnikov filtration of $M$ gives the slope bound $(j-1,j]$ for $\mathrm{H}^a(Q^j(M))_K$ with Frobenius $\Phi$.

The integral assertion passes through the same filtrations, because a $W$-module $T$ has the stated finiteness property precisely when $p^sT$ is finite over $W$ for some $s$. Since $W$ is noetherian, this condition passes to subquotients. For an extension of $T''$ by $T'$, lift generators of a finite $p^sT''$ to $T$ and let $D$ be their span. Then $p^sT\subset D+T'$, so $p^{s+r}T$ is finite whenever $p^rT'$ is finite.

Each $d_r$ for $r\ge2$ commutes with $\Phi$ and lowers $j$ by $r-1$. Isocrystals with disjoint slope intervals admit no nonzero morphisms between them, so all these differentials vanish rationally. The $j$th graded piece of the abutment therefore has slopes in $(j-1,j]$. The canonical slope decomposition over a perfect field identifies the filtration and its quotients as claimed.
\end{proof}

\subsection{The ordinary spectral sequence and its c\oe ur}\label{sec:ordinary}
For a bounded representative of $M$, let $M^{i,j}$ denote the component in internal degree $i$ and cochain degree $j$. The decreasing filtration of the total complex by columns of internal degree at least $i$ gives the ordinary spectral sequence
\[
 {}'E_1^{i,j}=\mathrm{H}^j(M)^i\quad\Longrightarrow\quad \mathrm{H}^{i+j}(\Tot M),
 \qquad {}'d_1=\mathrm{H}^j(d),
\]
where we identify the cycles and boundaries for $(-1)^i\partial$ with those for $\partial$. When both spectral sequences occur, we use a single prime for the ordinary sequence and a double prime for the conjugate sequence, as in ${}'E_1,{}'d_1$ and ${}''E_2,{}''d_2$.

The $j$th row of the first page is the coherent graded module $\mathrm{H}^j(M)$ with its operators $F,V,d$. Write ${}'Z_2=\ker{}'d_1$ and ${}'B_2=\im{}'d_1$, suppressing the bidegree. The \emph{stable cycles} and \emph{saturated boundaries} are
\[
 V^{-\infty}{}'Z_2=\bigcap_{b\ge0}V^{-b}({}'Z_2),
 \qquad F^\infty{}'B_2=\bigcup_{b\ge0}F^b({}'B_2),
\]
where $V^{-b}$ denotes inverse image. By $FdV=d$ the union is increasing and lies in the intersection. The quotient of the intersection by the union is the \emph{ordinary c\oe ur}. The domino attached to the arrow from $(i-1,j)$ to $(i,j)$ has source and target
\[
 \mathrm{H}^j(M)^{i-1}/V^{-\infty}{}'Z_2^{i-1,j}\qquad\text{and}\qquad F^\infty{}'B_2^{i,j},
\]
respectively, even when the adjacent differentials are nonzero. On the conjugate page we replace $(V,F,d_1)$ by $(F',V',d_2)$. The cycles and boundaries now carry the subscript $3$, giving stable cycles $F'^{-\infty}{}''Z_3$ and saturated boundaries $V'^{\infty}{}''B_3$.

For comparison with Theorem~\ref{thm:gl-slopes}, recall the ordinary slope formula ${}'E^{i,j}_{1,K}\simeq\mathrm{H}^{i+j}(\Tot M)_{K,[i,i+1)}$, with total Frobenius $p^iF$ on column $i$ \cite[\S\S1.9--1.11]{MR}. The two domino terms on either side of the c\oe ur have bounded $p$-exponent, and on the torsion-free quotient of the c\oe ur $F$ and $V$ are integral, with $V$ topologically nilpotent; so the slopes of $F$ lie in $[0,1)$. The differentials commute with the total Frobenius, hence vanish rationally, since distinct columns have disjoint slope intervals, and the canonical slope decomposition identifies the filtration. In what follows we distinguish this rational decomposition from the integral $F$-bijective part of the c\oe ur.

\section{Truncations, modifications and the transgression}\label{sec:truncations}

The transgression can already be described on the universal complex. On its canonical truncations, suitable powers of $p$ let Frobenius and Verschiebung act all the way to the last term. These operators give a finiteness theorem for upper truncations and a second proof of the slope bounds (Sections~\ref{sec:full-truncation}--\ref{sec:upper-finite}). Two modifications at a single degree lift the relation $V'd_2F'=d_2$ to an identity of extension classes (Section~\ref{sec:full-two-signs}). Finally, on an elementary domino, the transgression itself takes the simple form of a shift of power series. The same calculation recovers the conjugate of an arbitrary domino (Sections~\ref{sec:elementary-domino} and~\ref{sec:pure-cross}).

\subsection{Weighted truncation operators}\label{sec:full-truncation}
Let $\Rcal=(R_m)_{m\ge1}$ and let $\Kcal$ be the unfolded complex with $\Kcal^q=\Rcal(q)$ and differential given by left multiplication by $d$. We work in the category of complexes of pro graded right $R$-modules, taking kernels, images and quotients degree by degree in the pro-category. Write $Z^q=\Zcal(q)$, $B^q=\Bcal(q)$ and $Q^q=\Qcal(q)$ for the cycles, boundaries and cohomology of $\Kcal$ in horizontal degree $q$. Each retains its full internal grading. As before, $s=F^{-1}$ on pro-cycles and $sd=dV$. We interpret a semilinear formula as a linear map to the corresponding restriction of scalars $\sigma_*^a$.

Put $\Kcal_{\le i}=\tau_{\le i}\Kcal$, $\Kcal_{\ge i}=\tau_{\ge i}\Kcal$ and $\Kcal_{[i,N]}=\tau_{\ge i}\tau_{\le N}\Kcal$ for $i\le N$. The last term of $\Kcal_{\le i}$ is $Z^i$, and the first term of $\Kcal_{\ge i}$ is $\Kcal^i/B^i$. Define
\[
 (V'_{\le i})^q=\begin{cases}p^{i-q-1}V&q<i,\\ s&q=i,\end{cases}
 \qquad
 (F'_{\ge i})^q=p^{q-i+1}F\quad(q\ge i).
\]
These formulas give chain maps $V'_{\le i}:\Kcal_{\le i}\to\sigma_*^{-1}\Kcal_{\le i}$ and $F'_{\ge i}:\Kcal_{\ge i}\to\sigma_*\Kcal_{\ge i}$. At the endpoints we use $sd=dV$ and $dF=pFd$, the latter ensuring that $pF$ descends to $\Kcal^i/B^i$. On $Q^q$ the induced operators are $p^{i-q}V'$ and $p^{q-i}F'$, respectively, since $V=ps$ on cycles and $F'=pF$. Both operators act on a finite window $\Kcal_{[i,N]}$, where
\[
 F'_{\ge i}V'_{\le N}=V'_{\le N}F'_{\ge i}=p^{N-i+1}.
\]
This follows from $FV=VF=p$ in the interior and $Fs=sF=1$ on the top cycles, and it descends to the quotient at the lower endpoint. On the rational realization of $\Kcal_{\ge i}$ we have $\Phi=p^{i-1}F'_{\ge i}$, since both sides act by $p^qF$ in degree $q$. This formula also covers negative internal degrees. Moving either endpoint out by one multiplies the corresponding operator by $p$ on the common terms, via the natural truncation maps. These are the operators of \cite[III, 1.7]{IR}.

\subsection{The successive kernels}
The map $F'_{\ge i}$ is a monomorphism in each degree. In taking its cokernel we place the twist on the source, writing $\sigma_*^{-1}\Kcal_{\ge i}\to\Kcal_{\ge i}$. Recall the normal forms $e_t,f_t$ of Section~\ref{sec:cartier}, with coefficient length $w_m(t)=\max(0,\min(m,m+t))$ at level $m$. If $w_m(t)>0$, then $w_{m+a}(t)=w_m(t)+a$. In particular, for fixed $a$, the map
\[
 \ker(p^a:R_{m+a}\to R_{m+a})\longrightarrow
 \ker(p^a:R_m\to R_m)
\]
is zero. This proves pro-injectivity of multiplication by $p^a$ on $\Rcal$, uniformly in $t$. Since $VF=p$, the map $F$ is also monic. This settles every term except $\Kcal^i/B^i$. In internal degree one before the shift, the latter has summands indexed by $t>0$ of length $\min(m,t)$, and $pF$ sends $f_t$ to $pf_{t+1}$ up to the scalar twist. A coefficient in its kernel at level $m+1$ vanishes at level $m$, since $\min(m+1,t+1)-1=\min(m,t)$. This proves the assertion. The reindexing needed here depends on $q$: at any fixed source level $m$ the factor $p^{q-i+1}$ annihilates the entire term once $q\ge m+i-1$, although the class of $1$ in that term still restricts to a nonzero class at level one. A single reindexing therefore need not suffice for the whole upper tail.

Denote the cokernel by $\Kcal_{\ge i}/F'_{\ge i}$. Projection induces an exact sequence of complexes of pro-modules
\[
 0\longrightarrow L_i\longrightarrow\Kcal_{\ge i}/F'_{\ge i}\longrightarrow\Kcal_{\ge i+1}/F'_{\ge i+1}\longrightarrow0 .
\]
On the common terms $F'_{\ge i}=pF'_{\ge i+1}$ after projection. Accounting for the quotient by $B^{i+1}$ at the new lower endpoint gives
\[
 L_i^q=
 \begin{cases}
 \Kcal^i/(pF\Kcal^i+B^i),&q=i,\\
 (pF\Kcal^{i+1}+B^{i+1})/p^2F\Kcal^{i+1},&q=i+1,\\
 p^{q-i}F\Kcal^q/p^{q-i+1}F\Kcal^q,&q\ge i+2,\\
 0,&q<i .
 \end{cases}
\]
Let $M_i$ vanish below $i$, with first term $\Kcal^i/(p\Kcal^i+dV\Kcal^{i-1})$, terms $\Kcal^q/p\Kcal^q$ for $q>i$ and differential induced by $d$. We have the following exact sequence, the algebraic counterpart of \cite[III, 2.4.2--2.4.5]{IR},
\begin{gather*}
 0\longrightarrow\sigma_*^{-1}M_i
 \xrightarrow{\ (p^{q-i}F)_q\ } L_i\longrightarrow N_i
 \longrightarrow0,\\
 N_i=\Big[\Kcal^i/F\Kcal^i\xrightarrow{\ d\ }
 (pF\Kcal^{i+1}+B^{i+1})/pF\Kcal^{i+1}\Big],
\end{gather*}
where $N_i$ lies in degrees $i,i+1$. In degree $i$, injectivity follows from $F(p\Kcal^i+dV\Kcal^{i-1})=pF\Kcal^i+B^i$ and the injectivity of $F$ in the pro-category. In degree $i+1$ we cancel $pF$, and in higher degrees cancellation gives an isomorphism. The differential of $N_i$ is surjective by construction. To check injectivity, compute the image of $F$ at level $m$ from level $m+1$. We have $Fe_t=e_{t+1}$ for $t\ge0$, $Fe_t=pe_{t+1}$ for $t<0$, and $Ff_t=f_{t+1}$ for all $t$. Thus the quotient by $F$ has no degree-one part and retains precisely the classes of the $e_t$ with $-m<t\le0$, modulo $p$. Their images $f_t$ are linearly independent modulo $pF$. Hence $N_i$ is contractible.

Let $K_1$ be the unfolded complex at level one, $K_1^q=R_1(q)$, and let $K_1^{\st,\ge i}$ be its \emph{stupid} truncation starting with the whole term $K_1^i$. Reduction to level one gives a map
\[
 M_i\longrightarrow K_1^{\st,\ge i},
\]
which is a quasi-isomorphism. Modulo $p$, the generators at level $m$ are $e_t,f_t$ for $t>-m$. Reduction discards the negative indices. For $t<0$ we have $de_t=f_t$, and $dV\Kcal^{i-1}$ removes precisely the negative-index $f_t$ in the first term. Every discarded $e_t$ is thus paired with $f_t$ one degree later. The contraction $f_t\mapsto e_t$ is compatible with restriction and right $R$-linear: right multiplication by $V$ lowers both indices, right multiplication by $F$ kills both generators modulo $p$, and so does right multiplication by $d$, since $V^ad=p^adV^a$ for $a>0$. The right scalar actions agree because $d$ commutes with $W$. In particular the contraction persists after tensoring with a complex of graded free left modules, with the usual total signs. We have proved
\begin{equation}\label{eq:full-Li}
 L_i\simeq\sigma_*^{-1}K_1^{\st,\ge i}.
\end{equation}
In general the complex on the right differs from $\tau_{\ge i}K_1$.

\subsection{Finiteness of upper truncations}\label{sec:upper-finite}
For the complexes $Y$ above, write $[Y]_M$ for their realization on $M\in\Dc$. We tensor with the graded free resolution of Section~\ref{sec:global}, take internal degree zero, totalize by products and take the derived inverse limit in the Witt level. Thus $[\Kcal_{\le j}]_M=C_{\le j}(M)$ and, for single terms placed in degree zero, $[Q^i]_M=Q^i(M)$ and $[\Kcal^i]_M\simeq M^i$. Likewise $[Z^i]_M$ and $[B^i]_M$ are the objects $Z^i(M)$ and $B^i(M)$ of Section~\ref{sec:cycles-boundaries}.

First take the brutal truncation of an upper tail above degree $N$. There are then only finitely many horizontal degrees, so we may reindex the towers simultaneously. Exact sequences of pro-modules give triangles after realization, because tensoring with the free resolution is termwise exact and complexes with pro-zero terms have pro-zero cohomology, hence zero derived inverse limit. Writing $Y_{\le N}^{\st}$ for this brutal truncation, we obtain
\[
 [Y]_M\simeq
 \Rlim_N\Rlim_m\Tot\Big(\big(Y_{m,\le N}^{\st}\otimes_RP\big)^0\Big)
\]
for an upper tail represented by the towers $Y_m$. The two derived limits commute, and the projections between brutal truncations are degreewise surjective, so this procedure gives precisely the product totalization above. It preserves the triangles without requiring a uniform reindexing in the horizontal degree. The contraction used in \eqref{eq:full-Li} acts on the product totalization since it moves a term by only one degree.

Let $b$ be the upper bound on the internal degrees of $\mathrm{H}^*(M)$ fixed in Section~\ref{sec:global}. For $\Kcal_{\ge i}$ only finitely many columns contribute to cohomology, uniformly in the Witt level. This follows from Proposition~\ref{prop:finite-level} for the ordinary columns and from Lemma~\ref{lem:gl-boundary} for the exceptional column $\Kcal^i/B^i$. In particular $[\Kcal_{\ge i}]_M=0$ for $i>b+1$. For $N\ge\max(i,b+1)$ the canonical window $\Kcal_{[i,N]}$ gives the same realization, since the difference at the upper cut is a shifted boundary column beyond the support bound. Filtering the window by its $Q^q[-q]$ shows that the cohomology at each Witt level has finite length.

\begin{proposition}\label{prop:full-upper-finite}
For every $i$ and $r$, the module $H=\mathrm{H}^r([\Kcal_{\ge i}]_M)$ is separated and complete for the $F'_{\ge i}$-adic topology, and $H/F'_{\ge i}H$ has finite $W$-length. For $N\ge\max(i,b+1)$, the operators $F'_{\ge i}$ and $V'_{\le N}$ on the window make $H$ a Dieudonn\'e module of level $N-i+1$, finite in the $F'_{\ge i}$-adic sense.
\end{proposition}

\begin{proof}
The graded $k$-space $\mathrm{H}^*([K_1^{\st,\ge i}]_M)$ has finite total dimension, since each column $\mathrm{H}^*((R_1\tp M)^q)$ has finite length and is killed by $p$, and only finitely many bidegrees occur. It follows from \eqref{eq:full-Li} and the exact sequences defining $L_i$ that $\mathrm{H}^*([\Kcal_{\ge i}/F'_{\ge i}]_M)$ has finite length. Here we argue by descending induction on $i$, starting above the support bound, where the cofiber of $F'_{\ge i}$ vanishes after realization. The cofiber sequence also embeds $H/F'_{\ge i}H$ into $\mathrm{H}^r([\Kcal_{\ge i}/F'_{\ge i}]_M)$.

Give $H$ the inverse-limit topology from the finite-length groups at each Witt level. The image $(F'_{\ge i})^aH$ is closed by linear compactness. Its quotient in $H$ has finite length by induction on $a$, since $(F'_{\ge i})^{a-1}H/(F'_{\ge i})^aH$ is a quotient of a scalar twist of $H/F'_{\ge i}H$. Hence $(F'_{\ge i})^aH$ is open. Conversely, the composite of $(F'_{\ge i})^a$ with projection to level $a$ vanishes. From a sufficiently high level its formula in every degree contains the factor $p^a$. The two topologies therefore agree, proving completeness and separatedness. The level relation follows from the formula on $\Kcal_{[i,N]}$.
\end{proof}

By the finiteness theorem for Dieudonn\'e modules of finite level \cite[I, (2.5) and (4.3)]{IR}, the $p$-power torsion of $H$ is bounded and its torsion-free quotient is finite free. The triangles relating successive upper truncations to $Q^i[-i]$ give the same conclusion for the conjugate terms, since this property passes to subquotients and extensions over $W$. On $Q^i$, projection to level $m$ kills $(pF)^m$, so $F'$ is uniformly topologically nilpotent. The torsion submodule is closed, being the kernel of a power of $p$, and the quotient topology on the finite free lattice is $p$-adic. On this lattice $F'$ is therefore topologically nilpotent and $F'V'=p$. The slopes of $F'$ lie in $(0,1]$, and those of $\Phi=p^{i-1}F'$ in $(i-1,i]$. The finite filtration then puts all slopes of the upper tail strictly above $i-1$. Distinct rows have disjoint slope intervals, so all differentials vanish rationally. This recovers the argument of \cite[III, 2.5--2.6]{IR} without imposing a dimension bound or requiring nonnegative internal degrees.

\subsection{The two Nygaard modifications}\label{sec:full-two-signs}
The quotient $\Kcal/\Kcal_{\le i}$ starts in degree $i$ with $\Kcal^i/Z^i$ and agrees with $\Kcal$ above $i$. Its projection to $\Kcal_{\ge i+1}$ is a quasi-isomorphism, with kernel the contractible pair $\Kcal^i/Z^i\xrightarrow{\sim} B^{i+1}$. The short exact sequence $0\to\Kcal_{\le i}\to\Kcal\to\Kcal/\Kcal_{\le i}\to0$ defines a connecting map
\[
 \partial_i:\Kcal/\Kcal_{\le i}\longrightarrow\Kcal_{\le i}[1].
\]
We use projection from the cone of the inclusion for this map. On $\Kcal/\Kcal_{\le i}$ let $\widetilde F'_{\ge i+1}$ act by $p^{q-i}F$ in degrees $q\ge i$, using the quotient by $Z^i$ at $q=i$. It induces $F'_{\ge i+1}$ on $\Kcal_{\ge i+1}$. The comparison at the cut will use this particular chain map.

For $n\ge0$ let $\Kcal^+_n(i)$ and $\Kcal^-_n(i)$ agree with $\Kcal$ below degree $i$. From degree $i$ onward twist the terms by $\sigma_*^{-n}$ and $\sigma_*^n$, respectively. Replace the differential from $i-1$ to $i$ by $dV^n$ in the first complex and by $F^nd$ in the second, retaining $d$ elsewhere. Since $dV^n=s^nd$ and $F$ is invertible on pro-cycles, both modified maps have kernel $Z^{i-1}$, and their images in $Z^i$ are $s^nB^i$ and $F^nB^i$, respectively. In degree $i$ the maps $s^n$ and $F^n$ thus induce isomorphisms \emph{from} $Q^i$ to the respective horizontal cohomology modules.

The analogues of the short exact sequences in \cite[III, 3.2.3 and 3.2.14]{IR} are
\begin{align*}
 0&\longrightarrow\Kcal_{\le i}\xrightarrow{\iota_+}\Kcal^+_n(i)
  \longrightarrow\sigma_*^{-n}(\Kcal/\Kcal_{\le i})\longrightarrow0,\\
 0&\longrightarrow\Kcal_{\le i}\xrightarrow{\iota_-}\Kcal^-_n(i)
  \longrightarrow\sigma_*^{n}(\Kcal/\Kcal_{\le i})\longrightarrow0,
\end{align*}
where $\iota_\pm$ is the identity below $i$ and acts on $Z^i$ by $s^n$ or $F^n$, respectively. The projections are the quotient by $Z^i$ in degree $i$ and the identity above $i$. Write
\[
 \partial_{i,n}:\sigma_*^{-n}(\Kcal/\Kcal_{\le i})\longrightarrow\Kcal_{\le i}[1],
 \qquad
 \partial_{i,-n}:\sigma_*^{n}(\Kcal/\Kcal_{\le i})\longrightarrow\Kcal_{\le i}[1]
\]
for the connecting maps. Both equal $\partial_i$ when $n=0$. For $n\ge1$ we compare them with $\partial_i$ by means of four maps
\[
 \sigma_*^{-n}\Kcal\xleftarrow{\ v^+\ }\Kcal^+_n(i)\xrightarrow{\ f^+\ }\Kcal,
 \qquad
 \sigma_*^{n}\Kcal\xrightarrow{\ v^-\ }\Kcal^-_n(i)\xleftarrow{\ f^-\ }\Kcal .
\]
Each $v$-map is $p^{n(i-q-1)}V^n$ below $i$ and the identity from $i$ onward. Each $f$-map is the identity below $i$ and $p^{n(q-i)}F^n$ from $i$ onward. With the indicated twists these maps are linear. Compatibility with the differentials follows at the cut from $F^ndV^n=d$ and elsewhere from $dF^n=p^nF^nd$ and $V^nd=p^ndV^n$. On the lower subcomplexes the $v$-maps induce $(V'_{\le i})^n$ and the $f$-maps induce the identity, since $F^ns^n=s^nF^n=1$ on cycles. On the upper quotients the $v$-maps induce the identity and the $f$-maps induce $(\widetilde F'_{\ge i+1})^n$. Thus each map compares one of the modified sequences with the ordinary sequence or its scalar twist.

Naturality of the connecting maps gives the four identities of \cite[III, 3.2.7--3.2.9 and 3.2.17--3.2.18]{IR}. Keeping the scalar restrictions explicit, we obtain
\begin{align*}
 (V'_{\le i})^n[1]\circ\partial_{i,n}&=\sigma_*^{-n}\partial_i,&
 \partial_{i,n}&=\partial_i\circ\sigma_*^{-n}(\widetilde F'_{\ge i+1})^n,\\
 \partial_{i,-n}&=\big(\sigma_*^n(V'_{\le i})^n\big)[1]\circ\sigma_*^n\partial_i,&
 \partial_{i,-n}\circ(\widetilde F'_{\ge i+1})^n&=\partial_i .
\end{align*}
In particular $\big(\sigma_*^n(V'_{\le i})^n\big)[1]\circ\sigma_*^n\partial_i\circ(\widetilde F'_{\ge i+1})^n=\partial_i$. These identities hold in the derived category before realization.

Consider now the two rows adjacent to the cut. Restrict the source of $\partial_i$ to the lowest layer $Q^{i+1}[-i-1]$ of $\Kcal/\Kcal_{\le i}\simeq\Kcal_{\ge i+1}$ and project the target to the highest layer $Q^i[-i+1]$ of $\Kcal_{\le i}[1]$. Up to the indicated shifts, this gives the class $\delta_i:Q^{i+1}\to Q^i[2]$ of the two-extension
\[
 0\longrightarrow Q^i\longrightarrow\Kcal^i/B^i
 \xrightarrow{\ d\ }Z^{i+1}\longrightarrow Q^{i+1}\longrightarrow0,
\]
with the sign of Section~\ref{sec:cartier}. Indeed, the cone of $Q^i[-i]\hookrightarrow\Kcal_{[i,i+1]}$ has the first three nonzero terms of this sequence in degrees $i-1,i,i+1$. It identifies with the three-term roof shifted by $[-i-1]$ by multiplying the middle term alone by $(-1)^{i+1}$. Both endpoint maps are unchanged. The modified windows in degrees $i,i+1$ are
\[
 \sigma_*^{-n}(\Kcal^i/s^nB^i)\longrightarrow\sigma_*^{-n}Z^{i+1}
 \qquad\text{and}\qquad
 \sigma_*^{n}(\Kcal^i/F^nB^i)\longrightarrow\sigma_*^{n}Z^{i+1}
\]
The inclusions $\iota_\pm$ embed $Q^i[-i]$ in these windows. In each case the quotient is the corresponding scalar twist of $[B^{i+1}\hookrightarrow Z^{i+1}]$ in degrees $i,i+1$, hence is quasi-isomorphic to the same twist of $Q^{i+1}[-i-1]$. We obtain the triangles of \cite[III, 3.2.12--3.2.13 and 3.2.19--3.2.20]{IR},
\begin{align*}
 Q^i[-i]&\to\tau_{[i,i+1]}\Kcal^+_n(i)\to\sigma_*^{-n}Q^{i+1}[-i-1]
 \xrightarrow{\ \delta_i\circ\sigma_*^{-n}F'^n\ }Q^i[-i+1],\\
 Q^i[-i]&\to\tau_{[i,i+1]}\Kcal^-_n(i)\to\sigma_*^{n}Q^{i+1}[-i-1]
 \xrightarrow{\ \sigma_*^nV'^n\circ\sigma_*^n\delta_i\ }Q^i[-i+1],
\end{align*}
where the shifts of the arrows are understood; here $F'_{\ge i+1}$ acts as $F'$ on the lowest layer of the upper complex, and $V'_{\le i}$ acts as $V'$ on the highest layer of the lower complex. For $n=1$ this gives $V'\delta_iF'=\delta_i$, with the scalar twists understood. For arbitrary $n$ the triangles determine both modified extension classes. Realizing these finite windows on $M$ preserves the maps of triangles and the displayed identities. On the unmodified rows the map $\mathrm{H}^a([Q^{i+1}]_M)\to\mathrm{H}^{a+2}([Q^i]_M)$ is the conjugate differential $d_2$ in our row coordinates.

\subsection{The transgression on elementary dominoes}\label{sec:elementary-domino}
The first possible conjugate differential has a simple description in terms of the free resolution of $R_n$. Over an arbitrary perfect field, write $P_n$ for the right resolution
\[
 R(-1)\xrightarrow{\,u\,}R(-1)\oplus R\xrightarrow{\,v\,}R,
 \qquad
 u(z)=(F^nz,-F^ndz),\qquad v(x,y)=dV^nx+V^ny,
\]
with the scalar twists of \eqref{eq:resolution} understood. By Proposition~\ref{prop:cartier}, $\sigma_*^{-n}P_n$ resolves $Q_n$.

\begin{proposition}\label{prop:transgression-formula}
In Cartier coordinates the conjugate two-extension $Q_n\to Q_n(-1)[2]$ is represented, up to the common scalar twist, by the chain map $P_n\to P_n(-1)[2]$ whose only nonzero component is the identity $P_n^{-2}=R(-1)\to P_n^0(-1)=R(-1)$. In particular, for a graded left $R$-module $N$ in cohomological degree zero, the finite-level transgression in internal degree $j$ is
\begin{equation}\label{eq:transgression-formula}
 \{z\in N^{j-1}:F^nz=F^ndz=0\}
 \longrightarrow N^{j-1}/(V^nN^{j-1}+dV^nN^{j-2}),
 \qquad z\longmapsto[z] .
\end{equation}
\end{proposition}

\begin{proof}
Consider the two-extension
\[
 0\longrightarrow Q_n(-1)\longrightarrow(R_n/B_n)(-1)
 \xrightarrow{\ d\ }Z_n\longrightarrow Q_n\longrightarrow0 .
\]
The augmentation $P_n^0\to Q_n$ lifts to $Z_n$ by left multiplication by $F^n$. Composing this lift with $v$ sends $(x,y)$ to $dx+p^ny=dx$ in $R_n$. We can thus lift the composite to $(R_n/B_n)(-1)$ by $(x,y)\mapsto[x]$. Precomposing with $u$ now gives $z\mapsto[F^nz]$, the Cartier image of the class of $z$. Projection from the three-term roof therefore gives the asserted chain map.

To check the sign after tensoring, denote the two lifts by $h_0,h_1$, so that $dh_1=h_0v$. Let $L^\bullet\to N$ be a free left resolution and use the differential $d_P+(-1)^a\partial$ on $P_n^a\otimes_RL^b$. A cycle $z_0$ in degree $-2$ of $P_n\otimes_RN$ lifts to a total cycle $X+Y+Z$ in bidegrees $(-2,0)$, $(-1,-1)$, $(0,-2)$. The two nontrivial components of the cocycle condition are
\[
 \partial Y=uX,\qquad \partial Z=-vY.
\]
In the left resolution the resulting class lifts to $z=h_0Z$. Thus
\[
 \partial z=-h_0vY=-dh_1Y,\qquad
 y=-h_1Y,\qquad \partial y=-h_1uX.
\]
This is the zigzag of Section~\ref{sec:cartier}. Hence the unscaled transgression sends $z_0$ to $-[z_0]$. The opposite signs on adjacent rows give \eqref{eq:transgression-formula}.
\end{proof}

For a single coherent graded module, only resolution degrees $-2,-1,0$ contribute. Its conjugate spectral sequence therefore degenerates integrally at $E_3$, and passage to the inverse limit in \eqref{eq:transgression-formula} describes every possible differential.

We now compute this map on $U_\ell$ for every $\ell\in\Z$. In the usual presentation,
\[
 A=U_\ell^0=\prod_{r\ge0}ke_r,\qquad B=U_\ell^1=\prod_{r\ge\ell}kf_r .
\]
On $A$ we have $Ve_r=e_{r+1}$ and $F=0$. On $B$ we have $V=0$, $Ff_r=f_{r-1}$ for $r>\ell$, and $Ff_\ell=0$. The differential sends $e_r$ to $f_r$ if $r\ge\ell$ and to zero otherwise. The operators extend continuously to the products, with $F$ and $V$ semilinear for $\sigma$ and $\sigma^{-1}$, respectively, and $d$ linear over $k$. As in Section~\ref{sec:primed-algebra}, $\sigma$ acts on coefficients and $g_+$ denotes the power-series part of a Laurent series $g$.

\begin{theorem}\label{thm:elementary-conjugate}
The conjugate $E_2$-page of $U_\ell$ has just two nonzero terms, in bidegrees $(-2,2)$ and $(0,1)$. Both are isomorphic to $k[[x]]$. In the coordinates below, the differential is
\[
 d_2:E_2^{-2,2}\longrightarrow E_2^{0,1},
 \qquad
 d_2(g)=(x^{-\ell}g)_+ .
\]
On the source $F'g=x\sigma(g)$ and $V'=0$. On the target $F'=0$ and $V'g=(x^{-1}\sigma^{-1}(g))_+$. Thus the conjugate page of $U_\ell$ is a translate of the elementary domino $U'_\ell$ of Section~\ref{sec:primed-algebra}, with the same parameter $\ell$.
\end{theorem}

\begin{proof}
In Cartier coordinates, $P_n\otimes_RU_\ell$ computes the terms at level $n$, with transition $(F,\operatorname{diag}(1,p),F)$ from level $n+1$ to level $n$ in resolution degrees $(-2,-1,0)$. We work in the cofinal range $n>|\ell|$.

In internal degree $0$ we obtain $A\xrightarrow{V^n}A$ in degrees $-1,0$. The only cohomology is $A/V^nA$, with zero transitions. In internal degree $1$ we obtain
\[
 A\xrightarrow{(0,-F^nd)}A\oplus B\xrightarrow{(dV^n,0)}B,
\]
where $dV^n$ is injective and $F^nd$ is surjective. Thus degree $-1$ contributes nothing. In degree $-2$ the transitions are zero because $F$ kills $A$. In degree $0$ the cohomology is
\[
 L_n=B/dV^nA=\bigoplus_{r=\ell}^{n-1}kf_r .
\]
In internal degree $2$ we obtain $B\xrightarrow{F^n}B$ in degrees $-2,-1$. Its only cohomology is
\[
 T_n=\ker(F^n:B\to B)=\bigoplus_{r=\ell}^{\ell+n-1}kf_r
\]
in degree $-2$. All other internal degrees vanish. At level $n$ both $T_n$ and $L_n$ carry the scalar twist $\sigma_*^{-n}$. Their transition maps are induced by $F$ and are surjective, so both first derived limits vanish. By \eqref{eq:transgression-formula}, the map $T_n\to L_n$ is inclusion into $B$ followed by projection.

To identify the two limits with $k[[x]]$, send $\sum_{i\ge0}a_ix^i$ at level $n$ to
\[
 \sum_{i=0}^{n-1}\sigma^{-n}(a_i)f_{\ell+n-1-i}\in T_n,
 \qquad
 \sum_{i=0}^{n-\ell-1}\sigma^{-n}(a_i)f_{n-1-i}\in L_n,
\]
respectively. The coefficients account for the Cartier twist. Projection drops the first $\ell$ coefficients for $\ell\ge0$ and inserts $-\ell$ initial zeros for $\ell<0$. This gives the formula for $d_2$. In resolution degrees $-2$ and $0$ the lift of $pF$ acts by $F$ and $pF$, respectively. Ordinary restriction from level $n+1$ to level $n$ represents $V'$ in Cartier coordinates and lifts in these degrees to $p$ and the identity. Substitution gives the stated shifts.
\end{proof}

For $\ell>0$ only $E_3^{-2,2}$ survives, consisting of the polynomials of degree less than $\ell$. For $\ell<0$ only $E_3^{0,1}=k[[x]]/(x^{-\ell})$ survives, of dimension $-\ell$. When $\ell=0$ the differential is the identity and $E_3=0$. In total degrees $0$ and $1$ we thus recover the kernel and cokernel of the original map $A\to B$.

For example, the conjugate page of $U_0(1)[-2]$ lies in the square $0\le a,j\le2$, with a single nonzero differential, an isomorphism from $(0,1)$ to $(2,0)$. The support of the page alone therefore does not exclude a nonzero differential entering the bottom row. The input in this example has internal degrees $-1$ and $0$.

\subsection{The cross of a domino}\label{sec:pure-cross}
The preceding calculation has an intrinsic formulation that extends to every domino. Let $D=(A\xrightarrow{d}B)$ be a domino in internal degrees $0,1$ and cohomological degree $0$. By \cite[I, 2.15]{IR}, $D$ has a finite filtration by graded submodules with elementary quotients $U_\ell$. Set
\[
 \widetilde B=\big\{(b_n)_{n\ge0}: b_n\in B,\ Fb_{n+1}=b_n\big\},
 \qquad (wb)_n=\sigma^{-n}(w)b_n\quad(w\in W).
\]
Then $\theta(b)_n=Fb_n$ defines a $\sigma$-semilinear automorphism, with inverse $\theta^{-1}(b)_n=b_{n+1}$. The maps
\[
 i:A\longrightarrow\widetilde B,\quad i(a)_n=dV^na,
 \qquad q:\widetilde B\longrightarrow B,\quad q(b)=b_0,
\]
are $W$-linear and satisfy $qi=d$. Set $T=\ker q$ and $L=\widetilde B/i(A)$.

\begin{theorem}\label{thm:pure-cross}
The conjugate page of $D$ is concentrated in bidegrees $(-2,2)$ and $(0,1)$, where its terms identify canonically with $T$ and $L$, respectively. With the Yoneda sign convention, its differential is the composite
\[
 T\lhook\joinrel\longrightarrow\widetilde B\longrightarrow L .
\]
The operators $(F',V')$ are induced by $(\theta,p\theta^{-1})$ on $T$ and by $(p\theta,\theta^{-1})$ on $L$. Thus this differential is the conjugate of $D$ in the sense of \cite[I, 2.21--2.24]{IR}.
\end{theorem}

\begin{proof}
The elementary filtration shows that $V$ is injective and $F$ nilpotent on $A$, while $F$ is surjective and $V$ nilpotent on $B$. Moreover, for all sufficiently large $n$ the map $F^nd:A\to B$ is surjective and $dV^n:A\to B$ is injective: both maps preserve the filtration up to scalar twists, the assertions hold on every successive quotient for large $n$ by the elementary calculation, and induction gives them on $D$.

In this cofinal range, $P_n\otimes_RD$ in internal degree zero is $A\xrightarrow{V^n}A$. In Cartier coordinates the transitions on its cokernels are induced by $F$ on $A$, so sufficiently long composites vanish. In internal degree one the complex is
\[
 A\xrightarrow{(0,-F^nd)}A\oplus B\xrightarrow{(dV^n,0)}B.
\]
Its cohomology vanishes in degree $-1$, is pro-zero in degree $-2$ by nilpotence of $F$ on $A$, and equals $B/dV^nA$ in degree zero. In internal degree two we have $B\xrightarrow{F^n}B$ in cohomological degrees $-2,-1$. Thus the only surviving towers, with scalar twist $\sigma_*^{-n}$ and transition $F$, are
\[
 T_n=B[F^n],\qquad L_n=B/dV^nA .
\]
Both have surjective transitions since $F$ is surjective on $B$. All first derived limits therefore vanish. By Proposition~\ref{prop:transgression-formula} the differential sends $b\in T_n$ to its class in $L_n$.

Since $F^nb_n=b_0$, we have $\varprojlim_FT_n=\ker q$. Surjectivity of $F$ on $B$ gives surjectivity of $q$. The transition $F:dV^{n+1}A\to dV^nA$ is surjective by $FdV=d$. For large $n$, the map $dV^n$ identifies $A$ with $\sigma_*^{-n}dV^nA$ and carries the identity transition to $F$. Taking inverse limits in $0\to dV^nA\to B\to L_n\to0$, with these twists, gives the second of the two exact sequences
\[
 0\longrightarrow T\longrightarrow\widetilde B\xrightarrow{\ q\ }B\longrightarrow0,
 \qquad
 0\longrightarrow A\xrightarrow{\ i\ }\widetilde B\longrightarrow L\longrightarrow0.
\]
The two composites through $\widetilde B$ are $A\xrightarrow{d}B$ and $T\to L$.

In resolution degrees $-2$ and $0$, the lifts of $pF$ and of restriction act by $(F,pF)$ and $(p,1)$, respectively. The induced operators are therefore as claimed. They give the two Dieudonn\'e structures of the cross \cite[I, (2.21.3)]{IR}, since $\theta^{-1}i=iV$ and $p\theta i=iF$, while $q\theta=Fq$ and $qp\theta^{-1}=Vq$. The kernel of the $n$th coordinate $\widetilde B\to B$ is $\theta^nT$. Thus the kernels of projection to level $n$ on $T$ and $L$ are $\theta^nT$ and its image in $L$. The elementary filtration shows that a power of $p$ annihilates $B$, hence also $\widetilde B$. It follows that $(p\theta)^n=0$ for large $n$, so in this range the two kernels give precisely the standard filtration of the conjugate domino.
\end{proof}

\subsubsection{The central topology and the reconstruction of the two arrows}
Identify $A$ with $i(A)\subset\widetilde B$. The injections $\theta^ni$ from the $n$th copy of $A$, with scalar twists understood, are compatible with the transition $V_A$. They embed $A_\infty=\varinjlim_{V_A}A$ into $\widetilde B$. The topology on $A_\infty$ defined by the submodules $\theta^n(T\cap A_\infty)$ is separated, since an element of their intersection has every coordinate zero in $\widetilde B$ \cite[I, (1.5.9), (2.21.2)]{IR}.

\paragraph{The two diagonals.}
Write $\pi:\widetilde B\to L$ for the projection and $d'=\pi|_T$. Both diagonals in the following diagram are short exact, and both horizontal arrows factor through $\widetilde B$.
\[
\begin{tikzcd}[column sep=1.3em,row sep=1.0em]
0 \arrow[dr] & & & & 0\\
& T \arrow[dr,hook] \arrow[rr,"d'"] & & L \arrow[ur] &\\
& & \widetilde B \arrow[ur,two heads,"\pi"'] \arrow[dr,two heads,"q"] & &\\
& A \arrow[ur,hook,"i"] \arrow[rr,"d"'] & & B \arrow[dr] &\\
0 \arrow[ur] & & & & 0
\end{tikzcd}
\]
The pair $(\theta,p\theta^{-1})$ restricts to $T$, and $(p\theta,\theta^{-1})$ descends to $L$. Denote both induced pairs by $(F',V')$. For $t\in T$ we have
\[
 V'_Ld'F'_T(t)=\pi(\theta^{-1}\theta t)=d'(t),
\]
so $T\xrightarrow{d'}L$ satisfies the conjugate Raynaud relation. As a cochain complex it may be placed in degrees $0,1$. In the internal grading of $R'$ and of the conjugate spectral sequence, the source lies one degree above the target.

\paragraph{A basis for the topology of the cross.}
Give $\widetilde B$ the inverse-limit topology induced by the standard topology of $B$. For $r,s\in\Z$ set
\[
 H_{r,s}=\theta^{-r}A+\theta^sT .
\]
By \cite[I, Proposition~2.22]{IR}, these submodules form a basis of open neighbourhoods of zero, each quotient $\widetilde B/H_{r,s}$ has finite $W$-length, and the canonical map
\[
 \widetilde B\xrightarrow{\ \sim\ }\varprojlim_{r,s}\widetilde B/H_{r,s}
\]
is a topological isomorphism. The pairs are ordered componentwise, with transition maps given by projection.

To see this directly, take $r,s\ge0$. The $s$th coordinate $q\theta^{-s}$ is surjective with kernel $\theta^sT$ and maps $\theta^{-r}A$ onto $dV_A^{r+s}A$. Thus $H_{r,s}$ is the inverse image of $dV_A^{r+s}A$ under this coordinate. As the exponent increases, these submodules of $B$ form a neighbourhood basis with quotients of finite length \cite[I, (2.9.1)]{IR}. Since $\theta^{-1}A\subset A$ and $\theta T\subset T$, the nonnegative pairs are cofinal, and allowing negative indices merely adds open submodules. The operators $\theta^{\pm1}$ are homeomorphisms. Completeness follows by taking the inverse limit of the complete coordinate modules $B$.

Choose $a\ge0$ such that $F_B^adA=B$ and $\ker(dV_A^a)=0$. As seen above, both properties persist for $m\ge a$. For all integers $r,s$ with $r+s\ge a$, we have
\begin{equation}\label{eq:ir-cross-bounds}
 \widetilde B=\theta^rA+\theta^{-s}T,\qquad
 \theta^{-r}A\cap\theta^sT=0 .
\end{equation}
Indeed, $q(\theta^{r+s}A)=F_B^{r+s}dA=B$ gives $\widetilde B=\theta^{r+s}A+T$. Applying $\theta^{-s}$ yields the first identity. For the second, applying $\theta^{-s}$ reduces the assertion to $\theta^{-(r+s)}A\cap T=0$, which is the injectivity of $dV_A^{r+s}$.

\paragraph{Standard topologies and reconstruction.}
The subspace and quotient topologies on the two diagonals admit the following cofinal systems of neighbourhoods.
\[
\begin{array}{c|cccc}
 \text{module} & A & B & T & L\\ \hline
 \text{neighbourhoods} &
 V_A^nA & dV_A^nA & (F'_T)^nT & d'(F'_T)^nT .
\end{array}
\]
For $r,s\ge a$, equation~\eqref{eq:ir-cross-bounds} gives $H_{r,s}\cap T=\theta^sT$ and $H_{r,s}\cap A=\theta^{-r}A$. The projections to $L$ and $B$ give $d'\theta^sT$ and $dV_A^rA$, respectively. Thus the induced topologies are the standard ones on $D$ and $D'=(T\xrightarrow{d'}L)$, because the full filtrations on the targets are $V_B^nB+dV_A^nA$ and $(F'_L)^nL+d'(F'_T)^nT$ and both $V_B$ and $F'_L$ are nilpotent.

In particular $D'$ is an $R'$-domino \cite[I, Corollary~2.23]{IR}. Indeed, \eqref{eq:ir-cross-bounds} gives
\[
 \bigcap_{n\ge0}\ker\big(d'(F'_T)^n\big)=0,\qquad L=(V'_L)^nd'T\quad(n\gg0).
\]
We can now recover the central module from the conjugate domino. The map
\begin{equation}\label{eq:ir-cross-reconstruction}
 \widetilde B\longrightarrow\varprojlim_{V'_L}L,\qquad
 e\longmapsto\big(\pi\theta^ne\big)_{n\ge0}
\end{equation}
is a topological isomorphism. Here the $n$th copy of $L$ has scalar action $w\cdot l=\sigma^n(w)l$ and its standard topology. Compatibility follows from $V'_L\pi\theta^{n+1}=\pi\theta^n$. On $T$ the coordinates are $d'(F'_T)^n$, just as those of $i$ on $A$ are $dV_A^n$.

Indeed, the kernel of the $n$th coordinate of \eqref{eq:ir-cross-reconstruction} is $\theta^{-n}A=V_A^nA$. The intersection of these kernels is zero by $V_A$-adic separatedness. Each coordinate is surjective, so a compatible system in the limit determines nested nonempty cosets of these closed submodules. Their intersection is nonempty by linear compactness of $\widetilde B$, which follows from its description as an inverse limit of finite-length quotients. This proves bijectivity. The inverse image of $d'\theta^mT$ under the $n$th coordinate is $\theta^{-n}A+\theta^{m-n}T$. Taking $n=r$ and $m=r+s$ recovers each $H_{r,s}$ for $r,s\ge0$, proving the topological assertion. Under \eqref{eq:ir-cross-reconstruction}, $\theta^{-1}$ acts coordinatewise by $V'_L$.

For $U_\ell$ both diagonals can be read from a single doubly infinite sequence. In the notation of Section~\ref{sec:elementary-domino}, write $b_n\in B$ as the formal sum
\[
 b_n=\sum_{j\ge\ell}\sigma^{-n}(c_{j-n})f_j .
\]
The condition $Fb_{n+1}=b_n$ identifies $\widetilde B$ with $\prod_{h\in\Z} k$ in the coordinates $c_h$, and $(\theta c)_h=\sigma(c_{h+1})$. Now $i(A)$ consists of the sequences supported on $h\ge0$, and $T$ of those supported on $h<\ell$. The quotient by $H_{r,s}$ retains precisely the coordinates $\ell-s\le h<r$. Its length is therefore $\max(0,r+s-\ell)$.

The symmetry of the cross is now explicit. Both kernels identify with $i(A)\cap T$ and both cokernels with $\widetilde B/(i(A)+T)$. Conjugate dominoes have the same dimension, unipotence exponent and type function \cite[I, (2.23)--(2.24)]{IR}. For a general coefficient object the embeddings of the two sources also enter the comparison, as we shall see in Theorem~\ref{thm:general-cross}.

\section{Coherence and the higher differentials}\label{sec:coherence-higher}

On each diagonal of the conjugate $E_2$-page, the transgression and the two operators of Section~\ref{sec:cartier} define a graded $R'$-module. We give two proofs of its coherence. The first reduces the question to the elementary constituents of $M$ (Section~\ref{sec:coherence}). The second, following Illusie and Raynaud, also explains how to return from the inverse limit to a single Witt length (Section~\ref{sec:nygaard}). We then show that the c\oe ur survives every higher differential (Section~\ref{sec:higher}) and identify the bottom row for effective inputs, including its torsion (Section~\ref{sec:edge}).

\subsection{Coherence by elementary d\'evissage}\label{sec:coherence}
For $M\in\Dc$ write $E^{a,j}=E^{a,j}(M)=\mathrm{H}^a(Q^j(M))$. Since $d'=d_2$ has bidegree $(2,-1)$, it preserves $h=a+2j$. We therefore put
\[
 \mathcal E_h(M)^j=E^{h-2j,j}(M).
\]
On this diagonal $d'$ lowers the degree $j$ by one, $F'$ is $\sigma$-linear, $V'$ is $\sigma^{-1}$-linear and $F'V'=V'F'=p$. One can verify $V'd'F'=d'$ directly on the resolution \eqref{eq:resolution}, in the Cartier coordinates of Proposition~\ref{prop:transgression-formula}; the following table lists the lifts to its three terms, the second column recording the change in Witt length.
\[
 \begin{array}{c|c|ccc}
  &\text{levels}&-2&-1&0\\ \hline
  \text{restriction on }\Qcal&n+1\to n&F&\operatorname{diag}(1,p)&F\\
  F'&n\to n&F&\operatorname{diag}(F,pF)&pF\\
  V'&n+1\to n&p&\operatorname{diag}(V,V)&1
 \end{array}
\]
Substitution in \eqref{eq:resolution} verifies the chain-map identities. The only component of $\delta$ goes from degree $-2$ to degree $0$, and there $V'\delta F'$ acts by $F$, just as $\delta$ followed by restriction does. This equality persists after tensoring and passing to the limit, and together with $d'^2=0$ it makes $\mathcal E_h(M)$ a graded $R'$-module.

\begin{theorem}\label{thm:conj-coherent}
For $M\in\Dc$ each $\mathcal E_h(M)$ is coherent over $R'$, and only finitely many diagonals are nonzero.
\end{theorem}

\begin{proof}
For a triangle $M_1\to M_2\to M_3\to M_1[1]$, the long exact sequences of the functors $Q^j$ assemble into an exact sequence of graded $R'$-modules
\[
 \cdots\longrightarrow\mathcal E_h(M_1)\longrightarrow\mathcal E_h(M_2)
 \longrightarrow\mathcal E_h(M_3)\longrightarrow\mathcal E_{h+1}(M_1)\longrightarrow\cdots .
\]
Indeed, $F'$ and $V'$ commute with connecting maps, as does the transgression, a natural transformation of even cohomological degree. Coherent graded modules form an abelian subcategory closed under extensions \cite[I, Remark~3.10.1]{IR}. Consequently coherence for two terms of the triangle implies coherence for the third. Proposition~\ref{prop:finite-level} gives finite support. Applying cohomological truncation and then the elementary filtration \cite[I, Theorem~3.8]{IR}, we are reduced to the following cases, up to shifts.

For an input of finite length the terms obtained by tensoring with \eqref{eq:resolution} have lengths bounded independently of $n$. The images in each fixed level stabilize, and the stable images form a surjective tower of bounded lengths. This tower is eventually constant, so each diagonal has finite length and injects into a finite collection of levels. Projection to level $n$ kills $F'^n$, since from level $2n$ to level $n$ this composite is induced by $p^nF^n$ on $Q$, whose target is killed by $p^n$. Thus $F'$ is nilpotent on the diagonal, its standard filtration is eventually zero, and the diagonal is coherent.

For a finite free Dieudonn\'e lattice $L$ with topologically nilpotent $V$, consider the towers in \eqref{eq:gl-two-towers}. In slope zero the only nonzero limit is $L$ with $F'=pF$. For strictly positive slopes it is $L$ with $F'=F$. In either case $F'$ is topologically nilpotent and $p^nL\subset F'^nL$, so the standard topology is $p$-adic. The diagonal is therefore coherent. In general, intersect $L$ with the slope-zero subisocrystal and pass to the free quotient, as in Theorem~\ref{thm:gl-slopes}.

For $U_\ell$, Theorem~\ref{thm:elementary-conjugate} identifies the only nonzero diagonal with a translate of $U'_\ell$. Its standard filtration is $x^nk[[x]]$ on the source and $d_2(x^nk[[x]])$ on the target. For $n>|\ell|$ the latter equals $x^{n-\ell}k[[x]]$. Both terms are complete with quotients of finite length, and the kernel and cokernel of $d_2$ have finite length. This proves coherence.
\end{proof}

\begin{corollary}\label{cor:pro-compare}
In each bidegree $(a,j)$, projection to level $n$ induces a natural isomorphism of pro-$W$-modules
\[
 \big(E^{a,j}/\Fil^nE^{a,j}\big)_n\ \xrightarrow{\ \sim\ }\ \big(\mathrm{H}^a((Q_n\tp M)^j)\big)_n,
\]
where $\Fil^nE^{a,j}=F'^nE^{a,j}+d_2F'^nE^{a-2,j+1}$ is the standard filtration \eqref{eq:primed-standard} on the diagonal through $(a,j)$.
\end{corollary}

\begin{proof}
Write $E=E^{a,j}$, denote the term on the right by $E_n$, and put $K_n=\ker(E\to E_n)$. Projection kills $F'^n$, and the two-extension is natural in $n$, so $\Fil^nE\subset K_n$. The identity on $E$ is thus continuous from the standard topology to the inverse-limit topology. Both are Hausdorff and linearly compact, the first by Theorem~\ref{thm:conj-coherent} and the second by finite length at each level. In particular $\Fil^nE$, closed in the standard topology, is linearly compact and hence closed in the inverse-limit topology \cite[I, \S0]{IR}. The induced Hausdorff topology on $E/\Fil^nE$ is discrete: finite length gives a minimal open submodule, which must be zero by separatedness. Hence $\Fil^nE$ is also open in the inverse-limit topology. The filtrations $(\Fil^nE)_n$ and $(K_n)_n$ are cofinal, and the corresponding quotient systems are isomorphic as pro-modules. Finally, by the Mittag--Leffler property $E/K_n$ is the stable image in $E_n$, and the system of cokernels is pro-zero.
\end{proof}

\subsection{The auxiliary filtration and the finite levels}\label{sec:nygaard}
The pro-isomorphism in Corollary~\ref{cor:pro-compare} leaves open the question of how to recover a single level. Following \cite[III, \S\S3--5]{IR}, we construct a filtered cone whose cohomology gives the groups at Witt length $n$. The same construction yields a second proof of coherence. We keep two indices distinct throughout. The index $m$ varies along the towers $\Rcal,\Bcal,\Zcal,\Qcal$ of Section~\ref{sec:cartier}, while $n\ge1$ denotes the chosen Witt length. As before, $\sigma_*^r$ restricts the \emph{left} $W$-action along $\sigma^r$ and leaves the right action unchanged.

\subsubsection{Two exact rows}
Recall that $s$ is inverse to $F$ on the pro-module of cycles and that $V'=s$ and $F'=pF$ on $\Zcal$ and $\Qcal$. Since $sd=dV$, we have
\[
 s^n\Bcal\subset\Bcal\subset F^n\Bcal\subset\Zcal ,
\]
where we take images in the pro-category. Set $C_n^-=\Rcal/F^n\Bcal$ and $C_n^+=\Rcal/s^n\Bcal$.

\begin{lemma}\label{lem:nygaard-exact}
The following sequence of pro-objects in graded $(W,R)$-bimodules is exact, with constant last nonzero term.
\[
 0\longrightarrow C_n^-\xrightarrow{\ V^n\ }\sigma_*^{-n}C_n^+\longrightarrow\sigma_*^{-n}R_n\longrightarrow0 .
\]
\end{lemma}

\begin{proof}
Take level $m$ in the source and level $m+n$ in the target. On the underlying right modules the sequence becomes
\[
 0\to R/(I_m+F^ndR)\xrightarrow{\ V^n\ }R/(I_{m+n}+dV^nR)\to R/I_n\to0 .
\]
Here $F^n\Bcal$ is represented by $F^ndR$ upon restriction from level $m+n$, and $s^n\Bcal$ by $dV^nR$. The first arrow is well defined since $V^nF^nd=p^nd=dV^nF^n$ and $dV^mR\subset F^ndR$ by $F^ndV^n=d$. For injectivity, suppose $V^nx=V^{m+n}a+dV^nb$, where we have absorbed $dV^{m+n}R$ into $dV^nR$. Applying the syzygy of $(dV^n,V^n)$ in \eqref{eq:resolution} to $(b,V^ma-x)$ gives $x\in V^mR+F^ndR$. The cokernel is $R/I_n$ since $I_{m+n}\subset I_n$. Finally the twist makes the first arrow $W$-linear.
\end{proof}

Consider the following complexes in cochain degrees zero and one.
\[
 L_n^\pm=\big[C_n^\pm\xrightarrow{\ d\ }\Zcal(1)\big],\qquad
 J=\big[\Bcal(1)\hookrightarrow\Zcal(1)\big]\simeq\Qcal(1)[-1].
\]
Up to scalar twists, $L_n^-$ and $L_n^+$ are the windows in degrees $[0,1]$ of $\Kcal^-_n(0)$ and $\Kcal^+_n(0)$ from Section~\ref{sec:full-two-signs}. The projections to $J$ are given by $d$ in degree zero and the identity in degree one, with the indicated twists. They fit into a commutative diagram of complexes of pro-modules
\begin{equation}\label{eq:strict-square}
\begin{tikzcd}[column sep=small]
0\arrow[r]&\sigma_*^{-n}\Qcal\arrow[r,"F^n"]\arrow[d,"F'^n"']&
 L_n^-\arrow[r]\arrow[d,"{(V^n,s^n)}"]&
 J\arrow[r]\arrow[d,"s^n"]&0\\
0\arrow[r]&\Qcal\arrow[r,"s^n"]&
 \sigma_*^{-n}L_n^+\arrow[r]&\sigma_*^{-n}J\arrow[r]&0 .
\end{tikzcd}
\end{equation}
Both rows are termwise exact. In degree zero the kernels are $\Zcal/F^n\Bcal$ and $\sigma_*^{-n}(\Zcal/s^n\Bcal)$, identified with the left-hand terms via $F^n$ and $s^n$ on cycles. The right square commutes by $dV^n=s^nd$, the left by $V^nF^n=p^n=s^nF'^n$ on cycles. Thus the diagram commutes already at the level of complexes. By Lemma~\ref{lem:nygaard-exact} and Proposition~\ref{prop:cartier} the middle vertical map is injective with cokernel $\sigma_*^{-n}R_n\simeq Q_n$ in degree zero.

Let $L=[\Rcal/\Bcal\to\Zcal(1)]$ be the unmodified window. With the signs of Section~\ref{sec:full-two-signs}, the connecting morphism of $0\to\Qcal\to L\to J\to0$ identifies, after shifting, with $\delta:\Qcal(1)\to\Qcal[2]$ from \eqref{eq:two-extension}. In the coordinates of \eqref{eq:strict-square} the projection $L\to L_n^-$ induces $s^n$ on the kernels and the identity on $J$. Thus the upper row has connecting morphism $s^n\delta$. The map $\sigma_*^{-n}L_n^+\to L$ with components $(F^n,(pF)^n)$ induces the identity on the kernels and $F'^n$ on $\mathrm{H}^1(J)$, so the lower row has connecting morphism $\delta F'^n$. Finally $\sigma_*^{-n}L_n^+\to\sigma_*^{-n}L$ induces $s^n:\Qcal\to\sigma_*^{-n}\Qcal$ on the kernels and the identity on $\sigma_*^{-n}J$. Naturality gives $V'^n\delta F'^n=\delta$, with scalar twists understood. This recovers the Raynaud relation directly from the two extensions.

Composing these connecting morphisms with the vertical arrows gives a sequence in the derived category of pro-objects in graded $(W,R)$-bimodules
\begin{equation}\label{eq:aux-zero-sequence}
\begin{aligned}
 \Qcal(1)[-2]&\xrightarrow{\,(V'^n,\,-V'^n\delta)\,}
 \sigma_*^{-n}\Qcal(1)[-2]\oplus\sigma_*^{-n}\Qcal\\
 &\xrightarrow{\,(\delta F'^n,\,F'^n)\,}\Qcal
 \xrightarrow{\ \pi_n\ }Q_n .
\end{aligned}
\end{equation}
Here $\delta$ denotes also the map to $\Qcal$ with source shifted by $[-2]$. In the first composite the two terms are $p^n\delta$ and $-p^n\delta$. The second composite vanishes because the projection kills both the lower connecting morphism and the image of the upper kernel. This gives the sequence of \cite[III, (3.3.7)]{IR}. The diagram \eqref{eq:strict-square} also specifies the lifts needed to filter the cone.

From $n+1$ to $n$ the maps on the upper and lower middle terms are $(p,p)$ and $(F,pF)$, respectively. In degree zero they descend by $pF^{n+1}\Bcal\subset F^n\Bcal$ and $FdV^{n+1}=dV^n$. They are chain maps by $dF=pFd$, and compatibility with the vertical arrows follows from $FV^{n+1}=pV^n$ and $(pF)s^{n+1}=ps^n$. On the two ends of the upper row they induce $F'$ and $p$, and on the two ends of the lower row the identity and $F'$. The induced map on cokernels is $F:\sigma_*^{-(n+1)}R_{n+1}\to\sigma_*^{-n}R_n$, which corresponds to restriction $Q_{n+1}\to Q_n$ under the Cartier isomorphism.

\subsubsection{The three-column spectral sequence}
We recall the construction behind \cite[III, \S4]{IR}. Consider a morphism from the minus row to the plus row of two short exact sequences of complexes $0\to P^\pm\to L^\pm\to J^\pm\to0$. Denote the vertical arrows by $x,y,z$, in that order. On $\operatorname{Cone}(y)=L^+\oplus L^-[1]$ the differential is $(b,a)\mapsto(db+ya,-da)$. Give this cone the decreasing filtration
\[
 \mathcal F^0=P^+,\qquad
 \mathcal F^{-1}=L^+\oplus P^-[1],\qquad
 \mathcal F^{-2}=\operatorname{Cone}(y),\qquad
 \mathcal F^1=0 .
\]
Since $y$ restricts to $x$, each step is a subcomplex. The graded terms in columns $-2,-1,0$ are $J^-[1]$, $J^+\oplus P^-[1]$ and $P^+$. Write $\kappa^\pm$ for the row boundaries on cohomology, computed by taking the differential of a lift. The first differential of the filtration has components $(z,-\kappa^-)$ and $(\kappa^+,x)$, because on a lift in $L^-[1]$ the differential contributes $-d$ to the shifted component and $y$ to the unshifted one.

For a bounded-above complex $M$, retain the notation $Q^j$, $E^{a,j}$ and $\mathcal E_h$, and set $E_n^{a,j}=\mathrm{H}^a((Q_n\tp M)^j)$. Apply the construction to \eqref{eq:strict-square}, including the twists. Tensor with a bounded-above graded free resolution of $M$, take internal degree $j$, totalize in the finite cone direction and apply $\Rlim_m$.

For clarity, one may first represent the finite diagram of coefficients by towers, reindexing the sources successively so that the finitely many relations hold levelwise. Replace each filtration step by its image in the cone, which represents the same pro-subobject. Tensoring with a free term preserves pro-exactness, since the same index bound works for every summand of a direct sum of copies of a pro-zero system. The cone direction is bounded, so a comparison that is a quasi-isomorphism in that direction remains so after totalization in pro-modules. Milnor's exact sequence then gives a quasi-isomorphism after $\Rlim_m$, since a pro-zero system has vanishing limit and first derived limit. This justifies both the replacement of $J$ by $\Qcal(1)[-1]$ and that of the cone by the constant cokernel $Q_n$ for the abutment.

We use the row coordinates of Section~\ref{sec:cartier}. To check the relative sign, start with the unmodified window $L$. A class in $J$ projects to a class of $\Qcal(1)[-1]$. In the notation of Section~\ref{sec:cartier} take the representative $(\partial z,z)$ in the two columns of $J$, where $z$ is a lift to cycles and $dy=\partial z$. Lifting this pair to $(y,z)$ in $L$ gives the boundary $[\partial y]$. In the row coordinates the corresponding class of $\Qcal(1)[-1]$ has the opposite sign. The boundary is therefore $d'$ in these coordinates. Using the two maps of windows from the preceding subsection gives
\[
 \kappa^-=V'^nd',\qquad \kappa^+=d'F'^n .
\]
Row $a$ of the first page is therefore
\begin{equation}\label{eq:aux-row}
\begin{aligned}
 E^{a-2,j+1}&\xrightarrow{\,(V'^n,\,-V'^nd')\,}
 \sigma_*^{-n}E^{a-2,j+1}\oplus\sigma_*^{-n}E^{a,j}\\[-2pt]
 &\hspace{6em}\xrightarrow{\,(d'F'^n,\,F'^n)\,}E^{a,j}.
\end{aligned}
\end{equation}
This is \eqref{eq:primed-tor-complex} for $N=\mathcal E_{a+2j}$ in degree $j$. Writing
\[
 T_t^{a,j}(n)=\Tor^{R'}_t(R'_n,\mathcal E_{a+2j})^j,
\]
we obtain the \emph{auxiliary spectral sequence}
\begin{equation}\label{eq:aux-abutment}
 T_t^{a,j}(n)\quad\Longrightarrow\quad E_n^{a-t,j},\qquad 0\le t\le2,
\end{equation}
with $T_t^{a,j}(n)$ in column $-t$. From $n+1$ to $n$ the maps on the three columns are $p$, $(F',F')$ and the identity. By \eqref{eq:primed-tor-transition} these are precisely the maps lifting $R'_{n+1}\to R'_n$.

Only the differential $T_2^{a,j}(n)\to T_0^{a-1,j}(n)$ can still be nonzero. The graded pieces of the abutment thus fit into
\begin{align}
 0\to\gr^{-2}E_n^{a-2,j}\to T_2^{a,j}(n)&\to T_0^{a-1,j}(n)\to\gr^0E_n^{a-1,j}\to0 ,
 \label{eq:aux-exact}\\
 T_1^{a,j}(n)&\simeq\gr^{-1}E_n^{a-1,j}.\nonumber
\end{align}
By Cartier the abutment is $\sigma_*^{-n}\mathrm{H}^{a-t}((R_n\tp M)^j)$. At $n=1$ we obtain the cohomology of the degree-$j$ component of the derived Hodge reduction, with its scalar twist. For $M=R\Gamma(X,W\Omega_X^\bullet)$ this is $\sigma_*^{-1}\mathrm{H}^{a-t}(X,\Omega_X^j)$. At a fixed length, passing from the Tor groups to the abutment still requires the auxiliary second differential and the extensions between the graded pieces. The filtered cone supplies both.

\subsubsection{Descending induction and a converse}

\begin{theorem}\label{thm:auxiliary-coherence}
For $M\in\Dc$, each $\mathcal E_h$ is coherent over $R'$. The projections induce a pro-isomorphism
\[
 \big(E^{a,j}/\Fil^nE^{a,j}\big)_n\xrightarrow{\ \sim\ }\big(E_n^{a,j}\big)_n ,
\]
and the inverse-limit and standard topologies on $E^{a,j}$ coincide.
\end{theorem}

\begin{proof}
The edge map $E^{a,j}\to E_n^{a,j}$ is the natural projection. On coefficients it is induced by
\[
 \Qcal\xrightarrow{\ s^n\ }\sigma_*^{-n}C_n^+\longrightarrow\sigma_*^{-n}R_n\xrightarrow{\ \alpha_n\ }Q_n .
\]
This composite restricts cycles to level $n$, since $F^ns^n=1$ in pro-modules. The edge kills the image of the second arrow in \eqref{eq:aux-row}, namely $\Fil^nE^{a,j}$. By Proposition~\ref{prop:finite-level} the $E_n^{a,j}$ have finite length and $E^{a,j}=\varprojlim_nE_n^{a,j}$. It follows that $\bigcap_n\Fil^nE^{a,j}=0$. Moreover, for the inverse-limit topology each $\Fil^nE^{a,j}$ is closed, being the image of a continuous map from a finite direct sum of linearly compact modules with the appropriate twists. A compatible family of cosets of the $\Fil^nE^{a,j}$ is a nested family of nonempty closed affine subsets. Linear compactness gives a common point, proving completeness for the standard filtration.

We prove coherence by descending induction on $h=a+2j$, starting above the support bound of Proposition~\ref{prop:finite-level}. Suppose that $\mathcal E_h$ is coherent. Then $T_2^{a,j}(n)$ has finite length for every $n$, by Theorem~\ref{thm:primed-tor}. The first line of \eqref{eq:aux-exact} gives finite length of $T_0^{a-1,j}(n)$, since $\gr^0E_n^{a-1,j}$ also has finite length. As $j$ varies the groups $T_0^{a-1,j}(n)$ are the graded pieces of the standard quotient of $\mathcal E_{h-1}$. Together with completeness this proves profiniteness. The two topologies now coincide, since each $\Fil^nE^{a-1,j}$ is closed with Hausdorff quotient of finite length, hence open, and is contained in the kernel of projection to level $n$.

The second line of \eqref{eq:aux-exact}, with $a$ replaced by $a-1$, gives finite length of $T_1^{a-1,j}(n)$ for every $j$. Only finitely many internal degrees occur. By Theorem~\ref{thm:primed-tor} this proves coherence of $\mathcal E_{h-1}$ and completes the induction. As in \cite[III, (5.6)]{IR}, we have used finiteness of the first Tor at a fixed level. The equivalent pro-vanishing criterion would require the transition maps as well.

For each coherent $\mathcal E_h$ the positive Tor towers are pro-zero by Theorem~\ref{thm:primed-tor}. Passing to pro-modules in \eqref{eq:aux-exact} and in the filtration of \eqref{eq:aux-abutment} therefore makes the edge from $T_0$ to the abutment an isomorphism. At a fixed level \eqref{eq:aux-exact} still allows a kernel and a cokernel.
\end{proof}

\begin{corollary}\label{cor:auxiliary-converse}
Let $M\in D^b(R)$ be derived complete, in the sense that the canonical map $M\to\Rlim_n(R_n\tp M)$ for the restriction transitions is an isomorphism. Then $M\in\Dc$ if and only if the $R'$-modules $\mathcal E_h$, defined using the derived inverse limit, are coherent and vanish for all but finitely many $h$.
\end{corollary}

\begin{proof}
Necessity follows from the theorem and the support bounds. Conversely, take $n=1$ in \eqref{eq:aux-abutment}. Each coherent $\mathcal E_h$ has finite internal support, and its Tor groups have finite length and vanish above degree two. Since only finitely many $h$ occur, the entire second page has finite length. Cartier and the finite filtration of the abutment now show that the groups $\mathrm{H}^q((R_1\tp M)^j)$ have finite total dimension over $k$. Ekedahl's criterion by completeness and Hodge reduction \cite[\S1.5]{MR} gives $M\in\Dc$.
\end{proof}

For an arbitrary bounded input, Milnor's exact sequence reads
\[
 0\to\varprojlim\nolimits^1_mE_m^{a-1,j}\to E^{a,j}\to\varprojlim_mE_m^{a,j}\to0 .
\]
A formulation in terms of ordinary limits of cohomology groups thus requires control of the first derived limits, for instance by the Mittag--Leffler condition in Proposition~\ref{prop:finite-level}. Using derived limits avoids this additional hypothesis in the converse.

\subsection{Higher differentials and the c\oe ur}\label{sec:higher}
Fix $M\in\Dc$ once more. Return to the unfolded complex $\Kcal$ of Section~\ref{sec:full-truncation} and its realization $[-]_M$ from Section~\ref{sec:upper-finite}. For $u\le w$ form the window $\Kcal_{[u,w]}=\tau_{\ge u}\tau_{\le w}\Kcal$ \emph{before} tensoring, and put $\Kcal_{[u,w]}=0$ for $u>w$. In this subsection $Z_r,B_r\subset E_2$ denote the cycles and boundaries of the conjugate spectral sequence, so that $E_r=Z_r/B_r$. For $r\ge2$ and $m=a+j$, the exact couple gives
\begin{align}
 Z_r^{a,j}&=\ker\Big(E_2^{a,j}\longrightarrow \mathrm{H}^{m+1}\big([\Kcal_{[j-r+2,\,j-1]}]_M\big)\Big),
 \label{higher-window-Z}\\
 B_r^{a,j}&=\im\Big(\mathrm{H}^{m-1}\big([\Kcal_{[j+1,\,j+r-2]}]_M\big)\longrightarrow E_2^{a,j}\Big).
 \label{higher-window-B}
\end{align}
The first map is the connecting morphism for adjoining row $j$ at the top of the window and the second for adjoining it at the bottom.

\begin{proposition}\label{higher-operators}
For $r\ge2$ one has $V'Z_r\subset Z_r$ and $F'B_r\subset B_r$, and both $p^{r-2}F'$ and $p^{r-2}V'$ act on $E_r$. Moreover
\[
 F'^{-1}Z_r\subset Z_r,\qquad B_r\subset V'B_r .
\]
Let $\epsilon:F'^{-1}Z_r/B_r\to E_r$ be the inclusion and $\pi:E_r\to Z_r/V'B_r$ the quotient map. Then
\[
 p^{r-2}V'\,d_r\,F'=d_r\,\epsilon,\qquad V'\,d_r\,p^{r-2}F'=\pi\,d_r .
\]
In the first identity $F'$ maps $F'^{-1}Z_r/B_r$ to $E_r$. In the second, $V'$ maps $E_r$ to $Z_r/V'B_r$. We suppress the scalar twists on the semilinear maps.
\end{proposition}

\begin{proof}
On row $q$, the operators $V'_{\le u}$ and $F'_{\ge w}$ of Section~\ref{sec:full-truncation} act by $p^{u-q}V'$ and $p^{q-w}F'$, respectively. Adjoin row $j$ to the windows of \eqref{higher-window-Z} and \eqref{higher-window-B}. On the first window take $u=j$ and $w=j-r+2$. Naturality of its connecting morphism gives stability of $Z_r$ under $V'$ and $p^{r-2}F'$. On the second take $w=j$ and $u=j+r-2$ to obtain stability of $B_r$ under $F'$ and $p^{r-2}V'$. This proves the first assertions.

To compare the differentials themselves, modify $\Kcal$ at a single row $i$. Use $\Kcal^\pm_1(i)$ and the maps $v^\pm,f^\pm$ of Section~\ref{sec:full-two-signs}. Both modifications preserve the kernel in row $i-1$. In row $i$ we identify ordinary cohomology with modified cohomology via $s$ for the plus sign and $F$ for the minus sign. The induced maps are
\[
 \begin{array}{c|cc}
 &q\le i&q>i\\ \hline
 v^\pm&p^{i-q}V'&1\\
 f^\pm&1&p^{q-i-1}F' .
 \end{array}
\]
A map inducing isomorphisms on the cohomology rows of a finite interval induces an isomorphism on the canonical window and hence on its realization.

Consider a differential from row $j$ to row $k=j-r+1$. First take $i=j-1$ in $\Kcal^+_1(i)$. At the source, $v^+$ identifies the incoming window and acts as the identity on row $j$. Thus the modified boundaries are $B_r$. The map $f^+$ identifies the outgoing obstruction window and acts by $F'$ on row $j$, so the modified cycles are $F'^{-1}Z_r$. In particular $v^+$ induces the inclusion $\epsilon$. At the target, $f^+$ identifies both windows and row $k$, while $v^+$ acts on row $k$ by $p^{r-2}V'$. Naturality of $d_r$ for the two maps gives the first identity.

Next take $\Kcal^-_1(k)$. At the source, $v^-$ identifies both windows and row $j$, while $f^-$ acts on row $j$ by $p^{r-2}F'$. At the target, $f^-$ identifies the outgoing obstruction window and row $k$, so the modified cycles are $Z_r$. The map $v^-$ identifies the incoming window and acts on row $k$ by $V'$, so the modified boundaries are $V'B_r$. Thus $f^-$ gives $B_r\subset V'B_r$ and induces $\pi$ at the target. Naturality now gives the second identity.
\end{proof}

\begin{theorem}\label{higher-heart}
Suppose that the terms of $E_3$ are finite over $W$ and that in each bidegree the saturated boundaries and stable cycles
\[
 V'^\infty B_3=\sum_{m\ge0}V'^mB_3,\qquad F'^{-\infty}Z_3=\bigcap_{m\ge0}F'^{-m}Z_3
\]
are closed in the inverse-limit topology on $E_2$. Then
\[
 B_\infty\subset V'^\infty B_3\subset F'^{-\infty}Z_3\subset Z_\infty .
\]
In particular the c\oe ur $F'^{-\infty}Z_3/V'^\infty B_3$ is a subquotient of $E_\infty$. For coherent diagonals with their standard topology, closedness follows from the canonical filtration by the c\oe ur and the dominoes \cite[I, \S2]{IR}, and finiteness of $E_3$ follows from the definition of coherence.
\end{theorem}

\begin{proof}
Write $D=V'^\infty B_3$ and $U=F'^{-\infty}Z_3$. The maps in \eqref{higher-window-Z} and \eqref{higher-window-B} are continuous between inverse limits of modules of finite length. These limits are linearly compact, so $Z_r$ and $B_r$ are closed. For $r\ge3$, Proposition~\ref{higher-operators} gives $D\subset Z_r$ since $Z_r$ contains $B_3$ and is $V'$-stable. Similarly $B_r\subset U$ since $B_r$ is $F'$-stable and lies in $Z_3$. The relations $F'B_3\subset B_3$ and $F'V'=p$ give $F'D\subset D$, whence $D\subset U$. Likewise $V'Z_3\subset Z_3$ gives $V'U\subset U$.

Suppose $U\subset Z_r$ for some $r\ge3$. On $U/B_r$ the first identity of Proposition~\ref{higher-operators} reads $d_r=p^{r-2}V'd_rF'$. At the target its image lies in $U/B_r$ since $B_{r+1}\subset U$. The operator $p^{r-2}V'$ carries this target submodule into $p^{r-2}(U/B_r)$ by $V'$-stability of $U$. Iteration therefore places the image of $d_r$ on $U/B_r$ in every power of $p$ times a module finite over $W$. The image is zero, proving $U\subset Z_{r+1}$. Induction from $r=3$ gives $U\subset Z_\infty$.

Now suppose $B_r\subset D$. Since $D\subset Z_{r+1}$, the differential descends to $Z_r/D$, where the second identity becomes $d_r=V'd_r\,p^{r-2}F'$. Each $Z_r/D$ is a quotient of a submodule of $E_3$ and is finite over $W$. Its topology is $p$-adic: every open submodule has finite-length quotient and hence contains a power of $p$ times the module, while conversely $p^m(Z_r/D)$ is closed by linear compactness and has a Hausdorff quotient of finite length, so it is open. The powers of $p^{r-2}F'$ tend uniformly to zero on $Z_r/D$, since on $E_2$ the projection to level $n$ kills $F'^n$. Given $m$, choose $N$ with $(p^{r-2}F')^N(Z_r/D)\subset p^m(Z_r/D)$. Iterating the identity for $d_r$ shows that its image in the target quotient lies in $p^m(Z_r/D)$ for every $m$. Hence $B_{r+1}\subset D$. Induction from $r=3$ completes the proof.
\end{proof}

\begin{corollary}\label{cor:permanent}
In every bidegree $B_\infty\subset V'^\infty B_3\subset F'^{-\infty}Z_3\subset Z_\infty$. Every term $E_2^{a,j}$ that is finite over $W$ is permanent. More generally, if a given $d_2$ vanishes, then all higher differentials leaving its source or entering its target vanish.
\end{corollary}

\begin{proof}
Theorem~\ref{thm:conj-coherent} and Corollary~\ref{cor:pro-compare} give the finiteness and closedness required by Theorem~\ref{higher-heart}. If $d_2$ vanishes, then $Z_3=E_2$ at its source and $B_3=0$ at its target. The stable cycles therefore fill the source and the saturated boundaries vanish at the target. Finally, at a term finite over $W$ both adjacent domino parts vanish by the structure of coherent Raynaud modules \cite[I, 2.18 and III, 6.5--6.6]{IR}.
\end{proof}

The same argument describes the intermediate windows. Let $N\ge1$, $t\in\Z$ and $m=i+t$. The filtration of $\mathrm{H}^m([\Kcal_{[t-N,t]}]_M)$ has graded pieces
\[
 \begin{aligned}
 \gr_t&=Z_{N+2}^{i,t},\\
 \gr_{t-h}&=Z_{N+2-h}^{i+h,t-h}/B_{h+2}^{i+h,t-h}&&(0<h<N),\\
 \gr_{t-N}&=E_2^{i+N,t-N}/B_{N+2}^{i+N,t-N}.
 \end{aligned}
\]
Indeed, \eqref{higher-window-Z} and \eqref{higher-window-B} test lifts only down to row $t-N$ and boundaries only up to row $t$. Each interior piece is a subquotient of $E_3$, and the top piece modulo $V'^\infty B_3^{i,t}$ is finite over $W$. The bottom piece is an extension of $E_2^{i+N,t-N}/V'^\infty B_3$ by $V'^\infty B_3/B_{N+2}$. The latter has finite length by the canonical filtration of a coherent Raynaud module. On this window the product of $V'_{\le t}$ and $F'_{\ge t-N}$ in either order is $p^{N+1}$ by Section~\ref{sec:full-truncation}.

\subsection{The effective bottom row}\label{sec:edge}
Call $M\in\Dc$ \emph{effective} if $\mathrm{H}^a(M)^q=0$ for every $q<0$ and every $a$. For such $M$ we can form $\Phi=p^qF$ integrally on a model supported in nonnegative internal degrees. We show that $\Phi$ singles out the bottom step of the conjugate filtration even in the presence of torsion.

\begin{theorem}\label{thm:edge}
Let $M$ be effective and put $L=\mathrm{H}^a(M)^0$, with its Dieudonn\'e operators. There are natural identifications
\[
 L^{F\textnormal{-bij}}\ \simeq\ E_2^{a,0}(M)\ \simeq\ P_0\mathrm{H}^a(\Tot M)\ \subset\ \mathrm{H}^a(\Tot M),
\]
where $L^{F\textnormal{-bij}}$ is the largest $W$-submodule of $L$ on which $F$ acts bijectively. It is finite over $W$. On $P_0$ the operator $\Phi$ corresponds to $F$ on this submodule, and on $\mathrm{H}^a(\Tot M)/P_0$ it is topologically nilpotent. Thus $P_0$ is the largest $\Phi$-bijective submodule of total cohomology.
\end{theorem}

\begin{proof}
First let $N$ be an effective coherent graded module, and write $L=N^0$. Its standard filtration in degree zero is $(V^nL)_n$, so $L$ is separated and complete for this filtration and each $L/V^nL$ has finite length. In internal degree zero, Cartier and \eqref{eq:resolution} leave only a two-term complex with differential $V^n$. In cohomological degree $-1$ we get $\ker V^n$ with transition $p$. Since $\ker V^n\subset L[p^n]$ and the elementary filtration of $N$ bounds the exponent of the $p$-primary torsion of $L$, this tower is pro-zero. In degree zero the tower is $(\sigma_*^{-n}(L/V^nL),F)$.

On each $L/V^nL$ the images and kernels of the powers of $F$ stabilize. This gives a functorial decomposition into an $F$-bijective summand and an $F$-nilpotent summand. Both are $V$-stable, and the ordinary quotient maps are surjective on each summand. Taking the limit for these maps gives $L=L'\oplus L''$ with $F$ bijective on $L'$ and $L'\cap V^nL=V^nL'=p^nL'$. Thus $L'$ is $p$-adically complete and $L'/pL'$ has finite length. Lifting generators shows that $L'$ is finite over $W$. Every $F$-bijective submodule maps into the bijective summand at each level, so $L'=L^{F\textnormal{-bij}}$.

Now take the Cartier transitions. The nilpotent summands form a pro-zero tower, since the map to a fixed level factors through arbitrarily high powers of $F$ at that level. On the bijective summands $x\mapsto(F^{-n}x\bmod V^nL)_n$ identifies $L'$ with the limit. In Cartier coordinates the unscaled Frobenius on bottom cycles from level $n+1$ to level $n$ is $F^2$, since $F\cdot F^{n+1}=F^n\cdot F^2$. Hence it acts on $L'$ by $F$, and $Q^0(N)\simeq L'[0]$. Applying $Q^0$ to the cohomological truncation triangles of $M$ now gives $\mathrm{H}^a(Q^0(M))\simeq\mathrm{H}^0(Q^0(\mathrm{H}^a(M)))$ functorially.

Choose a graded free model with no negative internal degrees. The bottom step is $Q^0(M)$. For any upper bound $b\ge0$ on the internal degrees of the cohomology, the quotient of the stabilized filtration by this step is represented at level $n$ by the window $\tau_{\ge1}\tau_{\le b+1}K_n$, to which the corresponding quotient of truncations maps quasi-isomorphically before tensoring with the free model. In degree $1$ the operator $pF$ descends modulo boundaries. In every column $q\ge1$ the $r$th iterate of $\Phi$ from level $n+r$ to level $n$ acts by $p^{rq}F^r$, hence vanishes for $r\ge n$. Thus Frobenius is uniformly topologically nilpotent on the cohomology of the quotient window. The cohomology groups of all these windows are limits of finite-length modules by Proposition~\ref{prop:finite-level} and the finite filtration by rows. The maps in the resulting long exact sequence are continuous for these limit topologies.

In that sequence the connecting map from the quotient to $\mathrm{H}^a(Q^0(M))$ vanishes. Its target is finite over $W$, with its $p$-adic topology and bijective Frobenius. For every $m$ the preimage of $p^m\mathrm{H}^a(Q^0(M))$ is open, so it contains the image of a power of Frobenius on the source. Equivariance and bijectivity on the target imply that the entire image of the connecting map lies in $p^m\mathrm{H}^a(Q^0(M))$. This proves injectivity and permanence at the bottom edge. By coherence and bounded convergence the total cohomology is finite over $W$. Its quotient by $P_0$ embeds in the cohomology of the quotient window. The induced topology is $p$-adic, since the inclusion from this finite module with its $p$-adic topology is continuous and has linearly compact source and Hausdorff target. Its Frobenius is therefore topologically nilpotent. Every Frobenius-surjective submodule maps to zero in this quotient, proving maximality.
\end{proof}

For example, suppose also that the second page is supported in the square $0\le a,j\le2$. One of the two possible arrows enters the permanent bottom row, leaving only $d_2:E_2^{0,2}\to E_2^{2,1}$. The successive quotients of the increasing filtration on $\mathrm{H}^2(\Tot M)$ are therefore $E_2^{2,0}$, $E_2^{1,1}$ and $\ker(d_2:E_2^{0,2}\to E_2^{2,1})$. For a smooth proper surface this agrees with \cite[III, 6.10]{IR}. The shifted domino at the end of Section~\ref{sec:elementary-domino} shows why effectivity matters. It satisfies the same support bound, yet has a nonzero differential into the bottom row.

\section{Cycles and boundaries}\label{sec:cycles-boundaries}

The cohomology of closed forms maps to both spectral sequences. Forgetting the cycle condition gives a map to the ordinary page. Passing to classes modulo boundaries gives a map to the conjugate page. Following Illusie and Raynaud \cite[IV]{IR}, we study the two maps together.

Fix $M\in\Dc$. Throughout this section $i$ denotes the \emph{form degree} (the internal degree) and $j$ the \emph{cohomological degree}. We begin with the universal exact sequences of graded right $R$-modules
\begin{equation}\label{eq:cyrows}
 0\longrightarrow Z_n\longrightarrow R_n\xrightarrow{\ d\ }B_n(1)\longrightarrow0,
 \qquad
 0\longrightarrow B_n\longrightarrow Z_n\longrightarrow Q_n\longrightarrow0,
\end{equation}
and put
\[
 Z^i(M)=\Rlim_n(Z_n\tp M)^i,\qquad B^i(M)=\Rlim_n(B_n\tp M)^i .
\]
The other two objects in the comparison are $Q^i(M)=\Rlim_n(Q_n\tp M)^i$ and $M^i\simeq\Rlim_n(R_n\tp M)^i$, the latter identification following from derived completeness. We take cycles and boundaries at finite Witt length \emph{before} introducing the coefficients. This order makes the construction functorial on the derived category even when the higher Tor groups are nonzero. Applying $-\tp M$, taking the indicated internal components and passing to the derived inverse limit in \eqref{eq:cyrows}, we obtain the distinguished triangles
\begin{align}
 Z^{i-1}(M)&\longrightarrow M^{i-1}\xrightarrow{\ d\ }B^i(M)\longrightarrow Z^{i-1}(M)[1],
 \label{eq:bound-triangle-one}\\
 B^i(M)&\longrightarrow Z^i(M)\longrightarrow Q^i(M)\longrightarrow B^i(M)[1].
 \label{eq:bound-triangle-two}
\end{align}
These are the analogues of \cite[IV, 2.1]{IR}. The first expresses boundaries in terms of forms and cycles. The second identifies the cofiber of the map from boundaries to cycles with the corresponding conjugate graded piece, up to shift. The two spectral sequences enter through the identities
\[
 \mathrm{H}^j(M^i)=\mathrm{H}^j(M)^i={}'E_1^{i,j},\qquad \mathrm{H}^j(Q^i(M))={}''E_2^{j,i},
\]
where $j$ is the \emph{first} index on the conjugate page. For $M=M_X=R\Gamma(X,W\Omega^\bullet_X)$, Corollary~\ref{cor:geometric-ZB} and Lemma~\ref{lem:cyfinite} below identify $\mathrm{H}^j(Z^i(M_X))$ and $\mathrm{H}^j(B^i(M_X))$ with $\varprojlim_n\mathrm{H}^j(X,ZW_n\Omega^i_X)$ and $\varprojlim_n\mathrm{H}^j(X,BW_n\Omega^i_X)$, respectively. These are the groups denoted by $\mathrm{H}^j(ZW\Omega^i)$ and $\mathrm{H}^j(BW\Omega^i)$ in \cite[IV]{IR}.

\paragraph{Operators.}
On $\mathrm{H}^j(Z^i(M))$ we write $F,V$ for the operators induced by restriction from $\Rcal$. The cycles also carry the pair $F'=pF$, $V'=s$ of Section~\ref{sec:cartier}, with $V=pV'$. On boundaries we use the latter pair. The relations $dF=pFd$ and $sd=dV$ give
\[
 F'(dx)=d(Fx),\qquad V'(dx)=d(Vx).
\]
These identities hold in the pro-category. They induce continuous operators on cohomology with scalar twists $\sigma$ and $\sigma^{-1}$, satisfying $F'V'=V'F'=p$. The triangle \eqref{eq:bound-triangle-one} is $R^0$-linear for $(F,V)$ on its first two terms and $(F',V')$ on $B^i(M)$. In \eqref{eq:bound-triangle-two} we use $(F',V')$ throughout. The associated long exact sequences are
\begin{align}
 \cdots\to \mathrm{H}^j(Z^{i-1}(M))\xrightarrow{\ \rho\ }\mathrm{H}^j(M^{i-1})
 &\to \mathrm{H}^j(B^i(M))\to \mathrm{H}^{j+1}(Z^{i-1}(M))\xrightarrow{\ \rho\ }\cdots ,
 \label{eq:cyfirst}\\
 \cdots\to \mathrm{H}^{j-1}(Q^i(M))\to \mathrm{H}^j(B^i(M))
 &\to \mathrm{H}^j(Z^i(M))\xrightarrow{\ \eta\ }\mathrm{H}^j(Q^i(M))\to\cdots .
 \label{eq:cysecond}
\end{align}

\begin{lemma}\label{lem:cyfinite}
The groups $\mathrm{H}^j((Z_n\tp M)^i)$ and $\mathrm{H}^j((B_n\tp M)^i)$ have finite $W$-length. Their inverse limits over $n$ are $\mathrm{H}^j(Z^i(M))$ and $\mathrm{H}^j(B^i(M))$, respectively.
\end{lemma}

\begin{proof}
Choose a bounded-above graded free resolution $P$ of $M$ with generators in internal degrees $\ge c$, where $c$ is a lower bound for the internal degrees of its cohomology. Both sequences in \eqref{eq:cyrows} remain exact term by term after tensoring with $P$. Proposition~\ref{prop:finite-level} gives the required finiteness for the cohomology of $R_n\otimes_RP$ and $Q_n\otimes_RP$. All four complexes vanish below internal degree $c$, and $(B_n\otimes_RP)^c=0$ since $B_n$ is concentrated in degree one. Now proceed by induction on the internal degree, treating all cohomological degrees at once. Given finiteness for $B_n$ in one degree, the second sequence gives it for $Z_n$ in that degree and the first for $B_n$ in the next. The towers are therefore Mittag--Leffler in each bidegree, and the assertion about limits follows from Milnor's exact sequence.
\end{proof}

We give these groups their inverse-limit topologies. On both pages this agrees with the standard topology. For the conjugate page this was proved in Section~\ref{sec:coherence}. For the ordinary page the projection to level $n$ kills $V^n$ and $dV^n$, so the identity from the standard topology to the inverse-limit topology is continuous. Both topologies are profinite, so this identity is a homeomorphism, because a continuous linear map of profinite $W$-modules is strict and has closed image \cite[I, 0.4--0.5]{IR}. This applies in particular to all maps in \eqref{eq:cyfirst} and \eqref{eq:cysecond}.

For a continuous semilinear operator $G$ on $N$, write $N_{G\textnormal{-ss}}$ for the \emph{stable image}, the image in $N$ of the inverse limit $\varprojlim_GN$ defined below. If $N$ is finite over $W$, this is the direct summand on which $G$ is bijective. We write $N_{G\textnormal{-nil}}$ for the complementary summand, on which $G$ is topologically nilpotent. The subscript $G$-$\mathrm u$ denotes a canonical \emph{unipotent quotient}, on which $G$ is injective and the complementary operator is nilpotent. On the two pages these quotients are the sources of the dominoes of Section~\ref{sec:ordinary}, namely
\[
 \mathrm{H}^j(M^i)_{V\textnormal{-u}}=\mathrm{H}^j(M^i)/V^{-\infty}{}'Z_2^{i,j},\qquad
 \mathrm{H}^j(Q^i(M))_{F'\textnormal{-u}}=\mathrm{H}^j(Q^i(M))/F'^{-\infty}{}''Z_3^{j,i}.
\]

\subsection{Cycles}\label{sec:cycles}

\subsubsection{Two descriptions of the same inverse limit}
For a $\sigma$-semilinear operator $G$ on $N$, the limit $\varprojlim_GN$ consists of sequences $(x_r)_{r\ge0}$ with $x_r\in\sigma_*^{-r}N$ and $Gx_{r+1}=x_r$. For a $\sigma^{-1}$-semilinear operator we use $\sigma_*^rN$ instead. Operators that change the Witt length are understood as pro-morphisms.

\begin{proposition}\label{prop:cytowers}
There are canonical isomorphisms of profinite $W$-modules
\[
 \varprojlim_F\mathrm{H}^j(M^i)\ \xleftarrow{\ \sim\ }\ \mathrm{H}^j(Z^i(M))\ \xrightarrow{\ \sim\ }\ \varprojlim_{V'}\mathrm{H}^j(Q^i(M)),
\]
whose zeroth coordinates are $\rho$ and $\eta$, respectively. In the first limit $F$ acts coordinatewise and $V'$ drops the zeroth coordinate. In the second limit $V'$ acts coordinatewise and $F$ drops the zeroth coordinate.
\end{proposition}

\begin{proof}
Consider the $F$-tower on $\Zcal\to\Rcal$ and the $V'$-tower on $\Zcal\to\Qcal$. We may use level $n+r$ at the pair $(n,r)$, where $r$ indexes the operator tower, with the scalar twists just specified. The transitions in $n$ are restrictions, and those in $r$ lower the level by one. On $\Zcal$ both operators are pro-isomorphisms, inverse to one another.

In the two indices the $F$-tower on $\Rcal/\Zcal$ is pro-zero: at a fixed target level $m$ the image of $F^m$ consists of cycles, since $dF^m=p^mF^md$ and $p^mR_m=0$. Similarly, the $V'$-tower on $\Bcal$ is pro-zero, since $V'^m(dx)=dV^mx$ vanishes at level $m$. These are vanishing statements for maps of right modules, so they persist after tensoring with $P$. The two long exact cohomology sequences therefore give pro-isomorphisms in the two indices. Taking the commuting inverse limits and using Lemma~\ref{lem:cyfinite} and Proposition~\ref{prop:finite-level} proves the claim, including the descriptions of the projections and shifts. No surjectivity of $F$ on $\mathrm{H}^j(M^i)$ is required.
\end{proof}

Let $\alpha:\mathrm{H}^j(M^{i-1})\to \mathrm{H}^j(Z^i(M))$ be the composite through $\mathrm{H}^j(B^i(M))$ in \eqref{eq:cyfirst} and \eqref{eq:cysecond}. Take the connecting maps in these sequences to be given by applying $\partial$ to a lift. Define $\beta:\mathrm{H}^{j-2}(Q^{i+1}(M))\to \mathrm{H}^j(Z^i(M))$ as the \emph{negative} of the composite of the connecting maps through $\mathrm{H}^{j-1}(B^{i+1}(M))$. With the row convention of Section~\ref{sec:cartier} we then have
\[
 {}'d_1=\rho\,\alpha,\qquad {}''d_2=\eta\,\beta .
\]
The first composite is induced by $d$. For the second, splicing \eqref{eq:cyrows} and pushing out along $Z_n\to Q_n$ gives \eqref{eq:two-extension}. Explicitly, lift a representative of a class at level $n$ to $z$ in the cycles and choose $y$ with $dy=\partial z$. The two connecting maps give $[\partial y]$. The row factors $(-1)^{i+1}$ and $(-1)^i$ contribute the minus sign in $\beta$, in agreement with Proposition~\ref{prop:transgression-formula}. Thus in the two limits of Proposition~\ref{prop:cytowers},
\begin{equation}\label{eq:cycoordinates}
 \alpha(x)_r={}'d_1(V^rx),\qquad
 \beta(y)_r={}''d_2(F'^ry)\qquad(r\ge0).
\end{equation}
Here we used $V'\alpha=\alpha V$, which follows from $V'd=dV$, and $F\beta=\beta F'$, which holds by equivariance of the two connecting maps. In particular the images are stable under $V'$ and $F$, respectively.

\subsubsection{The universal finite quotient}
Recall that the c\oe ur of a term on either page is the quotient of its stable cycles by its saturated boundaries. It is finite over $W$ by coherence. For a profinite module $N$ the stable image $N_{G\textnormal{-ss}}$ equals $\bigcap_{r\ge0}G^rN$, even when preimages are not unique: for an element of this intersection, the equations for compatible preimages impose closed affine conditions on the product of the twisted copies of $N$, every finite subsystem has a solution, and the product is linearly compact. The saturated boundaries
\[
 F^\infty{}'B_2^{i,j}=\sum_{r\ge0}F^r\im({}'d_1),\qquad
 V'^\infty{}''B_3^{j,i}=\sum_{r\ge0}V'^r\im({}''d_2),
\]
are the targets of the dominoes of the differentials entering $\mathrm{H}^j(M^i)$ and $\mathrm{H}^j(Q^i(M))$, respectively. Applying the inverse-limit sequence for coherent modules \cite[I, (3.11.2)]{IR} to the two pages gives exact sequences
\begin{align}
 0\to\varprojlim_FF^\infty{}'B_2^{i,j}\to \mathrm{H}^j(Z^i(M))
 &\xrightarrow{\ \pi_1\ }\bigl(\coeur \mathrm{H}^j(M^i)\bigr)_{F\textnormal{-ss}}\to0,
 \label{eq:cyheart1}\\
 0\to\varprojlim_{V'}V'^\infty{}''B_3^{j,i}\to \mathrm{H}^j(Z^i(M))
 &\xrightarrow{\ \pi_2\ }\bigl(\coeur \mathrm{H}^j(Q^i(M))\bigr)_{V'\textnormal{-ss}}\to0 .
 \label{eq:cyheart2}
\end{align}
In \eqref{eq:cyheart1}, $\pi_1$ takes the zeroth coordinate and then its class in the c\oe ur. To see that this is defined, let $(x_r)_r$ belong to the $F$-limit. For every $m\ge s$ the relation $x_r=F^mx_{r+m}$ gives
\[
 dV^sx_r=p^sdF^{m-s}x_{r+m}=p^mF^{m-s}dx_{r+m}.
\]
Since $p^mN\subset V^mN$ on each term $N$, separatedness gives $dV^sx_r=0$. Hence every coordinate belongs to $V^{-\infty}{}'Z_2^{i,j}$. On the finite c\oe ur the inverse limit selects the bijective summand.

For surjectivity, lift a compatible sequence in the c\oe ur through the exact sequence of profinite modules
\[
 0\longrightarrow F^\infty{}'B_2^{i,j}\longrightarrow V^{-\infty}{}'Z_2^{i,j}
 \longrightarrow \coeur\mathrm{H}^j(M^i)\longrightarrow0 .
\]
Prescribed images and compatibility impose closed affine conditions on the product of the twisted copies of the stable cycles. Every finite subsystem has a solution obtained by lifting at the highest index involved and applying $F$ downwards. Linear compactness gives a simultaneous lift. The kernel consists of the sequences in $F^\infty{}'B_2$. The same proof with $V'$ and the grading reversed gives \eqref{eq:cyheart2}, by Theorem~\ref{thm:conj-coherent}.

\begin{theorem}\label{thm:cyuniversal}
Let $N$ be finite over $W$ and let $G$ be a bijective $\sigma$-semilinear operator on $N$. Every continuous $W$-linear map $b:\mathrm{H}^j(Z^i(M))\to N$ satisfying $bF=Gb$ factors uniquely through each of $\pi_1$ and $\pi_2$. In the second factorization $V'$ acts on $N$ as $G^{-1}$. In particular, $\ker\pi_1=\ker\pi_2$.
\end{theorem}

\begin{proof}
Let $A\xrightarrow{d}B$ be the incoming ordinary domino, with $B=F^\infty{}'B_2^{i,j}$. By \eqref{eq:cyheart1} the kernel of $\pi_1$ is $\widetilde B=\varprojlim_FB$. Recall from Section~\ref{sec:pure-cross} the automorphism $\theta=F$ of $\widetilde B$, the submodule $T=\ker(\widetilde B\to B)$, and the embedding $i:A\to\widetilde B$ given by $i(a)=(dV^ra)_r$. We have $\theta^{-1}i=iV$. The induced topology on $A$ is $V$-adic and that on $T$ is $\theta$-adic.

Fix $m$. For $r$ sufficiently large, continuity gives both $b(\theta^{-r}i(A))\subset p^mN$ and $b(\theta^rT)\subset p^mN$. Applying $G^r$ to the first inclusion and $G^{-r}$ to the second puts $b(i(A))$ and $b(T)$ in $p^mN$. As $N$ is separated, $b$ vanishes on both submodules and hence on all their translates. By \eqref{eq:ir-cross-bounds} these span $\widetilde B$. Thus $b$ factors through $\pi_1$, uniquely and continuously since $\pi_1$ is a strict surjection. The same argument with $V',F',G^{-1}$ in place of $F,V,G$ applies to $\pi_2$. Taking $b$ to be each projection in turn gives equality of the kernels.
\end{proof}

The Raynaud relation gives a variant of \cite[IV, (1.4.4)]{IR} that dispenses with $V$-adic separatedness of the target. \emph{Let $P\xrightarrow{e}N$ be a graded $R$-module in degrees $0,1$, with $P$ $V$-finite and $N$ finite over $W$. If $e$ is continuous for the $V$-adic and $p$-adic topologies, then $e=0$.} To see this, fix $m$ and choose $r$ with $e(V^rP)\subset p^mN$. Since $F^reV^r=e$ and $F^r(p^mN)\subset p^mN$, we have $e(P)\subset p^mN$ for every $m$.

We denote the common kernel by $\mathrm{H}^j(Z^i(M))_{\mathrm u}$, the \emph{unipotent part}, and the quotient by $\mathrm{H}^j(Z^i(M))_{\mathrm{tf}}$. Here $\mathrm{tf}$ indicates finite generation over $W$ and allows $p$-torsion. Suppose a quotient of $\mathrm{H}^j(Z^i(M))$ by a closed $F$-stable submodule is finite over $W$. Its topology is then $p$-adic: every open submodule contains a power of $p$ times the quotient, and these multiples are closed by linear compactness and open because their Hausdorff Artinian quotients are discrete. The induced Frobenius is surjective, hence bijective by comparison of lengths modulo each $p^m$ and perfectness of $k$. Consequently $\mathrm{H}^j(Z^i(M))_{\mathrm u}$ is the smallest closed $F$-stable submodule with quotient finite over $W$. By \eqref{eq:cyheart1}, any power of $p$ killing the domino target kills this submodule. Write $\nu_{i,j}$ for the least nonnegative integer such that $p^{\nu_{i,j}}$ kills it.

\subsubsection{Images, kernels and rational slopes}
The analogues of \cite[IV, (1.6.1)--(1.6.6)]{IR} are
\[
\begin{aligned}
 \im\rho&=\mathrm{H}^j(M^i)_{F\textnormal{-ss}},&
 \im\eta&=\mathrm{H}^j(Q^i(M))_{V'\textnormal{-ss}},\\
 \im\alpha&\subset \mathrm{H}^j(Z^i(M))_{\mathrm u},&
 \ker\alpha&=V^{-\infty}{}'Z_2^{i-1,j},\\
 \im\beta&\subset \mathrm{H}^j(Z^i(M))_{\mathrm u},&
 \ker\beta&=F'^{-\infty}{}''Z_3^{j-2,i+1}.
\end{aligned}
\]
The first row follows by projection to coordinate zero. In \eqref{eq:cycoordinates} every coordinate lies in the corresponding domino target, giving both inclusions. The kernel of $\alpha$ consists of the $x$ with ${}'d_1V^rx=0$ for all $r\ge0$, and the kernel of $\beta$ consists of the $y$ with ${}''d_2F'^ry=0$ for all $r\ge0$. These are precisely the indicated stable cycles.

In fact $\ker\alpha\subset{}'Z_\infty^{i-1,j}$ and $\ker\beta\subset{}''Z_\infty^{j-2,i+1}$, as in \cite[IV, (1.7)]{IR}. For the ordinary filtration the obstruction to lifting a class in column $i-1$ to the columns $\ge i-1$ factors through $\alpha$, since $d$ takes values in the cycles of column $i$. For the conjugate filtration, the obstruction to lifting a class in row $i+1$ to $C_{\le i+1}(M)$ factors, up to sign, through $\beta$ and the inclusion of the terminal cycles in $C_{\le i}(M)$. To check this, let $z$ and $y$ be as in the calculation of $\beta$ at finite level. In columns $i$ and $i+1$ the total differential $D$ satisfies
\[
 D(z+(-1)^iy)
   =(-1)^{i+1}\partial z+(-1)^idy+\partial y=\partial y.
\]
Since $d\partial y=\partial dy=\partial^2 z=0$, the last term belongs to the terminal cycles as claimed. These factorizations pass to the limit by the finite-length property for each finite window. They imply the claimed inclusions on every page.

The group $\mathrm{H}^j(Z^i(M))$ is finite over $W$ if and only if its unipotent part vanishes. This is equivalent to the vanishing of $F^\infty{}'B_2^{i,j}$, and equally to the vanishing of $V'^\infty{}''B_3^{j,i}$. Each condition is in turn equivalent to the vanishing of the corresponding incoming differential ${}'d_1$ or ${}''d_2$. For the first equivalence, a cycle group finite over $W$ is its own universal finite quotient, and the converse follows from \eqref{eq:cyheart1}. The operators $F$ and $V'$ are surjective on the respective domino targets, so both limits project onto their targets. Finally, a saturation vanishes exactly when the original image vanishes.

Let $K=W[1/p]$. For every integer $i$, inclusion of the cycles in column $i$ induces a canonical isomorphism
\[
 \mathrm{H}^j(Z^i(M))\otimes_WK\xrightarrow{\ \sim\ }\mathrm{H}^{i+j}(\Tot M)_{K,[i]},
 \qquad\Phi=p^iF,
\]
where $[i]$ denotes the summand of slope exactly $i$. To construct it, note that at finite level the cycles in column $i$ map into the unfolded complex of columns $\ge i$; tensor with $P$ and pass to the derived inverse limit as in Section~\ref{sec:global}. The image in the abutment lies in the $i$th step of the ordinary filtration. Its projection to the $i$th graded piece is induced by $\rho$. After inverting $p$ the domino terms vanish, and this graded piece is the rational c\oe ur with $\Phi=p^iF$. Its slope-$i$ summand is the rationalization of the $F$-bijective summand of the \emph{integral} c\oe ur. By \eqref{eq:cyheart1} the comparison induces an isomorphism onto that summand. The next filtration step has slopes $\ge i+1$, so the canonical slope decomposition identifies the image in the abutment with the full slope-$i$ summand. This also covers negative $i$, since the comparison with $\Phi$ is rational.

\subsection{The structure of boundaries}\label{sec:boundary-structure}
We retain the subspace and quotient topologies on kernels, images and cokernels. The two topologies on an image coincide by strictness \cite[I, 0.4--0.5]{IR}.

\subsubsection{Level, slopes and rational splittings}

\begin{proposition}\label{prop:bound-level}
For each $n\ge1$, the projection $\mathrm{H}^j(B^i(M))\to \mathrm{H}^j((B_n\tp M)^i)$ kills $F'^n\mathrm{H}^j(B^i(M))+V'^n\mathrm{H}^j(B^i(M))$. In particular, $F'$ and $V'$ are uniformly topologically nilpotent on $\mathrm{H}^j(B^i(M))$.
\end{proposition}

\begin{proof}
On boundaries $F'^n$ is induced by $p^nF^n$, and $p^nR_n=0$. Also $V'^n(dx)=dV^nx$ lies in $I_n$. Hence both pro-morphisms $\Bcal\to B_n$ are zero, and remain so after derived tensor product and passage to cohomology. The kernels of the projections form a neighbourhood basis at zero.
\end{proof}

\begin{proposition}\label{prop:bound-slopes}
The $p$-power torsion of $\mathrm{H}^j(B^i(M))$ has bounded exponent. The quotient by this torsion is finite free over $W$, and both $F'$ and $V'$ are topologically nilpotent for its $p$-adic topology. The map from total cohomology to boundaries induces the identification
\[
 \mathrm{H}^j(B^i(M))\otimes_WK\simeq \mathrm{H}^{i+j-1}(\Tot M)_{K,(i-1,i)},\qquad \Phi=p^{i-1}F' .
\]
After inverting $p$ there are canonical $R^0$-linear splittings
\begin{align}
 \mathrm{H}^j(M^{i-1})_K&\simeq \mathrm{H}^j(Z^{i-1}(M))_K\oplus \mathrm{H}^j(B^i(M))_K,
 \label{eq:bound-split-one}\\
 \mathrm{H}^j(Q^i(M))_K&\simeq \mathrm{H}^j(Z^i(M))_K\oplus \mathrm{H}^{j+1}(B^i(M))_K,
 \label{eq:bound-split-two}
\end{align}
where the subscript $K$ denotes extension of scalars to $K$. The action on cycles in each formula is the one in the corresponding triangle.
\end{proposition}

\begin{proof}
A $W$-module $N$ has bounded $p$-power torsion and finitely generated torsion-free quotient if and only if $p^sN$ is finite over $W$ for some $s$. This condition is preserved under subquotients and extensions, as in the proof of Theorem~\ref{thm:gl-slopes}. It holds for $\mathrm{H}^j(M^{i-1})$ by coherence and for $\mathrm{H}^{j+1}(Z^{i-1}(M))$ by \eqref{eq:cyheart1}. Hence it holds for $\mathrm{H}^j(B^i(M))$ by \eqref{eq:cyfirst}. The torsion submodule is the closed kernel of a sufficiently high power of $p$, and the quotient is finite free over the discrete valuation ring $W$. Its profinite topology is $p$-adic \cite[I, 0.4]{IR}, so Proposition~\ref{prop:bound-level} gives the asserted nilpotence.

On rational boundaries the slopes of $F'$ lie strictly between zero and one, because $F'$ and $V'=pF'^{-1}$ are both nilpotent modulo $p$ on the torsion-free lattice, so that both have strictly positive slopes for their respective scalar twists. On rational cycles $F$ has pure slope zero and $F'=pF$ has pure slope one. Thus the connecting maps from boundaries to unprimed cycles in \eqref{eq:cyfirst} and the maps from boundaries to primed cycles in \eqref{eq:cysecond} vanish rationally. The slope decomposition splits the resulting short exact sequences uniquely.

In the completed model of Section~\ref{sec:global}, the map $\Tot M\to B^i(M)[1-i]$ is induced at finite level by $x\mapsto dx$ on column $i-1$ and by zero elsewhere. This is a chain map since $d^2=0$ and the shift accounts for the vertical sign. It intertwines $\Phi$ with $p^{i-1}F'$ and induces the projection in \eqref{eq:bound-split-one} on the corresponding ordinary graded piece. Column $i-1$ accounts for the slopes in $[i-1,i)$, so projecting away from slope $i-1$ gives the claimed comparison.
\end{proof}

\subsubsection{The two nilpotent parts and the two unipotent quotients}
Fix $(i,j)$. The ordinary and conjugate pages give two submodules of $\mathrm{H}^j(B^i(M))$, respectively
\[
 P=\im\big(\mathrm{H}^j(M^{i-1})\to \mathrm{H}^j(B^i(M))\big),\qquad
 P'=\im\big(\mathrm{H}^{j-1}(Q^i(M))\to \mathrm{H}^j(B^i(M))\big),
\]
and we write
\[
 \mathrm{H}^j(B^i(M))_{F'\textnormal{-u}}=\mathrm{H}^j(B^i(M))/P,\qquad
 \mathrm{H}^j(B^i(M))_{V'\textnormal{-u}}=\mathrm{H}^j(B^i(M))/P'.
\]
The image formulas of Section~\ref{sec:cycles} and exactness of \eqref{eq:cyfirst} and \eqref{eq:cysecond} give
\begin{equation}\label{eq:bound-four-terms}
\begin{aligned}
 P&\simeq \mathrm{H}^j(M^{i-1})/\mathrm{H}^j(M^{i-1})_{F\textnormal{-ss}},\\
 P'&\simeq \mathrm{H}^{j-1}(Q^i(M))/\mathrm{H}^{j-1}(Q^i(M))_{V'\textnormal{-ss}},\\
 \mathrm{H}^j(B^i(M))_{F'\textnormal{-u}}&\simeq\ker\big(\rho:\mathrm{H}^{j+1}(Z^{i-1}(M))\to \mathrm{H}^{j+1}(M^{i-1})\big),\\
 \mathrm{H}^j(B^i(M))_{V'\textnormal{-u}}&\simeq\ker\big(\eta:\mathrm{H}^j(Z^i(M))\to \mathrm{H}^j(Q^i(M))\big).
\end{aligned}
\end{equation}
Thus there are strict short exact sequences
\begin{equation}\label{eq:bound-two-lattices}
\begin{gathered}
 0\longrightarrow P\longrightarrow \mathrm{H}^j(B^i(M))\longrightarrow \mathrm{H}^j(B^i(M))_{F'\textnormal{-u}}\longrightarrow0,\\
 0\longrightarrow P'\longrightarrow \mathrm{H}^j(B^i(M))\longrightarrow \mathrm{H}^j(B^i(M))_{V'\textnormal{-u}}\longrightarrow0 .
\end{gathered}
\end{equation}
Following \cite[IV, 2.4--2.6]{IR}, we call $P$ and $P'$ the two nilpotent parts and the corresponding quotients the two unipotent quotients. On the nilpotent parts the term refers to topological nilpotence.

\begin{proposition}\label{prop:bound-four}
The module $P$ is $V'$-finite with topologically nilpotent $F'$, and $P'$ is $F'$-finite with topologically nilpotent $V'$. Their induced topologies are $V'$-adic and $F'$-adic, respectively. There are natural identifications
\begin{align}
 \mathrm{H}^j(B^i(M))_{F'\textnormal{-u}}&=\ker\big(\mathrm{H}^{j+1}(Z^{i-1}(M))_{\mathrm u}\longrightarrow F^\infty{}'B_2^{i-1,j+1}\big),
 \label{eq:bound-kernel-f}\\
 \mathrm{H}^j(B^i(M))_{V'\textnormal{-u}}&=\ker\big(\mathrm{H}^j(Z^i(M))_{\mathrm u}\longrightarrow V'^\infty{}''B_3^{j,i}\big).
 \label{eq:bound-kernel-v}
\end{align}
The first kernel is $F'$-finite with injective $F'$, nilpotent $V'$ and the $F'$-adic topology. The second is $V'$-finite with injective $V'$, nilpotent $F'$ and the $V'$-adic topology.
\end{proposition}

\begin{proof}
In the coherent row of the ordinary page we have
\[
 F^\infty{}'B_2^{i-1,j}\subset \mathrm{H}^j(M^{i-1})_{F\textnormal{-ss}}\subset V^{-\infty}{}'Z_2^{i-1,j}.
\]
The first inclusion follows from the surjectivity of $F$ on the incoming domino target. For the second, $F$ is nilpotent on the Cartier unipotent quotient by the stable cycles. The middle term is closed, being the image of $\rho$. The quotient by the saturated boundaries is $V$-finite: the images of all incoming $dV^r$ vanish in it, so the standard topology becomes $V$-adic and the quotient modulo $V$ has finite length. Passing to the further quotient by the stable image preserves $V$-finiteness and gives the quotient topology \cite[I, 2.1--2.3, 2.9]{IR}. Via \eqref{eq:bound-four-terms} this gives the assertions about $V'$ on $P$. The topological nilpotence of $F'$ follows from Proposition~\ref{prop:bound-level}. The same argument on the conjugate page, replacing $(F,V)$ by $(V',F')$, applies to $P'$.

By \eqref{eq:cyheart1}, the projection $\rho$ on $\mathrm{H}^{j+1}(Z^{i-1}(M))$, followed by passage to the c\oe ur, induces an isomorphism from the finite cycle quotient onto the $F$-bijective summand. Hence its kernel lies in the unipotent part, where $\rho$ is evaluation at zero on the inverse $F$-limit of the domino target. This gives \eqref{eq:bound-kernel-f}, and the same argument for $\eta$ gives \eqref{eq:bound-kernel-v}.

For an incoming ordinary domino $A\to B$, recall the description of $T=\ker(\varprojlim_FB\to B)$ in Section~\ref{sec:pure-cross} and \cite[I, 2.21--2.23]{IR}. In \eqref{eq:bound-kernel-f} the boundary operators $F',V'$ act on $T$ by $\theta,p\theta^{-1}$, since the connecting map in \eqref{eq:cyfirst} intertwines them with $F,V$ on cycles. Thus $T$ is $F'$-finite with injective $F'$, nilpotent $V'$ and its $F'$-adic topology. Interchanging the operators for the conjugate domino gives the remaining assertions.
\end{proof}

\subsubsection{The finite part and the finite-length quotient}
Recall that for $G=F$ or $V$, a $G$-finite module is complete and separated for its $G$-adic topology and has finite length modulo $G$. It then has finite length modulo every $G^r$ as well.

\begin{lemma}\label{lem:bound-double-finite}
An $R^0$-module $N$ is both $F$-finite and $V$-finite if and only if it is finite over $W$ and both operators are topologically nilpotent for the $p$-adic topology. If both operators are nilpotent, these conditions are equivalent to finite $W$-length.
\end{lemma}

\begin{proof}
Suppose first that $N$ is finite over $W$ and that both operators are topologically nilpotent. The inclusions $p^rN\subset F^rN$ and $p^rN\subset V^rN$, together with topological nilpotence, show that the three adic topologies agree. Completeness and finiteness of the first quotients follow.

Conversely, suppose $N$ is both $F$-finite and $V$-finite. Consider its canonical filtration as a $V$-finite module \cite[I, 2.7]{IR}, given by $0\to N_0\to N\to N_1\to0$ with $N_0$ finite over $W$, $V$ injective on $N_1$ and $F^rN_1=0$ for some $r$. Since $p^mN\subset F^mN$, the map from $N_0$ with its $p$-adic topology to $N$ with its $F$-adic topology is continuous. Its image is closed by linear compactness. Thus $N_1$ is also $F$-finite, hence of finite length since $F^rN_1=0$. Injectivity of $V$ gives $V^sN_1=N_1$ for every $s$, and $V$-adic separatedness forces $N_1=0$. It follows that $N$ is finite over $W$ and both profinite adic topologies agree with its $p$-adic topology. Finally, if $F^r=0$ then $p^r=0$, giving the last assertion.
\end{proof}

\begin{proposition}\label{prop:bound-heart}
The intersection $P\cap P'$ is the largest $R^0$-submodule of $\mathrm{H}^j(B^i(M))$ finite over $W$. We denote it by $\mathrm{H}^j(B^i(M))_{\mathrm{tf}}$. Both operators are topologically nilpotent on it for the $p$-adic topology. There are strict short exact sequences
\[
\begin{gathered}
 0\longrightarrow \mathrm{H}^j(B^i(M))_{\mathrm{tf}}\longrightarrow P\longrightarrow \mathrm{H}^j(M^{i-1})_{V\textnormal{-u}}\longrightarrow0,\\
 0\longrightarrow \mathrm{H}^j(B^i(M))_{\mathrm{tf}}\longrightarrow P'\longrightarrow \mathrm{H}^{j-1}(Q^i(M))_{F'\textnormal{-u}}\longrightarrow0 .
\end{gathered}
\]
In particular there are canonical $R^0$-linear isomorphisms
\[
 \mathrm{H}^j(B^i(M))_{\mathrm{tf}}\simeq
 \bigl(\coeur \mathrm{H}^j(M^{i-1})\bigr)_{F\textnormal{-nil}}
 \simeq
 \bigl(\coeur \mathrm{H}^{j-1}(Q^i(M))\bigr)_{V'\textnormal{-nil}}.
\]
\end{proposition}

\begin{proof}
The intersection is closed in both $P$ and $P'$. By Proposition~\ref{prop:bound-four} and the theorem on closed submodules \cite[I, 2.3]{IR}, it is both $V'$-finite and $F'$-finite. Lemma~\ref{lem:bound-double-finite} applies with $(F',V')$ in place of $(F,V)$. To prove maximality, take an $R^0$-submodule $N\subset \mathrm{H}^j(B^i(M))$ finite over $W$. Its image in $\mathrm{H}^j(B^i(M))_{F'\textnormal{-u}}$ has finite length, since a power of $V'$ and hence of $p$ kills this quotient. On the image, $F'$ is injective and therefore surjective by finite length and perfectness of $k$. Since the quotient is $F'$-adically separated, the image is zero. Applying the same argument with $V'$ to the other quotient gives $N\subset P\cap P'$.

The closed submodule $P/(P\cap P')$ of $\mathrm{H}^j(B^i(M))_{V'\textnormal{-u}}$ is $V'$-finite with injective $V'$ and nilpotent $F'$. Thus $0\to P\cap P'\to P\to P/(P\cap P')\to0$ is the canonical filtration of $P$ by a submodule finite over $W$ with Cartier unipotent quotient \cite[I, 2.7]{IR}. To compare this sequence with the ordinary page, put $L=\mathrm{H}^j(M^{i-1})$. Dividing its filtration by $L_{F\textnormal{-ss}}$ gives
\[
 0\longrightarrow V^{-\infty}{}'Z_2^{i-1,j}/L_{F\textnormal{-ss}}
 \longrightarrow L/L_{F\textnormal{-ss}}
 \longrightarrow L_{V\textnormal{-u}}\longrightarrow0 .
\]
By \eqref{eq:cyheart1} its first term is the topologically $F$-nilpotent summand of the c\oe ur, and its quotient is $\mathrm{H}^j(M^{i-1})_{V\textnormal{-u}}$. Uniqueness identifies the two filtrations. Applying the same argument to $P'$ gives the second sequence and identifies its first term with the topologically $V'$-nilpotent summand of the conjugate c\oe ur.
\end{proof}

Write $\mathrm{H}^j(B^i(M))_{\mathrm{lf}}=\mathrm{H}^j(B^i(M))/(P+P')$. The sum $P+P'$ is closed as the image of $P\oplus P'$. As in \cite[IV, (2.8.5)]{IR}, the preceding sequences fit into the diagram
\begin{equation}\label{eq:bound-nine}
\begin{tikzcd}[column sep=1.2em,row sep=1.0em]
 &0\arrow[d]&0\arrow[d]&0\arrow[d]&\\
 0\arrow[r]&\mathrm{H}^j(B^i(M))_{\mathrm{tf}}\arrow[r]\arrow[d]&P'\arrow[r]\arrow[d]&
   \mathrm{H}^{j-1}(Q^i(M))_{F'\textnormal{-u}}\arrow[r]\arrow[d]&0\\
 0\arrow[r]&P\arrow[r]\arrow[d]&\mathrm{H}^j(B^i(M))\arrow[r]\arrow[d]&
   \mathrm{H}^j(B^i(M))_{F'\textnormal{-u}}\arrow[r]\arrow[d]&0\\
 0\arrow[r]&\mathrm{H}^j(M^{i-1})_{V\textnormal{-u}}\arrow[r]\arrow[d]&\mathrm{H}^j(B^i(M))_{V'\textnormal{-u}}\arrow[r]\arrow[d]&
   \mathrm{H}^j(B^i(M))_{\mathrm{lf}}\arrow[r]\arrow[d]&0\\
 &0&0&0&
\end{tikzcd}
\end{equation}
All rows and columns are exact. The upper left square is Cartesian by definition of $\mathrm{H}^j(B^i(M))_{\mathrm{tf}}$, and the lower right term is the cokernel in both directions, since the two images lift to the same submodule $P+P'$ of $\mathrm{H}^j(B^i(M))$. The dimensions of the dominoes along the bottom row and the right column are computed in \eqref{eq:adjacent-domino}.

\begin{corollary}\label{cor:bound-topology}
The module $\mathrm{H}^j(B^i(M))_{\mathrm{lf}}$ has finite $W$-length and both $F'$ and $V'$ are nilpotent on it. Each of the families
\[
 V'^nP+F'^nP',\qquad V'^n\mathrm{H}^j(B^i(M))+F'^n\mathrm{H}^j(B^i(M))\qquad(n\ge0)
\]
is a fundamental system of open neighbourhoods of zero in $\mathrm{H}^j(B^i(M))$.
\end{corollary}

\begin{proof}
As a quotient of $\mathrm{H}^j(B^i(M))_{F'\textnormal{-u}}$, the module $\mathrm{H}^j(B^i(M))_{\mathrm{lf}}$ is $F'$-finite with nilpotent $V'$. As a quotient of $\mathrm{H}^j(B^i(M))_{V'\textnormal{-u}}$, it is $V'$-finite with nilpotent $F'$. Lemma~\ref{lem:bound-double-finite} gives finite length.

Put $N_n=V'^nP+F'^nP'$. This sum is closed by linear compactness, using the scalar twists of the two maps. Further, $(P+P')/N_n$ is a quotient of $(P/V'^nP)\oplus(P'/F'^nP')$, which has finite length. Thus $\mathrm{H}^j(B^i(M))/N_n$ is Hausdorff of finite length and hence discrete. Both $N_n$ and the larger submodule $V'^n\mathrm{H}^j(B^i(M))+F'^n\mathrm{H}^j(B^i(M))$ are therefore open. By Proposition~\ref{prop:bound-level} both lie in the kernel of the projection to level $n$ for $n\ge1$. This gives the two neighbourhood bases.
\end{proof}

\subsection{The cross of the two incoming differentials}\label{sec:general-cross}
Fix the form degree $i$ and the cohomological degree $j$. The two differentials of interest are
\[
 {}'d_1:\mathrm{H}^j(M^{i-1})\longrightarrow \mathrm{H}^j(M^i),\qquad
 {}''d_2:\mathrm{H}^{j-2}(Q^{i+1}(M))\longrightarrow \mathrm{H}^j(Q^i(M)).
\]
Both start in total degree $i+j-1$. Their targets lie on different pages, yet both maps pass through the same module in total degree $i+j$, the unipotent part of $\mathrm{H}^j(Z^i(M))$. We shall see how the sources of their dominoes sit inside this module.

\begin{theorem}[The cross, cf.\ {\cite[IV, (2.10)]{IR}}]\label{thm:general-cross}
In bidegree $(i,j)$ put
\[
\begin{aligned}
 U&=\mathrm{H}^j(Z^i(M))_{\mathrm u},&
 X&=\mathrm{H}^j(B^i(M))_{V'\textnormal{-u}},&
 X_0&=\mathrm{H}^j(M^{i-1})_{V\textnormal{-u}},\\
 &&Y&=\mathrm{H}^{j-1}(B^{i+1}(M))_{F'\textnormal{-u}},&
 Y_0&=\mathrm{H}^{j-2}(Q^{i+1}(M))_{F'\textnormal{-u}}.
\end{aligned}
\]
There is a functorial commutative diagram
\[
\begin{tikzcd}[column sep=1.4em,row sep={3em,between origins},
  /tikz/column 1/.append style={anchor=base east},
  /tikz/column 6/.append style={anchor=base west}]
 \mathrm{H}^{j-2}(Q^{i+1}(M))\arrow[r,two heads] &
 Y_0\arrow[r,hook,"\varepsilon''"] &
 Y\arrow[rr,"\delta''"]\arrow[dr,hook] &[2.8em,between origins]
 &[2.8em,between origins]
 V'^\infty{}''B_3^{j,i}\arrow[r,hook]& \mathrm{H}^j(Q^i(M))\\
 &&& U\arrow[ur,two heads]\arrow[dr,two heads]&&\\
 \mathrm{H}^j(M^{i-1})\arrow[r,two heads] &
 X_0\arrow[r,hook,"\varepsilon'"] &
 X\arrow[rr,"\delta'"']\arrow[ur,hook] &&
 F^\infty{}'B_2^{i,j}\arrow[r,hook]& \mathrm{H}^j(M^i)
\end{tikzcd}
\]
whose upper and lower composites are ${}''d_2$ and ${}'d_1$, respectively, with the Yoneda sign convention for ${}''d_2$. The two diagonals are short exact sequences
\[
 0\longrightarrow Y\longrightarrow U\longrightarrow F^\infty{}'B_2^{i,j}\longrightarrow0,\qquad
 0\longrightarrow X\longrightarrow U\longrightarrow V'^\infty{}''B_3^{j,i}\longrightarrow0,
\]
of $R^0$-modules, with $(F,V)$ on $U$ in the first sequence and $(F',V')$ in the second. The arrows $\delta'$ and $\delta''$ are conjugate dominoes. The dominoes of ${}'d_1$ and ${}''d_2$ are their restrictions $\delta'\varepsilon'$ and $\delta''\varepsilon''$, respectively.
\end{theorem}

\begin{proof}
By \eqref{eq:cyheart1} and \eqref{eq:cyheart2}, with the scalar twists understood,
\[
 U=\varprojlim_FF^\infty{}'B_2^{i,j}=\varprojlim_{V'}V'^\infty{}''B_3^{j,i}.
\]
Both maps out of $U$ evaluate a sequence at coordinate zero. They are surjective since the transition operators on the two domino targets are surjective. Their kernels are $Y$ and $X$, by \eqref{eq:bound-kernel-f} in bidegree $(i+1,j-1)$ and \eqref{eq:bound-kernel-v} in bidegree $(i,j)$. This proves exactness. In particular, if $\theta=F=V'^{-1}$ on $U$, then $F'$ on $Y$ is the restriction of $\theta$, and $V'$ on $X$ is the restriction of $\theta^{-1}$.

To identify the horizontal maps, consider first $\alpha$ of Section~\ref{sec:cycles}. Its first factor has image $P\subset\mathrm{H}^j(B^i(M))$, and the map from $P$ to $X$ has kernel $P\cap P'$. Thus \eqref{eq:bound-nine} gives an injection $\varepsilon':X_0\hookrightarrow X$ with cokernel $\mathrm{H}^j(B^i(M))_{\mathrm{lf}}$. In bidegree $(i+1,j-1)$ the same diagram gives an injection $\varepsilon'':Y_0\hookrightarrow Y$ with cokernel $\mathrm{H}^{j-1}(B^{i+1}(M))_{\mathrm{lf}}$. Here we take the \emph{negative} of the map induced by the first connecting homomorphism, from $\mathrm{H}^{j-2}(Q^{i+1}(M))$ to $\mathrm{H}^{j-1}(B^{i+1}(M))$, in accordance with the sign of $\beta$. By \eqref{eq:cycoordinates} the two embeddings into $U$ send the classes of $x$ and $y$ to $({}'d_1V^mx)_{m\ge0}$ and $({}''d_2F'^my)_{m\ge0}$ in the respective towers. Evaluation at zero now gives the asserted composites.

It remains to check that enlarging the sources gives conjugate dominoes. The description of the operators on $U$ gives $F\delta'V'=\delta'$. Identify $X_0$ with its image in $X$. By Corollary~\ref{cor:bound-topology} there is an $h\ge0$ with $V'^hX\subset X_0$. Since $\delta'\varepsilon'$ is a domino, $\delta'V'^m$ is injective on $X_0$ and $F^m\delta'(X_0)$ is the whole target for all sufficiently large $m$. Thus $\delta'V'^{m+h}$ is injective on $X$, since $V'$ is injective there, and $F^m\delta'$ remains surjective. The source $X$ is $V'$-finite, and the inclusions
\[
 \delta'V'^{n+h}X\subset\delta'V'^nX_0\subset\delta'V'^nX
\]
show that the standard topology on the target is unchanged. Hence $\delta'$ is a domino by \cite[I, (2.16)]{IR}.

Its canonical cross has center $U$, since in the first tower the $m$th coordinate of $x\in X$ is $\delta'V'^mx$. The opposite source is the kernel $Y$ of evaluation at zero, and the opposite target is $U/X=V'^\infty{}''B_3^{j,i}$. The composite $Y\hookrightarrow U\to U/X$ is precisely $\delta''$, with the operators of Section~\ref{sec:pure-cross}. This proves conjugacy \cite[I, (2.21)--(2.24)]{IR}.
\end{proof}

\begin{corollary}[Dimension and exponent, cf.\ {\cite[IV, (2.11)]{IR}}]\label{cor:general-domino-numbers}
Let $t'^{\,a,b}$ and $t''^{\,a,b}$ denote the domino numbers indexed by the \emph{source} $(a,b)$ of the ordinary and conjugate differentials, respectively. The two dominoes in Theorem~\ref{thm:general-cross} have the same dimension, that is,
\begin{equation}\label{eq:source-numbers}
 t'^{\,i-1,j}=t''^{\,j-2,i+1},\qquad\text{or equivalently}\qquad
 t''^{\,a,b}=t'^{\,b-2,a+2}.
\end{equation}
Their common unipotence exponent is
\[
 \nu_{i,j}=\min\{a\ge0:\ p^a\mathrm{H}^j(Z^i(M))_{\mathrm u}=0\}.
\]
\end{corollary}

\begin{proof}
The dimension of an ordinary domino is $\dim_k\ker F$ on its target \cite[I, (2.18)]{IR}: $p=VF$ kills this kernel, surjectivity of $F$ makes the kernel dimensions additive along an elementary filtration, and each elementary factor contributes one. The conjugate formula uses $\ker V'$. Enlarging either source leaves its target unchanged, and conjugate dominoes have equal dimension \cite[I, (2.23)]{IR}.

For an ordinary domino $A\xrightarrow{d}B$, the map $dV^m$ is injective and $F^md$ is surjective for large $m$. Thus the same powers of $p$ kill $A$ and $B$. The analogous statement holds for a conjugate domino. Each target is a quotient of $U$, and $U$ embeds in a product of scalar twists of either target. Hence the least exponent is the same for $U$ and for all four dominoes.
\end{proof}

\begin{corollary}[Vanishing tests, cf.\ {\cite[IV, (2.12)]{IR}}]\label{cor:general-cross-vanishing}
For each $(i,j)$ the following conditions are equivalent.
\begin{enumerate}
\item $\mathrm{H}^j(Z^i(M))_{\mathrm u}=0$.
\item $\mathrm{H}^j(B^i(M))_{V'\textnormal{-u}}=0$.
\item $\mathrm{H}^j(M^{i-1})_{V\textnormal{-u}}=0$.
\item $\mathrm{H}^{j-1}(B^{i+1}(M))_{F'\textnormal{-u}}=0$.
\item $\mathrm{H}^{j-2}(Q^{i+1}(M))_{F'\textnormal{-u}}=0$.
\item $\eta:\mathrm{H}^j(Z^i(M))\to \mathrm{H}^j(Q^i(M))$ is injective.
\item $\rho:\mathrm{H}^j(Z^i(M))\to \mathrm{H}^j(M^i)$ is injective.
\item $\mathrm{H}^{j-1}(Q^i(M))\to \mathrm{H}^j(B^i(M))$ is surjective.
\item $\mathrm{H}^{j-1}(M^i)\to \mathrm{H}^{j-1}(B^{i+1}(M))$ is surjective.
\end{enumerate}
\end{corollary}

\begin{proof}
If $U=0$, both diagonals and the injections $\varepsilon',\varepsilon''$ give (2)--(5). Conversely, if any of $X,Y,X_0,Y_0$ vanishes, the corresponding domino has zero target by eventual surjectivity. Its inverse limit is $U$, so (1) follows. By \eqref{eq:cysecond}, $X=\ker\eta$ is also the cokernel of the map in (8). Likewise \eqref{eq:cyfirst} identifies $Y=\ker\rho$ with the cokernel of the map in (9). Thus (2), (6) and (8) are equivalent, as are (4), (7) and (9).
\end{proof}

\paragraph{Two neighbouring crosses.}
The bottom row and the right column of \eqref{eq:bound-nine} belong to the crosses at $(i,j)$ and $(i-1,j+1)$, respectively. Write $C=\mathrm{H}^j(B^i(M))$ and $c_{i,j}=\operatorname{length}_WC_{\mathrm{lf}}$, and for a Cartier source $A$ with injective operator $G$ put $\dim_GA=\dim_k(A/GA)$. Since enlarging the source of a domino does not change its dimension \cite[I, (2.18)]{IR}, \eqref{eq:source-numbers} gives
\begin{equation}\label{eq:adjacent-domino}
\begin{aligned}
 \dim_V\mathrm{H}^j(M^{i-1})_{V\textnormal{-u}}
 &=\dim_{V'}C_{V'\textnormal{-u}}=t'^{\,i-1,j},\\
 \dim_{F'}\mathrm{H}^{j-1}(Q^i(M))_{F'\textnormal{-u}}
 &=\dim_{F'}C_{F'\textnormal{-u}}=t''^{\,j-1,i}=t'^{\,i-2,j+1}.
\end{aligned}
\end{equation}
If $c_{i,j}>0$, both enlarged sources surject onto $C_{\mathrm{lf}}\ne0$, so both numbers are positive by Corollary~\ref{cor:general-cross-vanishing}. They need not coincide (Section~\ref{sec:small-dimensions}).

\begin{corollary}[The topology of the center, cf.\ {\cite[IV, (2.13)]{IR}}]\label{cor:general-cross-topology}
The subspace topologies on $X$ and $Y$ are the $V'$-adic and $F'$-adic topologies, respectively. The submodules $X_0$ and $Y_0$ are open in $X$ and $Y$, respectively. Each of the two families
\[
 V'^rX_0+F^sY_0,\qquad V'^rX+F^sY\qquad(r,s\in\Z)
\]
is a neighbourhood basis of zero in $U$. There exists $a\ge0$ such that for all integers $r,s$ with $r+s\ge a$,
\[
 U=V'^{-r}X_0+F^{-s}Y_0,\qquad V'^rX\cap F^sY=0 .
\]
Negative powers refer to the automorphisms $V'$ and $F$ of $U$.
\end{corollary}

\begin{proof}
The assertions about $X$ and $Y$ follow from the topology of the canonical cross in Section~\ref{sec:pure-cross}, with $\theta=F=V'^{-1}$ on $U$. The cokernels of $\varepsilon'$ and $\varepsilon''$ have finite length, with nilpotent operators. We may therefore choose $h\ge0$ with $V'^hX\subset X_0$ and $F^hY\subset Y_0$. This proves openness and cofinality of the two families. Formula~\eqref{eq:ir-cross-bounds} gives the intersection assertion and the sum formula for $X,Y$. Replacing $(r,s)$ by $(r-h,s-h)$ in that sum and increasing the bound by $2h$ gives the sum formula for $X_0,Y_0$.
\end{proof}

\paragraph{Survival of the two c\oe urs \textup{(cf.\ \cite[IV, 2.14a]{IR})}.}
The images of the boundary groups lie between the limiting boundaries and the saturated boundaries on the respective pages. More precisely,
\[
\begin{aligned}
 {}'B_\infty^{i,j}&\subset\im\big(\mathrm{H}^j(B^i(M))\to \mathrm{H}^j(M^i)\big)\subset F^\infty{}'B_2^{i,j},\\
 {}''B_\infty^{j,i}&\subset\im\big(\mathrm{H}^{j-1}(B^{i+1}(M))\to \mathrm{H}^j(Q^i(M))\big)\subset V'^\infty{}''B_3^{j,i}.
\end{aligned}
\]
The right-hand inclusions follow from the two paths through $U$ in the cross. For the left-hand inclusions, work first with the universal complex of Section~\ref{sec:full-truncation}. On the ordinary side, the boundary map from a finite window ending at column $i-1$ is induced by $d$ on that column and therefore factors through $B^i$. On the conjugate side, for $w\ge i+1$ the projection $\Kcal_{[i,w]}\to\Kcal_{[i+1,w]}$ has kernel
\[
 \bigl[\Kcal^i/B^i\xrightarrow{d}B^{i+1}\bigr]\simeq Q^i[-i]
\]
in degrees $i,i+1$. Retaining the terms of $\Kcal_{[i,w]}$ in degrees $\ge i+1$ gives an extension of $\Kcal_{[i+1,w]}$ by $B^{i+1}[-i-1]$. Pushing out along the inclusion of $B^{i+1}[-i-1]$ into the displayed kernel recovers the window extension. Thus the connecting map in \eqref{higher-window-B} factors through $B^{i+1}[-i]$ before realization, hence through $\mathrm{H}^{j-1}(B^{i+1}(M))$ on cohomology. Taking the union over the windows proves the two inclusions. For the cycles, Section~\ref{sec:cycles} gives
\[
 V^{-\infty}{}'Z_2^{i,j}\subset{}'Z_\infty^{i,j},\qquad
 F'^{-\infty}{}''Z_3^{j,i}\subset{}''Z_\infty^{j,i}.
\]
Together these inclusions place each c\oe ur as a subquotient of the limiting page. For example, in the ordinary c\oe ur $V^{-\infty}{}'Z_2^{i,j}/F^\infty{}'B_2^{i,j}$, the numerator consists of permanent cycles and the denominator contains all eventual boundaries. The conjugate argument recovers the inclusions of Corollary~\ref{cor:permanent}, as in \cite[II, (3.4) and III, (6.3)]{IR}.

\subsection{The unipotent quotient of boundaries and torsion}\label{sec:boundary-torsion}
Put
\[
 \mathrm{H}^j(B^i(M))_{\mathrm u}=\mathrm{H}^j(B^i(M))/\mathrm{H}^j(B^i(M))_{\mathrm{tf}} .
\]
For cycles the unipotent part carries the subspace topology. For boundaries the unipotent quotient carries the quotient topology. Its exponent can be read from the two neighbouring crosses.

\begin{proposition}[Unipotent quotient, cf.\ {\cite[IV, (2.15)]{IR}}]\label{prop:general-bound-unip}
There are three canonical short exact sequences of $R^0$-modules
\[
\begin{aligned}
 0&\longrightarrow \mathrm{H}^j(B^i(M))_{\mathrm{tf}}\longrightarrow \mathrm{H}^j(B^i(M))\longrightarrow \mathrm{H}^j(B^i(M))_{\mathrm u}\longrightarrow0,\\
 0&\longrightarrow \mathrm{H}^j(M^{i-1})_{V\textnormal{-u}}\longrightarrow \mathrm{H}^j(B^i(M))_{\mathrm u}\longrightarrow \mathrm{H}^j(B^i(M))_{F'\textnormal{-u}}\longrightarrow0,\\
 0&\longrightarrow \mathrm{H}^{j-1}(Q^i(M))_{F'\textnormal{-u}}\longrightarrow \mathrm{H}^j(B^i(M))_{\mathrm u}\longrightarrow \mathrm{H}^j(B^i(M))_{V'\textnormal{-u}}\longrightarrow0.
\end{aligned}
\]
The least integer $b\ge0$ such that $p^b\mathrm{H}^j(B^i(M))_{\mathrm u}=0$ is
\[
 b_{i,j}=\max\{\nu_{i,j},\nu_{i-1,j+1}\}.
\]
In particular,
\[
\begin{aligned}
 \mathrm{H}^j(B^i(M))\text{ is finite over }W
 &\ \Longleftrightarrow\ \mathrm{H}^j(B^i(M))_{\mathrm u}=0\\
 &\ \Longleftrightarrow\ \mathrm{H}^j(Z^i(M))_{\mathrm u}=\mathrm{H}^{j+1}(Z^{i-1}(M))_{\mathrm u}=0 .
\end{aligned}
\]
\end{proposition}

\begin{proof}
Write $C=\mathrm{H}^j(B^i(M))$ and $H=P\cap P'=C_{\mathrm{tf}}$. By Proposition~\ref{prop:bound-heart}, the kernels of the projections from $C/H$ to $C/P$ and $C/P'$ are $P/H\simeq\mathrm{H}^j(M^{i-1})_{V\textnormal{-u}}$ and $P'/H\simeq\mathrm{H}^{j-1}(Q^i(M))_{F'\textnormal{-u}}$, respectively. This proves exactness.

To compute the exponent, use both projections at once. Since $H=P\cap P'$, we have an exact sequence
\[
 0\longrightarrow C/H\longrightarrow C/P\oplus C/P'
 \xrightarrow{\ (x,y)\mapsto x-y\ } C/(P+P')\longrightarrow0 .
\]
Both projections of $C/H$ onto the summands are surjective. The two summands are the enlarged sources $Y$ in bidegree $(i-1,j+1)$ and $X$ in bidegree $(i,j)$. By the proof of Corollary~\ref{cor:general-domino-numbers} their exponents are $\nu_{i-1,j+1}$ and $\nu_{i,j}$. Hence the exponent of $C/H$ is their maximum, which sharpens the sum bound of \cite[IV, (2.15)]{IR}. Finally, $C$ is finite over $W$ precisely when $C=H$, by maximality of $H$. The exponent formula gives the last equivalence.
\end{proof}

\begin{corollary}[Finiteness on consecutive diagonals]\label{cor:general-diagonal-finiteness}
Fix $n\in\Z$. The groups $\mathrm{H}^j(B^i(M))_{\mathrm u}$ vanish for all $i+j=n$ if and only if the groups $\mathrm{H}^j(Z^i(M))_{\mathrm u}$ vanish for all $i+j=n$. Moreover, the following conditions are equivalent.
\begin{enumerate}
\item $\mathrm{H}^j(Z^i(M))$ is finite over $W$ whenever $i+j\in\{n,n+1\}$.
\item $\mathrm{H}^j(B^i(M))$ is finite over $W$ whenever $i+j\in\{n,n+1\}$.
\item $\mathrm{H}^j(M^i)$ is finite over $W$ whenever $i+j=n$.
\item $\mathrm{H}^j(Q^i(M))$ is finite over $W$ whenever $i+j=n$.
\end{enumerate}
\end{corollary}

\begin{proof}
The first assertion follows from Proposition~\ref{prop:general-bound-unip}, since $(i,j)\mapsto(i-1,j+1)$ permutes each diagonal. The finiteness criterion for cycles then gives the equivalence of (1) and (2).

A component of a coherent graded module is finite over $W$ precisely when its incoming and outgoing domino parts vanish \cite[II, (3.1 f) and III, (6.2.3.1)]{IR}, because the c\oe ur is finite over $W$, whereas each nonzero domino part is killed by a power of $p$ and has infinite $W$-length. For $\mathrm{H}^j(M^i)$ the corresponding centers are $\mathrm{H}^j(Z^i(M))_{\mathrm u}$ and $\mathrm{H}^j(Z^{i+1}(M))_{\mathrm u}$. For $\mathrm{H}^j(Q^i(M))$ they are $\mathrm{H}^j(Z^i(M))_{\mathrm u}$ and $\mathrm{H}^{j+2}(Z^{i-1}(M))_{\mathrm u}$. In either case, as $(i,j)$ runs along the diagonal $n$, the centers run through the two diagonals $n$ and $n+1$. Corollary~\ref{cor:general-cross-vanishing} now gives the equivalence with (3) and (4).
\end{proof}

\begin{theorem}[Torsion of the boundary, cf.\ {\cite[IV, (2.16)]{IR}}]\label{thm:general-bound-torsion}
For a module $N$ with operators $F',V'$ write
\[
 T_{F'}(N)=\bigcup_{m\ge0}\ker F'^m,\qquad
 T_{V'}(N)=\bigcup_{m\ge0}\ker V'^m,\qquad
 T_p(N)=\bigcup_{m\ge0}\ker p^m ,
\]
using the corresponding operators on each source. Fix $(i,j)$ and let $P,P'\subset \mathrm{H}^j(B^i(M))$ be the two nilpotent parts.
\begin{enumerate}
\item Inside $\mathrm{H}^j(B^i(M))$ one has
\[
 T_{F'}\big(\mathrm{H}^j(B^i(M))\big)=T_{F'}(P),\qquad
 T_{V'}\big(\mathrm{H}^j(B^i(M))\big)=T_{V'}(P').
\]
The first module is $V'$-finite and killed by a power of $F'$. The second is $F'$-finite and killed by a power of $V'$. There are canonical injections
\[
\begin{aligned}
 T_{F'}(P)/T_{F'}\big(\mathrm{H}^j(B^i(M))_{\mathrm{tf}}\big)&\lhook\joinrel\longrightarrow \mathrm{H}^j(M^{i-1})_{V\textnormal{-u}},\\
 T_{V'}(P')/T_{V'}\big(\mathrm{H}^j(B^i(M))_{\mathrm{tf}}\big)&\lhook\joinrel\longrightarrow \mathrm{H}^{j-1}(Q^i(M))_{F'\textnormal{-u}}.
\end{aligned}
\]
Both cokernels and the modules $T_{F'}(\mathrm{H}^j(B^i(M))_{\mathrm{tf}})$ and $T_{V'}(\mathrm{H}^j(B^i(M))_{\mathrm{tf}})$ have finite $W$-length, with both operators nilpotent.
\item The two-sided torsion satisfies
\[
\begin{aligned}
 T_{F'}\big(\mathrm{H}^j(B^i(M))\big)\cap T_{V'}\big(\mathrm{H}^j(B^i(M))\big)
 &=T_{F'}\big(\mathrm{H}^j(B^i(M))_{\mathrm{tf}}\big)\cap T_{V'}\big(\mathrm{H}^j(B^i(M))_{\mathrm{tf}}\big)\\
 &=T_p\big(\mathrm{H}^j(B^i(M))_{\mathrm{tf}}\big).
\end{aligned}
\]
In particular, the intersection has finite $W$-length and both operators act nilpotently on it.
\item The natural map
\[
 T_p\big(\mathrm{H}^j(B^i(M))\big)/T_p\big(\mathrm{H}^j(B^i(M))_{\mathrm{tf}}\big)\lhook\joinrel\longrightarrow \mathrm{H}^j(B^i(M))_{\mathrm u}
\]
has cokernel of finite $W$-length, with nilpotent $F'$ and $V'$. If $p^aT_p(\mathrm{H}^j(B^i(M))_{\mathrm{tf}})=0$, then
\[
 p^{\,a+\max\{\nu_{i,j},\nu_{i-1,j+1}\}}\,T_p\big(\mathrm{H}^j(B^i(M))\big)=0 .
\]
The natural map $\mathrm{H}^j(B^i(M))_{\mathrm{tf}}\to \mathrm{H}^j(B^i(M))/T_p(\mathrm{H}^j(B^i(M)))$ has kernel and cokernel of finite $W$-length, with nilpotent $F'$ and $V'$.
\end{enumerate}
\end{theorem}

\begin{proof}
Again write $C=\mathrm{H}^j(B^i(M))$ and $H=C_{\mathrm{tf}}=P\cap P'$. We use the following observation for $G=F',V'$ or $p$. If a submodule $D$ with $H\subset D\subset C$ is stable under both operators and $G^b(D/H)=0$, the map
\[
 D/H\longrightarrow H/G^bH,\qquad x+H\longmapsto G^bx+G^bH
\]
is well defined, with the scalar twist of $G^b$. Its kernel is the image of $D[G^b]$, since $G^bx\in G^bH$ precisely when a lift of $x+H$ is killed by $G^b$. As $p^bH\subset G^bH$, the target has finite length, and the topological nilpotence of $F',V'$ on $H$ gives nilpotence on this quotient. The cokernel of $T_G(D)\to D/H$, being a quotient of the image of the displayed map, has the same properties.

For (1), Proposition~\ref{prop:bound-four} gives injectivity of $F'$ on $C/P$ and of $V'$ on $C/P'$. Thus all $F'$-torsion lies in $P$ and all $V'$-torsion in $P'$. The torsion theorem for $V$-finite Dieudonn\'e modules \cite[I, (2.5)]{IR} applied to $P$ shows that $T_{F'}(P)$ is $V'$-finite and killed by a single power of $F'$. Interchanging the operators gives the corresponding assertions for $T_{V'}(P')$. Proposition~\ref{prop:bound-heart} identifies $P/H$ and $P'/H$ with the two targets in (1), on which $F'$ and $V'$ are nilpotent, respectively. Apply the observation to $(D,G)=(P,F')$ and $(P',V')$. In each case the kernel of $T_G(D)\to D/H$ is $T_G(H)\subset T_p(H)$. The latter has finite length and its induced $p$-adic topology is discrete, so both operators act nilpotently on it.

For (2), the intersection of the two torsion submodules lies in $P\cap P'=H$ by (1), hence in $T_p(H)$ since $F'V'=p$. Conversely, nilpotence of both operators on $T_p(H)$ gives the reverse inclusion.

For (3), take $D=C$, $G=p$ and $b=b_{i,j}$ in the observation, using Proposition~\ref{prop:general-bound-unip}. This gives the assertion about the cokernel, and $p^bT_p(C)\subset H\cap T_p(C)=T_p(H)$ gives the exponent bound. Finally, the map $H\to C/T_p(C)$ has kernel $T_p(H)$ and cokernel $C/(H+T_p(C))$, the cokernel just computed.
\end{proof}

\section{What the pages remember}\label{sec:recover}

The two filtrations lead back to the same total cohomology. Can one follow them further back, to the complex $M$ itself? We distinguish two transition maps and compute two examples of boundaries. A Postnikov class escapes both pages (Proposition~\ref{prop:nonrecovery}); yet the two pages together recover the lengths of the finite quotients in the crosses (Section~\ref{sec:small-dimensions}).

\subsection{Two transitions on the same finite-level modules}\label{sec:two-transitions}
At each Witt length the higher Cartier isomorphism identifies $Q_n$ with $R_n$ up to a scalar twist. As $n$ varies, however, the two systems have different transition maps. In Cartier coordinates restriction on $Q_n$ is induced by $F:R_{n+1}\to R_n$. Raynaud completion uses the quotient maps $R_{n+1}\to R_n$. With the latter transitions the graded free model $P$ of Section~\ref{sec:global} satisfies
\[
 P\xrightarrow{\ \sim\ }\varprojlim_n(R_n\otimes_RP).
\]
Here the operators on the right are induced by the corresponding maps of towers. Derived completeness \cite[\S1.5]{MR} thus recovers $M$ with its cochain differential and its actions of $F$, $V$ and $d$.

Take $k=\mathbb{F}_p$ and let $L=We_1\oplus We_2$ be the lattice with $Fe_1=e_2$, $Fe_2=pe_1$ and $V=F$, placed in bidegree $(0,0)$. The ordinary first page consists of $L$ in that bidegree. By \eqref{eq:gl-two-towers} the conjugate second page consists of $L$ in bidegree $(-1,1)$: in row zero the tower with transition $F$ is pro-zero, whereas in row one the limit is the $F$-adic completion of $L$. Both pages give the same rational slope $1/2$. Replacing $F$ by the quotient maps in row zero would give a second copy of $L$.

More generally, a slope $r+\lambda$ with $r\in\Z$ and $0<\lambda<1$ occurs in ordinary column $r$ and conjugate row $r+1$. Both $F$ and $F'$ have slope $\lambda$ there, since the total Frobenius is $p^rF$ and $p^rF'$, respectively. At the integer slope $r$ the column and row indices agree, but the slopes of $F$ and $F'$ are $0$ and $1$. In all these assertions the inverse limit precedes inversion of $p$. For example, take $L=W$ in degree zero, with $F=\sigma$ and $V=p\sigma^{-1}$. Every finite-level term is killed by a power of $p$, yet the limit in row zero is $W$.

\subsection{Two integral calculations of boundaries}\label{sec:two-boundaries}
Return to the rank-two lattice $L$. The differential on $L$ is zero, so every element is a cycle in the underlying graded module. The universal cycles give a different answer. By Proposition~\ref{prop:cytowers} the only possible group is $\mathrm{H}^0(Z^0(L))=\varprojlim_F L$, which vanishes because $F^2=p$ and $\bigcap_n F^nL=0$. The triangle \eqref{eq:bound-triangle-one} therefore gives $\mathrm{H}^0(B^1(L))=L$, with $F'=F$ and $V'=V$. All other boundary groups vanish. In this example the entire boundary group is its finite part.

Now place the elementary domino $U_\ell=(A\to B)$ in cochain degree zero. Since $F=0$ on $A$, the only nonzero cycle group is $\mathrm{H}^0(Z^1(U_\ell))=\widetilde B=\varprojlim_F B$. Its map to $B$ is the surjection $q$ of Theorem~\ref{thm:pure-cross}. Thus the only nonzero boundary groups are
\[
 \mathrm{H}^0(B^1(U_\ell))=A,\qquad \mathrm{H}^{-1}(B^2(U_\ell))=\ker q=T .
\]
On $A$ the operator $V'$ is injective and $F'=0$. On $T$ the operator $F'=\theta|_T$ is injective and $V'=0$. Neither group has a nonzero finite part: a stable submodule finite over $W$ would have finite length, since $p=0$, so the injective operator would act bijectively on it, which adic separatedness forbids unless the submodule is zero. The whole cycle group $\widetilde B$ is unipotent of exponent one. The integer $\ell$ measures the relative position of $i(A)$ and $T$ in $\widetilde B$. By Section~\ref{sec:elementary-domino},
\[
 \ell=\dim_k(i(A)\cap T)-\dim_k\big(\widetilde B/(i(A)+T)\big).
\]

\subsection{A Postnikov class invisible to both pages}

\begin{proposition}\label{prop:nonrecovery}
Over $\mathbb{F}_p$ there are nonisomorphic objects of $\Dc$ whose ordinary and conjugate spectral sequences are isomorphic, including their operators, differentials and filtrations on the abutment groups.
\end{proposition}

\begin{proof}
Put $\Lambda=\mathbb{Z}_p[t,t^{-1}]$ and $N=\Lambda/(p,t-1)$. A complex of $\Lambda$-modules defines a Raynaud complex concentrated in internal degree zero by setting $F=t$, $V=pt^{-1}$ and $d=0$. The resulting functor has an exact left inverse. Take the component of internal degree zero and localize $R^0=\mathbb{Z}_p[F,V]/(FV-p)$ at $F$. Thus two objects that are nonisomorphic in $D(\Lambda)$ remain nonisomorphic in $D(R)$.

The Koszul resolution for the regular sequence $(p,t-1)$ gives $\operatorname{Ext}^2_\Lambda(N,N)\simeq\mathbb{F}_p$. For a class $e$ in this group, form a triangle
\[
 N\longrightarrow M_e\longrightarrow N[-1]\xrightarrow{\ e\ }N[1].
\]
The only nonzero cohomology modules of $M_e$ are $\mathrm{H}^0(M_e)=\mathrm{H}^1(M_e)=N$, so $M_e$ is coherent. The displayed triangle is its canonical truncation triangle. Changing the identifications of the two cohomology modules preserves the distinction between zero and nonzero connecting classes. Hence $M_e\not\simeq M_0$ for $e\ne0$.

The ordinary page has a single column, with entries $N$ in cohomological degrees zero and one. To compute the conjugate page, first apply \eqref{eq:resolution} to $N$. In row zero the transition on $\ker V^n$ is $p=0$ and that on $\operatorname{coker} V^n$ is $F=1$. In row one the differential is $F^n=1$. Thus $Q^0(N)\simeq N$ and all other rows vanish. Applying the exact functors $Q^j$ to the triangle shows that only row zero contributes for $M_e$ as well, with entries $N$ in degrees zero and one. On this row $F'=pF=0$ and $V'=F^{-1}=1$. The total Frobenius acts as the identity. All differentials vanish, and both abutment filtrations have a single step.
\end{proof}

The distinction is between the Frobenius action on cohomology and the complex with its Frobenius action. In $D(\Lambda)$ the latter retains the class $e$. After forgetting Frobenius even the underlying complex splits in $D(\mathbb{Z}_p)$, since $\operatorname{Ext}^2_{\mathbb{Z}_p}(N,N)=0$. The full diagram of derived Raynaud reductions, with its operators, retains the missing class.

\subsection{Boundedness and completeness}
The universal windows and the two finite-level triangles make sense for any graded Raynaud complex. Outside $\Dc$ one must retain the derived inverse limit. In each row Milnor's exact sequence reads
\[
 0\longrightarrow\varprojlim\nolimits^1_n\mathrm{H}^{a-1}((Q_n\tp M)^i)\longrightarrow \mathrm{H}^a(Q^i(M))\longrightarrow\varprojlim_n\mathrm{H}^a((Q_n\tp M)^i)\longrightarrow0 .
\]
The proof of Proposition~\ref{prop:gl-abutment} uses finite support for strong convergence and derived completeness to identify the abutment. Completeness alone gives no finiteness statement. Over $\mathbb{F}_p$ the module $\prod_{h\ge0}\mathbb{Z}_p$ in degree zero, with $F=1$ and $V=p$, is derived complete by \eqref{eq:resolution}. Its reduction in degree zero has infinite length already at level one. Its conjugate bottom row is the full product, of infinite $W$-rank. The coherence hypothesis on the diagonals in Corollary~\ref{cor:auxiliary-converse} is therefore essential.

\subsection{Support hypotheses at the geometric edges}
For effective $M$ the bottom row is permanent by Theorem~\ref{thm:edge}. If the conjugate page is also concentrated in the first quadrant, the terms at $(0,1)$ and $(1,1)$ receive no differentials, and their only possible outgoing differentials land in the bottom row. Both terms therefore survive. In the square $0\le a,j\le2$ only $E_2^{0,2}\to E_2^{2,1}$ can remain, giving the filtration quotients of Section~\ref{sec:edge}. Internal and cohomological shifts need not preserve these hypotheses. For smooth proper schemes the interpretations in terms of the Picard scheme and \'etale cohomology use the geometric comparisons of \cite[III, 6.8--6.10 and IV, 3.13]{IR}.

\subsection{Surfaces and threefolds}\label{sec:small-dimensions}

How much must the sources in a cross be enlarged? Recall that $c_{i,j}$ is the $W$-length of $\mathrm{H}^j(B^i(M))_{\mathrm{lf}}$. For a domino $D$ with arrow $d_D$, put
\[
 \chi(D)=\operatorname{length}_W\ker d_D-\operatorname{length}_W\operatorname{coker}d_D .
\]
Both lengths are finite, by d\'evissage along an elementary filtration. Since $qi=d$, the formula at the end of Section~\ref{sec:two-boundaries} gives $\chi(U_\ell)=\ell$, and likewise $\chi(U'_\ell)=\ell$. Write $\chi'^{\,a,b}$ and $\chi''^{\,a,b}$ for the indices of the dominoes with \emph{source} $(a,b)$ on the two pages. In the cross at $(i,j)$ the two enlarged arrows have the same kernel $X\cap Y$ and the same cokernel $U/(X+Y)$, while by the snake lemma restricting a source lowers the index by its colength. Theorem~\ref{thm:general-cross} therefore gives
\begin{equation}\label{eq:cross-index}
 \Delta_{i,j}:=\chi''^{\,j-2,i+1}-\chi'^{\,i-1,j}
 =c_{i,j}-c_{i+1,j-1},\qquad
 c_{i,j}=\sum_{r\ge0}\Delta_{i+r,j-r},
\end{equation}
the last equality by telescoping, since the boundary groups have finite support. The indices read off the two pages thus determine the lengths of all the finite quotients.

For $M=M_X$ with $X$ smooth and proper of pure dimension $e$, the sources of nonzero ordinary dominoes lie in $[0,e-2]\times[2,e]$ \cite[IV, (2.14b)]{IR}. If $c_{i,j}>0$, then both $(i-1,j)$ and $(i-2,j+1)$ lie in this rectangle by \eqref{eq:adjacent-domino}. Hence
\[
 c_{i,j}\ne0\quad\Longrightarrow\quad 2\le i,j\le e-1 .
\]
On a surface all the $c_{i,j}$ vanish, so the original dominoes of each cross are conjugate and have the same type function \cite[I, (2.24)]{IR}. The two dimensions in \eqref{eq:adjacent-domino}, by contrast, belong to \emph{neighbouring} crosses: on a supersingular K3 surface they are $1$ and $0$ at $(1,2)$, although both dominoes of the cross at $(1,2)$ have dimension one \cite[IV, (2.17)]{IR}.

On a threefold only $c_{2,2}$ can be nonzero, and \eqref{eq:cross-index} gives
\begin{equation}\label{eq:threefold-defect}
 c_{2,2}=\chi''^{\,0,3}-\chi'^{\,1,2}
         =\chi'^{\,0,3}-\chi''^{\,1,2}.
\end{equation}
It measures the enlargement of the ordinary source at the cross $(2,2)$ and of the conjugate source at the cross $(1,3)$. The dimensions of these two sources, $t'^{\,1,2}$ and $t''^{\,1,2}=t'^{\,0,3}$, agree by Ekedahl's duality \cite[Corollary~3.5.1, p.~226]{EkI}. At every other cross the original dominoes are conjugate; at these two, by \eqref{eq:threefold-defect} and Theorem~\ref{thm:general-cross}, they are conjugate exactly when $c_{2,2}=0$. Can the correction be nonzero?

\begin{example}[Abelian threefolds]\label{ex:abelian-threefold}
Let $A$ be an abelian threefold over $k$, with $p$-rank $f$ and $a$-number $a$. Then
\[
 c_{2,2}(A)=
 \begin{cases}
  1 & \text{if } f=0 \text{ and } a\in\{1,3\},\\
  0 & \text{otherwise}.
 \end{cases}
\]
For $f=0$, in particular for supersingular $A$, the four dominoes in \eqref{eq:threefold-defect} are as follows.
\begin{center}
\begin{tabular}{@{}cccccc@{}}
\toprule
 & & \multicolumn{2}{c}{Ordinary source} & \multicolumn{2}{c}{Conjugate source}\\
\cmidrule(lr){3-4}\cmidrule(l){5-6}
$a$ & $c_{2,2}$ & $(0,3)$ & $(1,2)$ & $(0,3)$ & $(1,2)$\\
\midrule
1 & 1 & $U_2$ & $U_1$ & $U'_2$ & $U'_1$\\
2 & 0 & $U_1$ & $U_1$ & $U'_1$ & $U'_1$\\
3 & 1 & $U_1$ & $U_0$ & $U'_1$ & $U'_0$\\
\bottomrule
\end{tabular}
\end{center}
In the last row $U_0$ and $U'_0$ are nonzero dominoes with invertible arrows.
\end{example}

\begin{proof}
Put $D=\mathrm{H}^1_{\mathrm{cris}}(A/W)$ and $E=\mathrm{H}^3_{\mathrm{cris}}(A/W)=\bigwedge^3D$, with $\Phi=\bigwedge^3F$, and write $V=pF^{-1}$ on $D$. The source of the ordinary domino at $(0,3)$ is a quotient of $N=\mathrm{H}^3(W\mathcal O_A)$, and $N/VN\simeq\mathrm{H}^3(\mathcal O_A)=k$; hence $t'^{\,0,3}\le1$. In case of equality, injectivity of $V$ on the source gives $J=VJ$ for the kernel $J$ of this quotient, so $J=0$ by separatedness, and $N_K=0$ since a domino is killed by a power of $p$. For $f\ge2$, however, the three smallest slopes of $D$ sum to less than one, so $N_K\ne0$ by Section~\ref{sec:ordinary}. Then $t'^{\,0,3}=0$, and $c_{2,2}=0$ by \eqref{eq:adjacent-domino}.

\smallskip
\noindent\emph{The two edge maps.}
Suppose $f\le1$. Then all slopes of $E$ lie in $[1,2]$: for $f=1$ the four intermediate slopes of $D$ are $1/2$, and for $f=0$ the smallest slope is at least $1/3$ by slope symmetry and the denominator bound. Put
\[
 T=\Phi/p,\qquad S=p^2\Phi^{-1}=(\textstyle\bigwedge^3V)/p,
\]
and let $E_T=\bigcap_{m\ge0}T^{-m}E$ and $E_S=\bigcap_{m\ge0}S^{-m}E$ be the largest submodules of $E$ stable under $T$ and under $S$. Denote the ordinary and conjugate filtrations of $E$ by $O^r$ and $G_r$, respectively. We claim
\begin{equation}\label{eq:threefold-edges}
 G_1\subset O^1=E_T,\qquad O^2\subset G_2=E_S .
\end{equation}
Since $\Phi/p^r$ preserves $O^r$, and $p^r\Phi^{-1}$ preserves $G_r$ by $V'_{\le r}$ of Section~\ref{sec:full-truncation}, we have $O^1\subset E_T$ and $G_2\subset E_S$.

For $r=1,2$ the inclusion $I_r$ of the Nygaard subcomplex $\mathcal N^{\ge r}W\Omega_A^\bullet$ has image $\{x\in E:\Phi x\in p^rE\}$ on third cohomology. The divided Frobenius $J_r=p^{-r}\Phi$ gives one inclusion. As $\Phi$ has elementary divisor exponents $0,1,2,3$ with multiplicities $1,9,9,1$, the lattice on the right has colength $1$ for $r=1$ and $11$ for $r=2$. These numbers also bound the colength of the image, because up to twists the first two Nygaard graded pieces are $\mathcal O_A$ and $\tau_{\le1}\Omega_A^\bullet$ \cite[Lemma~8.2]{BMS}, whose third hypercohomology groups have dimensions at most $1$ and $1+9$ by the Cartier isomorphism.

The edge maps $\epsilon:E\to N$ and $\eta:E\to\mathrm{H}^0(Q^3(M_A))$ have kernels $O^1$ and $G_2$. For $x\in E_T$, lift $x$ through $I_1$ and apply $J_1$ to obtain $Tx$; for $x\in E_S$, lift $Sx$ through $I_2$ and apply $J_2$ to obtain $x$. Since $I_1=VJ_1$ in degree zero and $J_2=pF$ in degree three, we get, respectively,
\[
 \epsilon(x)=V\epsilon(Tx),\qquad \eta(x)=F'\eta(Sx).
\]
The second identity descends to the top quotient since $pFd=dF$. Iterating, we see that both images vanish, because $N$ is $V$-adically separated and $F'^m$ vanishes on projection to Witt length $m$. This proves the two equalities in \eqref{eq:threefold-edges}. Finally, after inverting $p$, the lattices $G_1$ and $O^2$ have pure slopes one and two, respectively (Theorem~\ref{thm:gl-slopes} and Section~\ref{sec:ordinary}). Hence the endomorphisms $p\Phi^{-1}$ of $G_1$ and $\Phi/p^2$ of $O^2$ have unit determinants and are bijective, so their inverses $T$ and $S$ preserve $G_1$ and $O^2$, respectively. This gives the two inclusions.

\smallskip
\noindent\emph{The sum of the two edge lattices.}
Put $C=\mathrm{H}^2(B^2(M_A))$, so that $C_{\mathrm{lf}}=C/(P+P')$ as in \eqref{eq:bound-nine}. The map $h:E\to C$ from the proof of Proposition~\ref{prop:bound-slopes} induces an isomorphism
\begin{equation}\label{eq:threefold-boundary}
 E/(O^1+G_2)\xrightarrow{\ \sim\ }C_{\mathrm{lf}} .
\end{equation}
To see this, write $\mathcal W=(W_m\Omega_A^\bullet)_m$ and suppress $M_A$ from the notation for cycles and boundaries. We take cycles and boundaries at each Witt length and write $\mathrm{H}^q$ for cohomology after $\Rlim_m R\Gamma(A,-)$, as in Corollary~\ref{cor:geometric-ZB} and Lemma~\ref{lem:cyfinite}. The map $h$ is induced by $d$ on column one. With $\mathcal G_r=\tau_{\le r}\mathcal W$ and $\mathcal S_r$ the brutal truncation in degrees $\ge r$, there is an exact sequence
\[
 0\longrightarrow\mathcal G_1\oplus\mathcal S_2
 \longrightarrow\mathcal W\longrightarrow B^2[-1]\longrightarrow0 .
\]
Hence $\ker h=G_1+O^2$. Write $v:C\to\mathrm{H}^3(Q^1)$ for the connecting map to $\mathrm{H}^3(Z^1)$ followed by projection, and $u:C\to\mathrm{H}^2(W\Omega_A^2)$ for the map induced by inclusion of coefficients. Then
\[
 h(E)=\ker v\cap\ker u,\quad
 h(O^1)=P\cap\ker u,\quad h(G_2)=P'\cap\ker v .
\]
For the first formula, note that the two obstructions to lifting through the sequence above are the images of the classes in $\mathrm{H}^3(Z^1)$ and $\mathrm{H}^2(Z^2)$ in $\mathrm{H}^4(\mathcal G_1)$ and $\mathrm{H}^4(\mathcal S_2)$. The first vanishes precisely when $v$ does, since $\mathrm{H}^4(Z^0)=0$ by dimension and the Mittag--Leffler property. The second vanishes precisely when $u$ does. Indeed, the kernel of $\mathrm{H}^2(Z^2)\to\mathrm{H}^2(W\Omega_A^2)$ comes from $\mathrm{H}^1(B^3)$, and lifting a boundary to column two identifies its connecting class in the total complex with its image in column three, up to sign; so the map from this kernel to $\mathrm{H}^4(\mathcal S_2)$ factors through $\mathrm{H}^1(B^3)\to\mathrm{H}^1(W\Omega_A^3)$, which vanishes by the cross at $(3,1)$. Restriction to $\mathcal S_1$ replaces $\mathcal G_1$ in the kernel by $Z^1[-1]$, and restriction to $\mathcal G_2$ replaces $\mathcal S_2$ by $Z^2[-2]$; this gives the other two formulas.

Since $P\subset\ker v$ and $P'\subset\ker u$, these formulas and \eqref{eq:threefold-edges} give $h^{-1}P=O^1$, $h^{-1}P'=G_2$ and $h^{-1}(P+P')=O^1+G_2$. For the last, if $h(x)=b+b'$ with $b\in P$ and $b'\in P'$, then $u(b)=v(b')=0$, so that $b\in h(O^1)$ and $b'\in h(G_2)$.

For surjectivity, consider the crosses of Theorem~\ref{thm:general-cross} at $(2,2)$ and $(1,3)$. The group $\ker u$ projects onto $X\cap Y$ in $X=C/P'$ at $(2,2)$, and $\ker v$ projects onto $X\cap Y$ in $Y=C/P$ at $(1,3)$. Both intersections contain the projections of $h(E)$, which are nonzero because $h^{-1}P'=E_S$ and $h^{-1}P=E_T$ are proper submodules: neither $T$ nor $S$ preserves $E$. Hence $0<t'^{\,1,2}=t'^{\,0,3}\le1$, and all four dominoes are elementary \cite[I, (2.15)]{IR}. In particular $F'X=0$ in the first cross and $V'Y=0$ in the second. Their common quotient $C_{\mathrm{lf}}$ is therefore killed by both operators, and it has length at most one since $\dim_kX/V'X=1$ in the first cross. Suppose $C_{\mathrm{lf}}\ne0$; then $X_0=V'X$ in the first cross. For nonzero $x\in X\cap Y$ choose $m$ maximal with $x\in V'^mX$. In the center $\theta=V'^{-1}$ restricts to $F'$ on $Y$, so $\theta^mx$ still belongs to $X\cap Y$, and it lies outside $V'X$ by the choice of $m$. Hence $X\cap Y\not\subset X_0$, and $\ker u$ surjects onto $C_{\mathrm{lf}}=X/X_0$. In the second cross $Y_0=F'Y$, and $\theta^{-1}$ gives the same conclusion for $\ker v$. Two lifts of the same class differ by an element of $P+P'$, so we may adjust them by $P'\subset\ker u$ and $P\subset\ker v$ to obtain a common lift, which lies in $\ker u\cap\ker v=h(E)$. This proves \eqref{eq:threefold-boundary}.

The same adjustment shows that $h(E)$ projects onto both intersections. As $c_{3,1}=c_{1,3}=0$, these are the kernels of the original conjugate domino at the cross $(2,2)$ and of the original ordinary domino at the cross $(1,3)$, respectively. These one-dimensional dominoes have nonzero kernels, so their cokernels vanish. Consequently
\[
 \chi'^{\,0,3}=\operatorname{length}_W(E/E_T),\qquad
 \chi''^{\,0,3}=\operatorname{length}_W(E/E_S),\qquad
 c_{2,2}=\operatorname{length}_W\bigl(E/(E_T+E_S)\bigr),
\]
and \eqref{eq:threefold-defect} determines the other two indices.

\smallskip
\noindent\emph{The exterior cube.}
If $f=1$, use the decomposition of $D$ into its \'etale, multiplicative and local--local parts. Every exterior summand with a multiplicative factor is $T$-stable, and every one with an \'etale factor is $S$-stable. On the remaining summand both operators are integral, since $F$ and $V$ have rank two modulo $p$ on the local--local part. Thus $E_T+E_S=E$.

Suppose $f=0$. On $\bar D=D/pD$ we have $\ker\bar F=\im\bar V$ and $\ker\bar V=\im\bar F$, two three-planes meeting in dimension $a$, so $\bar F^2$ and $\bar V^2$ have rank $3-a$. If $a\ge2$, all minors of order three of $F^2$ and $V^2$ are divisible by $p^2$, so $T^2$ and $S^2$ preserve $E$. It then suffices to test integrality once, which gives
\[
 E_T/pE=\ker(\textstyle\bigwedge^3\bar F),\qquad
 E_S/pE=\ker(\textstyle\bigwedge^3\bar V).
\]
These are hyperplanes, since $\bar F$ and $\bar V$ have rank three, and so $\chi'^{\,0,3}=\chi''^{\,0,3}=1$. Each hyperplane recovers the corresponding kernel on $\bar D$ as the set of $w$ for which $w\wedge\bigwedge^2\bar D$ lies in the hyperplane. Hence the two hyperplanes coincide for $a=3$ and span $E/pE$ for $a=2$.

Finally let $a=1$. Each of $\bar F,\bar V$ acts nilpotently on its three-dimensional image with one-dimensional kernel. The successive ranks of its powers are therefore $3,2,1,0$, and both third images equal the common line $\ker\bar F\cap\ker\bar V$. Lifting a generator of $D/(FD+VD)$ to $w$ therefore gives a basis
\[
 (e_0,\ldots,e_5)=(w,Fw,F^2w,-V^3w,-V^2w,-Vw).
\]
Write $x_{rst}$, for $0\le r<s<t\le5$, for the coordinates of $x\in E$ in the basis $e_r\wedge e_s\wedge e_t$. Integrality of $Tx$ and of $Sx$ requires $x_{012}$ and $x_{045}$, respectively, to vanish modulo $p$. On the respective domains,
\[
 (Tx)_{012}\equiv-\sigma(x_{015}),\qquad
 (Sx)_{045}\equiv-\sigma^{-1}(x_{015})\pmod p .
\]
Indeed, $Fe_2$ is congruent modulo $p$ to a unit multiple of $e_3$, and $Ve_3=pz$ with $Fz=e_3$, so $z_0,z_1\in pW$; the signs come from $Fe_5=-pe_0$ and $Ve_1=pe_0$. Rows $0,5$ of $F$ and rows $0,1$ of $V$ are divisible by $p$, so both output coordinates at $015$ vanish modulo $p$. Hence
\[
 E_T=\{x:x_{012},x_{015}\in pW\},\qquad
 E_S=\{x:x_{045},x_{015}\in pW\}.
\]
Only the condition on $x_{015}$ survives in the sum. Thus $\chi'^{\,0,3}=\chi''^{\,0,3}=2$ and $c_{2,2}=1$, which completes the table.
\end{proof}

\clearpage
\appendix
\section{Concordance with Illusie--Raynaud}\label{sec:concordance}
The first column gives the numbering in \cite{IR}. The groups $\mathrm{H}^j(ZW\Omega^i)$ and $\mathrm{H}^j(BW\Omega^i)$ of Chapter~IV correspond to $\mathrm{H}^j(Z^i(M))$ and $\mathrm{H}^j(B^i(M))$. In these expressions cycles and boundaries are taken in the universal complex at finite Witt length. Symbols such as $\vphantom{Z}{}'Z_2$ and $\vphantom{B}{}''B_3$ denote cycles and boundaries in the exact couple of the indicated spectral sequence.

\smallskip
{\small\renewcommand{\arraystretch}{1.12}
\noindent\begin{tabular}{@{}p{.23\linewidth}p{.72\linewidth}@{}}
\toprule
Source & Statement for coherent Raynaud coefficients \\ \midrule
I, 2--3 and III, 5.6 &
The conjugate ring, its elementary constituents and the finite-level and pro-Tor criteria (Theorems~\ref{thm:primed-filtration} and~\ref{thm:primed-tor}).\\
I, 2.21--2.24 &
The transgression $d_2$ as the conjugate of a domino (Theorems~\ref{thm:elementary-conjugate} and~\ref{thm:pure-cross}).\\
III, 1.1--2.2 &
Higher Cartier isomorphism, restriction, the two-extension, filtered comparison and rational slopes (Sections~\ref{sec:cartier}--\ref{sec:slopes}).\\
III, 1.7 and 2.3--2.6 &
Weighted operators, the complexes $L_i$, $M_i$, $N_i$ and finiteness for upper truncations (Sections~\ref{sec:full-truncation}--\ref{sec:upper-finite}).\\
III, 3.2--3.4, 4--5 &
Nygaard modifications, connecting maps, the strict square and the auxiliary spectral sequence at Witt length $n$ (Sections~\ref{sec:full-two-signs} and~\ref{sec:nygaard}).\\
III, 6 &
Survival of the c\oe ur, cohomology of finite windows and the bottom row for effective complexes (Sections~\ref{sec:higher} and~\ref{sec:edge}).\\
\bottomrule
\end{tabular}}

\medskip
{\small\renewcommand{\arraystretch}{1.12}
\noindent\begin{tabular}{@{}p{.23\linewidth}p{.72\linewidth}@{}}
\toprule
Source & Closed forms and boundaries \\ \midrule
IV, 1.1--1.4 &
The two inverse limits, the universal finite quotient, the vanishing lemma and the unipotence exponent (Proposition~\ref{prop:cytowers}, Theorem~\ref{thm:cyuniversal}).\\
IV, 1.5--1.8 &
Integer slopes, images and kernels, permanence and the two incoming differentials (Section~\ref{sec:cycles}).\\
IV, 2.1--2.3 &
Equivariant triangles, topological nilpotence, the open slope interval and the two rational splittings (Propositions~\ref{prop:bound-level} and~\ref{prop:bound-slopes}).\\
IV, 2.4--2.6 &
The two nilpotent parts and the two unipotent quotients, with their operators and adic topologies (Proposition~\ref{prop:bound-four}).\\
IV, 2.7--2.9 &
The maximal finite submodule, the Cartesian square, the finite-length quotient and neighbourhood bases (Proposition~\ref{prop:bound-heart}, diagram~\eqref{eq:bound-nine}, Corollary~\ref{cor:bound-topology}).\\
IV, 2.10--2.14 &
Enlargements of the two sources, numerical invariants, vanishing criteria, the topology of the center and survival of the two c\oe urs (Section~\ref{sec:general-cross}).\\
IV, 2.15--2.16 &
The unipotent quotient of boundaries, consecutive diagonals, torsion and exponent bounds (Section~\ref{sec:boundary-torsion}).\\
\bottomrule
\end{tabular}}

\section*{Declarations}
\phantomsection\addcontentsline{toc}{section}{Declarations}

\subsection*{Funding}
The author is partially supported by the National Natural Science Foundation of China (grant NSFC-12231001).

\subsection*{Competing interests}
The author declares no competing interests.

\subsection*{Data availability}
No datasets were generated or analysed in the course of this work.

\subsection*{Use of generative AI}
Generative AI was used to prepare the first draft. The author subsequently used Claude Opus 5.5 (Anthropic) to reorganize the exposition, revise the prose, standardize the notation and check computations for consistency. ChatGPT (OpenAI) assisted with a further revision of the exposition, the review of proofs and the formulation of mathematical arguments. The author takes full responsibility for the content of the paper.



\begin{thebibliography}{BMS19}

\bibitem[BMS19]{BMS}
B.~Bhatt, M.~Morrow and P.~Scholze,
\emph{Topological Hochschild homology and integral $p$-adic Hodge theory},
Publ. Math. IH\'ES \textbf{129} (2019), 199--310.
\href{https://doi.org/10.1007/s10240-019-00106-9}{doi:10.1007/s10240-019-00106-9}.

\bibitem[Ek84]{EkI}
T.~Ekedahl,
\emph{On the multiplicative properties of the de Rham--Witt complex.~I},
Ark. Mat. \textbf{22} (1984), 185--239.
\href{https://doi.org/10.1007/BF02384380}{doi:10.1007/BF02384380}.

\bibitem[Ek85]{Ek}
T.~Ekedahl,
\emph{On the multiplicative properties of the de Rham--Witt complex.~II},
Ark. Mat. \textbf{23} (1985), 53--102.
\href{https://doi.org/10.1007/BF02384419}{doi:10.1007/BF02384419}.

\bibitem[Ek86]{EkG}
T.~Ekedahl,
\emph{Diagonal complexes and $F$-gauge structures},
Travaux en Cours, vol.~18, Hermann, Paris, 1986.

\bibitem[IR83]{IR}
L.~Illusie and M.~Raynaud,
\emph{Les suites spectrales associ\'ees au complexe de de Rham--Witt},
Publ. Math. IH\'ES \textbf{57} (1983), 73--212.
\href{https://doi.org/10.1007/BF02698774}{doi:10.1007/BF02698774}.

\bibitem[MR15]{MR}
J.~S. Milne and N.~Ramachandran,
\emph{The $p$-cohomology of algebraic varieties and special values of zeta functions},
J. Inst. Math. Jussieu \textbf{14} (2015), 801--835.
\href{https://doi.org/10.1017/S1474748014000176}{doi:10.1017/S1474748014000176}.

\end{thebibliography}
\end{document}